\documentclass[10pt,a4paper]{article}
\usepackage[T1]{fontenc}
\usepackage{amsmath,amsthm,txfonts,microtype}
\usepackage[a4paper,top=22mm,bottom=22mm,left=24mm,right=24mm,headheight=15pt]{geometry}
\usepackage{titlesec,fancyhdr,xcolor,needspace}
\usepackage[bottom]{footmisc}
\definecolor{linkblue}{RGB}{0,102,144}
\usepackage[colorlinks,linkcolor=linkblue,citecolor=black,urlcolor=black,pdfborder={0 0 0},
 pdfauthor={Kaixin Deng, Mingtao Hu and Senping Luo},
 pdfkeywords={liquid drop model, ionization, nonlocal isoperimetry, symmetry breaking},
 pdftitle={On minimizers of Gamow's liquid drop model under external fields}]{hyperref}
\titleformat{\section}{\large\bfseries}{\thesection.}{0.55em}{}
\titleformat{\subsection}{\normalsize\bfseries}{\thesubsection.}{0.55em}{}
\titlespacing*{\section}{0pt}{16pt plus 3pt minus 2pt}{8pt}
\titlespacing*{\subsection}{0pt}{12pt plus 2pt minus 2pt}{5pt}
\newtheorem{theorem}{Theorem}[section]
\newtheorem{corollary}[theorem]{Corollary}
\newtheorem{lemma}{Lemma}[section]
\newtheorem{prop}{Proposition}[section]
\theoremstyle{definition}
\newtheorem{remark}{Remark}[section]

\newcommand{\R}{\mathbb R}
\newcommand{\ind}{\mathbf{1}}

\newcommand{\sph}{\mathbb S^2}

\newcommand{\Div}{\operatorname{div}}
\newcommand{\sm}{\setminus}
\numberwithin{equation}{section}
\newcommand{\ez}{E_{s,Z}}
\newcommand{\EE}{\mathcal E_{s,Z}}
\newcommand{\diff}{\mathbin{\triangle}}

\newcommand{\partcost}{E^{\mathrm{balls}}}

\newcommand{\displayand}{%
  \noalign{\nobreak\vskip\belowdisplayskip
    \hbox{and}%
    \nobreak\vskip\abovedisplayskip}}

\newcommand{\ctitle}[1]{\par\medskip\noindent\textnormal{\bfseries #1}\enspace}
\newenvironment{masscases}{%
 \begin{list}{\textnormal{(\roman{enumi})}}{%
 \usecounter{enumi}\setlength{\leftmargin}{2.7em}\setlength{\labelwidth}{2.15em}%
 \setlength{\labelsep}{0.55em}\setlength{\topsep}{5pt}\setlength{\partopsep}{0pt}%
 \setlength{\itemsep}{4pt}\setlength{\parsep}{0pt}}}{\end{list}}
\begin{document}
\linespread{1.04}\selectfont
\thispagestyle{plain}
{\centering
 {\LARGE\bfseries On minimizers of Gamow's liquid drop model\\[3pt]
 under external fields\par}
 \vspace{8pt}
 {\large\scshape Kaixin Deng, Mingtao Hu and Senping Luo\par}
 \vspace{9pt}}
{\small\noindent\textbf{Abstract.}
We determine the largest volume $M$ for which the centered ball minimizes
Gamow's liquid drop energy in $\R^3$ with attraction $Z|x|^{-s}$, $Z>0$.
Let $S$ be the first volume at which splitting into two balls, one at
the origin and one at infinity, costs no energy.
For $1\le s<3$, we have $M=S$. The centered ball uniquely minimizes
for $V\le M$, and no minimizer exists for $V>M$.
For $0<s<1$, we have $M<S$. Nonspherical minimizers exist precisely
for $V\ge M$, and each has a nonellipsoidal component. We find the leading
term of the exponentially small gap $S-M$ as $s\uparrow1$ at fixed $Z$.
For $s=1$, we obtain $M=Z+3(27Z/20)^{1/3}-3/4+O(Z^{-1/3})$ as $Z\to\infty$.
For every $Z>0$ the global critical radius is strictly smaller than
the local one. This answers La Manna's question~\cite{LM} in dimension three.
For diffuse drops we prove two conjectures of Aguirre Salazar, Alama and
Bronsard~\cite{AABsplit,AAB}. After splitting, the retained mass strictly exceeds
the total nuclear charge. The atomic binding threshold converges to its
sharp-interface value. For small interface width, we also answer two questions
posed by Aguirre Salazar, Alama and Bronsard~\cite{AABsplit}.
The bound masses form an interval for atoms, and the molecular Lagrange
multiplier is strictly negative in the normalization of~\cite{AABsplit}.\par}

\insert\footins{%
  \hsize=\textwidth
  \par}

\begingroup
\setlength{\abovedisplayskip}{6pt plus 2pt minus 2pt}
\setlength{\belowdisplayskip}{6pt plus 2pt minus 2pt}
\setlength{\abovedisplayshortskip}{3pt plus 2pt}
\setlength{\belowdisplayshortskip}{4pt plus 2pt minus 1pt}
\section{Introduction and main results}
\label{definition}

How much liquid can a nucleus bind? At small volumes the minimizing
drop is a ball centered at the nucleus. As we add liquid, must some
of it escape to infinity as soon as the ball ceases to minimize?
The answer depends on how fast the attraction decays.

We consider Gamow's liquid drop model in $\R^3$ with a nucleus of
charge $Z>0$ at the origin. For $V>0$ and $0<s<3$ we set
\begin{equation}\label{power}
 \ez(V)=\inf_{\substack{\Omega\subset\R^3\\|\Omega|=V}}\EE(\Omega)
 \quad\text{and}\quad
 \EE(\Omega)=|\partial\Omega|
 +\frac12\iint_{\Omega\times\Omega}\frac{dx\,dy}{|x-y|}
 -Z\int_\Omega\frac{dx}{|x|^s}.
\end{equation}
We take the infimum over sets of finite perimeter and identify sets
that agree up to a null set. We write $|\partial\Omega|$ for the
De Giorgi perimeter. We say that the nucleus binds volume $V$ if the
infimum is attained.

In Gamow's free model~\cite{Gamow} ($Z=0$), the surface and Coulomb
energies of a ball grow like $V^{2/3}$ and $V^{5/3}$, respectively.
For large $V$ it pays to split the ball in two and separate the pieces.
Lu and Otto~\cite{LO2014} proved nonexistence at large mass for the free
Thomas--Fermi--Dirac--von Weizs\"acker model and its sharp-interface analogue.

For the free liquid drop, comparison with two equal balls at infinite
separation gives the exact threshold $m_1=5\cdot2^{2/3}/(1+2^{1/3})$.
Chodosh and Gianocca~\cite{CG} proved that the ball is the unique minimizer
up to translation for $V\le m_1$ and that no minimizer exists for $V>m_1$.
In the plane, the third author and Wei~\cite{LWplanar} obtained the
threshold $3\pi/(2\sqrt2)$ for the same kernel and classified the optimal
partitions into disks.

In three dimensions, the first author and the third author proved that
comparison with two equal balls at infinite separation also gives the
sharp threshold for Riesz repulsion $|x-y|^{-\alpha}$,
$0<\alpha<3$~\cite{DLRiesz}, and for Coulomb repulsion with fractional
perimeter of order $0<\beta<1$~\cite{DLFractional}. In both models the
ball is the unique minimizer up to translation at and below the threshold.
Above it no minimizer exists.

A nucleus breaks the symmetry of the split. The larger ball gains more
from occupying the origin. At distance $r$ the smaller ball feels a
repulsion of order $r^{-1}$ and an attraction of order $r^{-s}$.
For $s<1$ we lower the energy by bringing it back from infinity.
For $s>1$ repulsion prevails at large distances. At $s=1$ the two
interactions cancel exactly if the volume left at the nucleus equals $Z$.

How much more than $Z$ can a point nucleus bind? For $s=1$ we write
\[
 N_c(Z)=\sup\{V>0:E_{1,Z}(V)\text{ is attained}\}.
\]
Lu and Otto~\cite{LO} proved that the centered ball uniquely minimizes
for $V\le Z+c$ with a universal $c>0$ and that $N_c(Z)-Z=O(Z^{2/3})$.
Frank, Nam and Van Den Bosch~\cite{FNV} improved the exponent to $1/3$
and asked whether it could be lowered. In independent work, Wang and
Wang~\cite{WW} proved its optimality and obtained
$\liminf_{Z\to\infty}(N_c(Z)-Z)/Z^{1/3}\ge3(27/20)^{1/3}$.
We answer three further questions raised there. We determine the exact
leading coefficient and prove that the bound volumes form $(0,N_c(Z)]$,
with the centered ball as the unique minimizer throughout.

For $0<s<1$, Alama, Bronsard, Choksi and Topaloglu~\cite{ABCT1,ABCT2}
proved existence at every volume and identified the limiting interaction
between components as $Z\downarrow0$. We determine their number even
at volumes where two free partitions tie (Corollary~\ref{weakcount} below).

Can the ball lose optimality while every split into two balls at
infinite separation still costs energy?

\begingroup
\setlength{\abovedisplayskip}{9pt plus 1pt minus 2pt}
\setlength{\belowdisplayskip}{9pt plus 1pt minus 2pt}
\setlength{\abovedisplayshortskip}{5pt plus 1pt}
\setlength{\belowdisplayshortskip}{6pt plus 1pt minus 1pt}
\setlength{\parskip}{2pt}
We write $B_r(x)$ for the ball of radius $r$ centered at $x$,
$B_r=B_r(0)$ and $R_V=(3V/(4\pi))^{1/3}$. We denote the energy of
$B_{R_V}$ by $b_{s,Z}(V)$ and its free energy by $b_0(V)$. By Newton's
theorem we have
\begin{equation}\label{bform}
 b_{s,Z}(V)=\EE(B_{R_V})=4\pi R_V^2
 \left[1+\frac V5-\frac{Z}{3-s}R_V^{1-s}\right]\quad\text{and}\quad
 b_{s,Z}'(V)=\frac{V+2}{R_V}-\frac Z{R_V^s}.
\end{equation}
We compare the largest volume $M$ for which the ball minimizes with the
first splitting volume $S$. We set
\begin{gather}
 M(s,Z)=\sup\{V>0:E_{s,Z}(V)=b_{s,Z}(V)\},\notag\\*
 \displayand
 S(s,Z)=\inf\{V>0:b_{s,Z}(V)=b_{s,Z}(V-u)+b_0(u)
                          \text{ for some }0<u\le V/2\}.\label{defM}
\end{gather}

To state our main result, we let $t$ be the fraction sent to infinity and set
\begin{equation}\label{fractions}
 \mathcal A(t)=t^{2/3}+(1-t)^{2/3}-1,\qquad
 \mathcal B(t)=1-t^{5/3}-(1-t)^{5/3}\quad\text{and}\quad
 \mathcal C_s(t)=1-(1-t)^{1-s/3}.
\end{equation}

\begin{theorem}[Minima of Gamow's liquid drop model with external fields]\label{classification}
Let $V,Z>0$ and $0<s<3$. Then $m_1<M\le S<\infty$.
For fixed $s$, the departing fraction $t$ determines $S$ and $Z$ by
\begin{equation}\label{splitparam}
 S=5\frac{\mathcal A\mathcal C_s'-\mathcal A'\mathcal C_s}
          {\mathcal B\mathcal C_s'-\mathcal B'\mathcal C_s}\quad\text{and}\quad
 Z=(3-s)R_S^{s-1}
     \frac{\mathcal A\mathcal B'-\mathcal A'\mathcal B}
          {\mathcal B\mathcal C_s'-\mathcal B'\mathcal C_s},
 \qquad 0<t<1/2,
\end{equation}
where the functions in \eqref{fractions} and their derivatives are evaluated at $t$.
As $t$ increases from $0$ to $1/2$, $S$ decreases
strictly from infinity to $m_1$ and $Z$ decreases strictly from infinity to zero.
At $S$ the two-ball split at infinite separation is unique, with retained volume $V_0=V_0(s,Z)=(1-t)S$
and departing volume $V_1=V_1(s,Z)=tS\in(7/5,5/2)$.

\ctitle{Case 1 \(\boldsymbol{(1\le s<3)}\).}
We have $M=S$.
\begin{masscases}
\item If $0<V\le M$, the centered ball $B_{R_V}$ is the unique minimizer.
At $V=M$, keeping $B_{R_{V_0}}$ at the origin and sending a ball of volume
$V_1$ to infinity also gives a minimizing sequence.
\item If $V>M$, the infimum is not attained.
\end{masscases}

\ctitle{Case 2 \(\boldsymbol{(0<s<1)}\).}
We have $M<S$. Minimizers exist for every $V>0$ by~\cite{ABCT1}.
Components refer to the regular open representative.
\begin{masscases}
\item If $0<V<M$, the centered ball $B_{R_V}$ is the unique minimizer.
\item If $V=M$, the centered ball and at least one nonspherical drop minimize.
Every nonspherical minimizer has a nonellipsoidal component.
\item If $V>M$, every minimizer has a nonellipsoidal component.
\end{masscases}
To leading order, the forces on a distant fragment balance at distance
$L=L(s,Z)=(V_0/(sZ))^{1/(1-s)}$.
As $Z\downarrow0$ at fixed $0<s<1$, or as $s\uparrow1$ at fixed $Z>0$,
\begin{equation}\label{bindinggap}
 S(s,Z)-M(s,Z)
 =\frac{(1-s)V_0V_1}{sL\,[b_{s,Z}'(S)-b_{s,Z}'(V_0)]}+O(L^{-2}).
\end{equation}
For all sufficiently small $Z$ in the first limit and all $s$ sufficiently
close to one in the second, every nonspherical minimizer at $M$ has
exactly two components. Their volumes are $V_0+O(L^{-1})$ and
$V_1+O(L^{-1})$, and the distance between their barycenters is asymptotic to $L$.
\end{theorem}

For fixed $Z>0$, we deduce from \eqref{bindinggap} and $V_0(1,Z)>Z$ that
\begin{equation}\label{loggap}
 \lim_{s\uparrow1}(1-s)\log\bigl(S(s,Z)-M(s,Z)\bigr)
 =\log\frac{Z}{V_0(1,Z)}<0.
\end{equation}
\endgroup

\Needspace{16\baselineskip}
For $s=1$, we compute $N_c(Z)$ from the ratio of the two radii at the first split.
\begin{corollary}[Exact binding threshold for a point nucleus]\label{ion}
For $s=1$ and every $Z>0$,
\[
 \{V>0:E_{1,Z}(V)\text{ is attained}\}=(0,N_c(Z)]
 \quad\text{and}\quad N_c(Z)=M(1,Z)=S(1,Z).
\]
\begin{masscases}
\item At the first split let $n=(V_0/V_1)^{1/3}>1$ be the ratio of the
retained radius to the departing radius. In units of the latter, the original
ball has radius $d=(1+n^3)^{1/3}$. Then
\begin{equation}\label{pointparam}
 N_c(Z)=\frac{10(n^2-n+1)^2}{4n-2+(2-n)(d-n)(d+2n)}\quad\text{and}\quad
 Z=(n-1)\left(\frac{nN_c(Z)}{n^2-n+1}-2\right).
\end{equation}
As $n$ increases from one to infinity, the charge $Z$ increases strictly
from zero to infinity. For a given $Z>0$ the unique ratio $n$ lies in
$\big((1+2Z/5)^{1/3},\,1+(2Z/5)^{1/3}\big)$ and the departing volume is
$V_1(1,Z)=N_c(Z)/(1+n^3)$.
In particular, $N_c(8)=15$ and $N_c(2)\approx7.03537892$.
\item As $Z\to\infty$,
\[
 N_c(Z)=Z+3\left(\frac{27Z}{20}\right)^{1/3}
             -\frac34+O(Z^{-1/3})\quad\text{and}\quad
 V_1(1,Z)=\frac52+O(Z^{-1/3}).
\]
\end{masscases}
\end{corollary}

La Manna~\cite{LM} asked whether the global and local critical radii coincide.
We show that they differ for every $Z>0$ in dimension three.

\begin{corollary}[Local and global minimality]\label{localgap}
For $s=1$ and every $Z>0$ the interval
\[
 N_c(Z)<V<\min_{k\ge2}\frac{(2k+1)[k(k+1)-2+Z]}{2(k-1)}
\]
is nonempty. Throughout this interval the centered ball is a strict
local minimizer in the symmetric difference distance, although the
infimum is unattained. The upper endpoint exceeds $Z$ by a quantity
asymptotic to $3(3Z/4)^{2/3}$ as $Z\to\infty$.
\end{corollary}

Which partition does a weak attraction select when $0<s<1$? Alama, Bronsard,
Choksi and Topaloglu~\cite{ABCT2} conjectured that the components of
a generalized free minimizer have equal masses. For Coulomb repulsion
in three dimensions, the third author and Shi~\cite{LS} proved this
and found the transition volumes
\begin{equation}\label{freemasses}
 m_0=0\quad\text{and}\quad
 m_k=\frac{5[k(k+1)]^{2/3}}{k^{1/3}+(k+1)^{1/3}}\quad(k\ge1).
\end{equation}
\begin{corollary}[Selection by a weak external field]\label{weakcount}
Fix $0<s<1$ and $m_{k-1}<V\le m_k$.
For all sufficiently small $Z>0$ every minimizer has exactly $k$ components.
After separate translations, each converges in volume to $B_{R_{V/k}}$ as
$Z\downarrow0$. One barycenter tends to the origin and all pairwise
distances diverge. For $k=2$ the distance between the barycenters is
asymptotic to $(V/(2sZ))^{1/(1-s)}$.
\end{corollary}
At $V=m_k$, the free partitions into $k$ and $k+1$ balls tie.
An arbitrarily weak attraction selects $k$ components.

We next explain why two balls determine $M$ for $1\le s<3$.
Replacing $Z|x|^{-s}$ in \eqref{power} by $f(|x|)$, we write
$\mathcal E_f$, $E_f(V)$ and $b_f(V)$ for the energy, its infimum and
the energy of $B_{R_V}$, respectively. We assume that
\begin{equation}\label{radialclass}
 f(r)=\int_r^\infty\frac{g(t)}{t^2}\,dt,\qquad g(r)>0\quad\text{and}\quad
 0\le-rg'(r)\le p g(r)\ \text{for a.e. }r>0,\qquad 0<p<2,
\end{equation}
where $g$ is locally absolutely continuous on $(0,\infty)$.
We set $E_f(0)=b_f(0)=E_0(0)=b_0(0)=0$ and recall that
$E_0(w)=\min_{k\ge1} k b_0(w/k)$ for $w>0$ by the third author and Shi~\cite{LS}.

\begin{theorem}[Reduction to balls in a radial field]\label{unified}
Suppose that $f$ satisfies \eqref{radialclass}. For every $V>0$,
\begin{equation}\label{envelopeintro}
 E_f(V)=\min_{0\le w\le V}\bigl\{b_f(V-w)+E_0(w)\bigr\}.
\end{equation}
Let $S_f$ be the first volume at which a positive $w$ realizes the
minimum in \eqref{envelopeintro}. Then $m_1<S_f<\infty$.
The centered ball is the unique minimizer for $0<V\le S_f$.
For $V>S_f$ the infimum is not attained.

At the first split exactly one ball departs. The volume $S_f$ is
the unique solution $V>m_1$ of the equal-area equation
\begin{equation}\label{threshold}
 \int_0^{5/2}\Bigl(b_f'(V-u)-b_0'(\max\{1,u\})\Bigr)_+\,du
 = b_0(1)-b_0'(1)=\frac35\left(\frac{4\pi}{3}\right)^{1/3}.
\end{equation}
The departing volume is the length of the interval on which the integrand is positive.
\end{theorem}

Here $a_+=\max\{a,0\}$. For $f(r)=Zr^{-s}$ with $1\le s<3$,
we have $g(r)=sZr^{1-s}$ and obtain $S_f=S(s,Z)=M(s,Z)$.

For diffuse drops, Aguirre Salazar, Alama and Bronsard conjectured that
the mass retained after splitting exceeds the total nuclear charge~\cite{AABsplit}
and that the atomic binding threshold converges to its sharp-interface
value~\cite{AAB}. We prove these conjectures in Lemma~\ref{strictretention}
and Theorem~\ref{diffusethm} below, respectively. For small interface width
$\varepsilon$ we also answer two questions from~\cite{AABsplit}. The bound
masses of an atom form an interval $(0,V_\varepsilon]$ with
$V_\varepsilon\to N_c(8Z)/8$. In the molecular case the multiplier is
strictly negative after removal of the mass term
(Corollary~\ref{negativemultiplier} below).

\begin{remark}[Range of the parameters]\label{singularfield}
For $Z<0$ and $s>0$ every minimizing sequence loses all its volume at infinity
(Remark~\ref{ranges} below). For $V,Z>0$ and $s\ge3$, the infimum is
$-\infty$ even among drops of finite attraction.
Indeed, we take centered shells of volume $V$ with inner radius $r\downarrow0$.
The perimeter and repulsion remain bounded, whereas the attraction grows
like $r^{3-s}$ for $s>3$ and $\log(1/r)$ for $s=3$. If we allow infinite
attraction, precisely the drops with this property minimize.
\end{remark}

\Needspace{6\baselineskip}
\medskip\noindent\textbf{Outline of the proof.}
In Sections~\ref{main} and~\ref{secfree} below we test the boundary equation
against the equilibrium charge. Varying the volume and the field gives
the opposite inequality for any optimal split, proving Theorem~\ref{unified}.
In Sections~\ref{seccoex} and~\ref{finish} below we use strict stability
and compactness to prove coexistence at $M$ for $0<s<1$ and complete the
classification. In Section~\ref{seclong} below we compare the components
with two balls at the same distance. Stationarity of the first split
then gives \eqref{bindinggap}.
Finally, we prove the two conjectures for diffuse drops
(Section~\ref{diffuselimit} below).\par\endgroup

\linespread{1.012}\selectfont
\setlength{\abovedisplayskip}{4.6pt plus 2pt minus 2pt}
\setlength{\belowdisplayskip}{4.6pt plus 2pt minus 2pt}
\setlength{\abovedisplayshortskip}{3pt plus 2pt}
\setlength{\belowdisplayshortskip}{4pt plus 2pt minus 1pt}

\section{Compactness and the boundary estimate}\label{main}
We first compare a drop with the ball under dilation. We then study
the part of a minimizing sequence that stays near the nucleus.
For fields satisfying \eqref{radialclass}, we derive the boundary
inequality used in Section~\ref{secfree} below.

We write $\diff$ for symmetric difference and $dS_x$ for surface measure
at $x$. We identify radial functions with their profiles, so spatial
derivatives of $f$ act on $x\mapsto f(|x|)$. For absolutely convergent integrals we set
\[
 D(\rho,\eta)=\iint_{\R^3\times\R^3}\frac{\rho(x)\eta(y)}{|x-y|}\,dx\,dy,\qquad
 D(\Omega,F)=D(\ind_\Omega,\ind_F)\quad\text{and}\quad
 A_s(\Omega)=\int_\Omega\frac{dx}{|x|^s}.
\]
Thus $\mathcal E_0(\Omega)=|\partial\Omega|+\tfrac12 D(\Omega,\Omega)$.
We denote the Newton potential by
\[
 \Phi_\rho(x)=\int_{\R^3}\frac{\rho(y)}{|x-y|}\,dy\quad\text{and}\quad
 \Phi_\Omega=\Phi_{\ind_\Omega}.
\]

\Needspace{10\baselineskip}
We divide by $R^5$ to make the Coulomb term independent of the radius.

\begin{lemma}[Dilation and attraction]\label{neutral}
Let $0<s<3$, $Z>0$ and $|F|=|B_1|$, with $F$ of finite perimeter.
For $R=R_V$ we have
\begin{equation}\label{norm}
 \frac{\EE(RF)-b_{s,Z}(V)}{R^5}
 =\frac{|\partial F|-4\pi}{R^3}
  +Z\frac{A_s(B_1)-A_s(F)}{R^{s+2}}
  -\tfrac12\bigl[D(B_1,B_1)-D(F,F)\bigr].
\end{equation}
If $F\ne B_1$, the right side decreases strictly in $R$.
Consequently, if $0<M<\infty$, the centered ball minimizes on
$(0,M]$ and is the unique minimizer on $(0,M)$.
Moreover,
\begin{equation}\label{attractionbound}
 |B_1|\bigl[A_s(B_1)-A_s(F)\bigr]
 \ge \frac{\min(s,1)}2\bigl[D(B_1,B_1)-D(F,F)\bigr],
\end{equation}
with equality only for the centered ball.
\end{lemma}
\begin{proof}
Scaling the three terms in the energy gives \eqref{norm}.
For $F\ne B_1$ and $Z>0$, we deduce from isoperimetry and strict rearrangement that
\[
 \frac{d}{dR}\frac{\EE(RF)-b_{s,Z}(|RF|)}{R^5}
 =-\frac{3(|\partial F|-4\pi)}{R^4}
   -\frac{(s+2)Z}{R^{s+3}}\bigl[A_s(B_1)-A_s(F)\bigr]<0 .
\]
Hence $\EE(R_V F)\le b_{s,Z}(V)$ implies $\EE(R_W F)<b_{s,Z}(W)$ for every $W>V$.
At $M$ we use continuity along each fixed shape.

To compare the last two terms in \eqref{norm}, we use positivity of
the Newton kernel.
For real $\rho\in L^1(\R^3)\cap L^\infty(\R^3)$ we have $-\Delta\Phi_\rho=4\pi\rho$.
For smooth compactly supported $\rho$, integration by parts and Sobolev give
$\|\nabla\Phi_\rho\|_2^2=4\pi D(\rho,\rho)\le C\|\rho\|_{6/5}\|\nabla\Phi_\rho\|_2$.
Thus by approximation in $L^{6/5}$,
\[
 D(\rho,\rho)=\int_{\R^3}\rho(x)\Phi_\rho(x)\,dx
 =\frac1{4\pi}\int_{\R^3}|\nabla\Phi_\rho(x)|^2\,dx\ge0
 \quad\text{and}\quad \bigl(D(\rho,\rho)=0\ \Longleftrightarrow\ \rho=0\bigr) .
\]
We take $\rho=\ind_F-\ind_{B_1}$. For $1<s<3$ we reduce the assertion to $s=1$ since
\[
 A_s(B_1)-A_s(F)-\bigl[A_1(B_1)-A_1(F)\bigr]
 =\int_{\R^3}\rho(x)(|x|^{-1}-|x|^{-s})\,dx\ge0 .
\]
For $0<s\le1$ we extend the neutral ball comparison of Lu and
Otto~\cite{LO}. Newton's theorem gives
\[
 r^2\frac{d}{dr}\left(\Phi_{B_1}(r)-\frac{|B_1|}{s r^s}\right)
 =|B_1|\bigl(r^{1-s}-\min\{r^3,1\}\bigr)\ge0.
\]
Using $\int_{\R^3}\rho(x)\,dx=0$, we subtract the value at $r=1$ and obtain
\[
 \begin{aligned}
 &\frac{|B_1|}{s}\bigl[A_s(B_1)-A_s(F)\bigr]
   -\tfrac12\bigl[D(B_1,B_1)-D(F,F)\bigr]\\
 &=\tfrac12 D(\rho,\rho)+\int_{\R^3}\rho(x)
   \left[\Phi_{B_1}(x)-|B_1|
      -\frac{|B_1|}{s}\bigl(|x|^{-s}-1\bigr)\right]\,dx
 \ge\tfrac12 D(\rho,\rho).
 \end{aligned}
\]
The bracket and $\rho$ are nonpositive in $B_1$ and nonnegative outside.
This proves \eqref{attractionbound}, with equality only if $\rho=0$.
\end{proof}

\Needspace{8\baselineskip}
Following Frank and Lieb \cite[Proposition 2.1 and Lemmas 2.2--2.3]{FL},
we show that the volume lost at infinity contributes exactly its free
energy. We use the same argument for both classes of fields.

\begin{lemma}[Loss of volume]\label{basic}
Let $V>0$ and let $f$ satisfy \eqref{radialclass} or be of the form
$f(r)=Zr^{-s}$ with $Z>0$ and $0<s<3$.
From any minimizing sequence $(\Omega^{(j)})$ for $E_f(V)$ we can select a
subsequence and a set $\Omega$ with $0<|\Omega|\le V$ such that
\begin{gather*}
 |(\Omega^{(j)}\diff\Omega)\cap B_a|\longrightarrow0\quad(a>0),\\*
 \displayand
 E_f(V)=\mathcal E_f(\Omega)+E_0(V-|\Omega|)
       =E_f(|\Omega|)+E_0(V-|\Omega|).
\end{gather*}
Thus $\Omega$ minimizes at its own volume. If $rf(r)\to\infty$ as
$r\to\infty$, in particular for $f(r)=Zr^{-s}$ with $0<s<1$, then
$|\Omega|=V$ and the convergence holds in $L^1(\R^3)$.
\end{lemma}

\begin{proof}
In both cases $f$ decreases to zero and is locally integrable in $\R^3$.
Indeed, \eqref{radialclass} gives $rf(r)\le g(r)\le g(1)r^{-p}$ for $r\le1$.
By rearrangement,
\[
 |\partial\Omega^{(j)}|\le\mathcal E_0(\Omega^{(j)})
 \le b_f(V)+\int_{B_{R_V}}f(|x|)\,dx+o(1)=b_0(V)+o(1).
\]
By local compactness~\cite[Corollary 12.27]{Maggi} we may assume that
$\ind_{\Omega^{(j)}}\to\ind_\Omega$ in $L^1_{\rm loc}$, where $|\Omega|\le V$.

We next estimate the energy lost at infinity. For $|G|=V$ and $a>0$, coarea gives
\[
 \int_a^{2a}\mathcal H^2(G\cap\partial B_r)\,dr
 =|G\cap(B_{2a}\sm B_a)|\le V .
\]
We choose $r\in(a,2a)$ such that $\mathcal H^2(G\cap\partial B_r)\le V/a$
and the trace formula~\cite[Chapters 15--16]{Maggi} holds. Then
\begin{equation}\label{cutestimate}
 \begin{aligned}
 &\mathcal E_f(G\cap B_r)+E_0(|G\sm B_r|)-\mathcal E_f(G)\\
 &\quad\le 2\mathcal H^2(G\cap\partial B_r)-D(G\cap B_r,G\sm B_r)
       +\int_{G\sm B_r}f(|x|)\,dx\\
 &\quad\le \frac{2V}a+Vf(a).
 \end{aligned}
\end{equation}
As $a\to\infty$, $|G\cap B_r|\to V$ and
$|\partial(G\cap B_r)|\le|\partial G|+V/a$. By dominated convergence, dilating back to volume
$V$ costs $o(1)$. Thus bounded competitors suffice.
Separating two such drops and using monotonicity of the free energy
under dilation, we obtain
\[
 E_f(V)\le E_f(v)+E_0(V-v)\quad(0\le v\le V)\quad\text{and}\quad
 0\le E_0(v+h)-E_0(v)\le b_0(h)\quad(h>0).
\]

We pass to a subsequence with $|(\Omega^{(j)}\diff\Omega)\cap B_{2j}|\le1/j$.
For $G=\Omega^{(j)}$ and $a=j$, the radius $r_j\in(j,2j)$ in \eqref{cutestimate} satisfies
\[
 |(\Omega^{(j)}\cap B_{r_j})\diff\Omega|
 \le j^{-1}+|\Omega\sm B_j|\to0 .
\]
The attraction integrals converge as well, since for any set $G$ we have
\[
 \left|\int_G f(|x|)\,dx-\int_\Omega f(|x|)\,dx\right|
 \le\int_{B_{R_{|G\diff\Omega|}}}f(|x|)\,dx \longrightarrow0
 \qquad(|G\diff\Omega|\to0).
\]
By lower semicontinuity and separation,
\[
 E_f(V)\ge\mathcal E_f(\Omega)+E_0(V-|\Omega|)
 \ge E_f(|\Omega|)+E_0(V-|\Omega|)\ge E_f(V).
\]
Centering one ball of an optimal free partition~\cite[Corollary 1.2(ii)]{LS} gives
\[
 E_f(V)\le b_f(V/k)+(k-1)b_0(V/k)
 =E_0(V)-\int_{B_{R_{V/k}}}f(|x|)\,dx<E_0(V),
\]
so $|\Omega|>0$.

Suppose $rf(r)\to\infty$ and $|\Omega|<V$. As in~\cite[proof of Theorem 1]{ABCT1},
we bring back one ball $B=B_{R_u}$ of volume $u$ from an optimal
free partition of the missing volume. To choose its center, we average
over an annulus. By Fubini and rearrangement,
\[
 \begin{aligned}
 &\int_{B_{2d}\sm B_d}\bigl[D(\Omega,B+x)+d^2|\Omega\cap(B+x)|\bigr]\,dx\\
 &\qquad\le u|\Omega|\left(\int_{B_{2d}}\frac{dx}{|x|}+d^2\right)=O(d^2).
 \end{aligned}
\]
Thus for large $d$ we can choose $d<|x|<2d$ with
$D(\Omega,B+x)+d^2|\Omega\cap(B+x)|\le C/d$.
We replace the overlap of volume $v=|\Omega\cap(B+x)|$ by a ball at
infinity. By subadditivity of perimeter and $B+x\subset B_{3d}$,
\[
 \begin{aligned}
 E_f(V)
 &\le\mathcal E_f(\Omega)+E_0(V-|\Omega|)+D(\Omega,B+x)
       -(u-v)f(3d)+b_0(v)\\
 &\le E_f(V)+C/d-(u-v)f(3d)+O(d^{-2})<E_f(V)
 \end{aligned}
\]
for large $d$. Hence $|\Omega|=V$ and local convergence is global.
\end{proof}

\begin{remark}[Repulsive fields]\label{ranges}
For $Z<0$ and $s>0$ we have $\ez(V)=E_0(V)$ and the infimum is never
attained. Every minimizing sequence satisfies
$|\Omega^{(j)}\cap B_a|\to0$ for each fixed $a>0$.
\end{remark}
\begin{proof}
For each bounded competitor $G$ of volume $V$,
$\EE(G+h)\to\mathcal E_0(G)$ as $|h|\to\infty$.
Using the truncation in Lemma~\ref{basic}, we obtain $\ez(V)\le E_0(V)$.
Conversely, for $|\Omega|=V$ we have
\[
 \EE(\Omega)-E_0(V)\ge |Z|\int_\Omega\frac{dx}{|x|^s}
 \ge \frac{|Z|}{a^s}|\Omega\cap B_a|,\qquad a>0 .
\]
Passing to the limit along a minimizing sequence proves both assertions.
\end{proof}

\Needspace{9\baselineskip}
We next derive the boundary equation and prove connectedness under \eqref{radialclass}.
We allow either \eqref{radialclass} or $f(r)=Zr^{-s}$ with $0<s<3$ and $Z>0$.
In both cases $4\pi g(r)=-4\pi r^2 f'(r)$ is the flux of $-\nabla f$ across $\partial B_r$.

\begin{prop}[Regularity and connectedness]\label{boundarygeometry}
Every minimizer $\Omega$ of $\mathcal E_f$ at volume $V>0$ has a bounded
open representative with finitely many components whose closures are disjoint.
\begin{masscases}
\item Away from zero the boundary is $C^{3,\alpha}$ for every $0<\alpha<1$.
With $H$ the sum of the principal curvatures (positive on a sphere)
and $\lambda$ the volume multiplier, we have
\begin{gather}
 H(x)+\Phi_\Omega(x)-f(|x|)=\lambda\qquad(x\in\partial\Omega\sm\{0\}),\notag\\*
 \displayand
 3V\lambda=2|\partial\Omega|+\tfrac52 D(\Omega,\Omega)
  -\int_\Omega\bigl(3f(|x|)+|x|f'(|x|)\bigr)\,dx .\label{EL}
\end{gather}
For a power field the integral equals $(3-s)ZA_s(\Omega)$.
\item For $f(r)=Zr^{-s}$ with $0<s<1$ the boundary is $C^{1,\alpha}$
even at zero for every $0<\alpha<(1-s)/2$.
\item Under \eqref{radialclass} the drop is connected, the origin belongs
to its interior and the whole boundary is $C^{3,\alpha}$ for every $0<\alpha<1$.
\end{masscases}
\end{prop}

\begin{proof}
\textit{Step 1. Local perimeter comparison.}
We first derive a local perimeter estimate. Under \eqref{radialclass}
we have $(r/t)^p g(r)\le g(t)\le g(r)$ for $t\ge r$. It follows that
\[
 \frac{g(r)}{1+p}\le r\int_r^\infty\frac{g(t)}{t^2}\,dt=rf(r)\le g(r)
 \quad\text{and}\quad
 \Delta f=\frac{(r^2 f')'}{r^2}=-\frac{g'(r)}{r^2}\ge0
 \quad(r>0)
\]
in the weak sense. Thus $f(r)=O(r^{-1-p})$ at zero and
$f\in C^{1,1}_{\rm loc}(0,\infty)$. In both classes $|rf'|\le3f$.

For a competitor $G$ of positive volume we set $a=(V/|G|)^{1/3}$.
Since $|aG|=V$, we obtain by minimality
\begin{equation}\label{rescaledcomparison}
 a^{-2}\mathcal E_f(\Omega)\le|\partial G|+\tfrac{a^3}2D(G,G)
      -\int_G a f(a|x|)\,dx .
\end{equation}
If $|G\diff\Omega|\le V/8$, then $|a-1|\le C|G\diff\Omega|/V$. Thus
\begin{gather*}
 |af(ar)-f(r)|
 =\left|\int_1^a\bigl(f(tr)+trf'(tr)\bigr)\,dt\right|
 \le C|a-1|f(r),\\*
 \displayand
 |D(G,G)-D(\Omega,\Omega)|
 \le \|\Phi_G+\Phi_\Omega\|_\infty |G\diff\Omega|
 \le C|G\diff\Omega| .
\end{gather*}
By rearrangement,
\[
 -\int_{B_{R_V}}f(|x|)\,dx\le -\int_\Omega f(|x|)\,dx
 \le\mathcal E_f(\Omega)\le b_f(V).
\]
Using these bounds in \eqref{rescaledcomparison}, we obtain
\begin{equation}\label{signedlocal}
 |\partial\Omega|\le|\partial G|+C|G\diff\Omega|
 +\int_{\Omega\sm G}f(|x|)\,dx-\int_{G\sm\Omega}f(|x|)\,dx .
\end{equation}
Here $C$ is uniform for $V$ in compact subintervals of $(0,\infty)$
provided $\int_{B_{R_{2V}}}f(|x|)\,dx$ stays bounded.

\smallskip\noindent\textit{Step 2. Regularity and the boundary equation.}
Away from zero the perimeter error in \eqref{signedlocal} is locally
$O(|G\diff\Omega|)$. In dimension three, the support of the perimeter
measure is therefore locally $C^{1,\alpha}$ off the origin, for some
$\alpha>0$, by~\cite[Theorems 21.11, 26.5 and 28.1]{Maggi}.
This support is null. We take the open representative formed by the balls
on which $\ind_\Omega=1$ a.e. Then
$\partial\Omega=\operatorname{supp}|\nabla\ind_\Omega|$.
Outside $B_{1/2}$ the comparison constant is uniform. Thus the density
estimate gives, for disjoint balls $B_t(x_i)$ with
$x_i\in\partial\Omega\sm B_1$ and fixed small $t$,
\[
 \frac{Nt^3}{C}\le\sum_{i=1}^{N}|\Omega\cap B_t(x_i)|\le V .
\]
Hence $\partial\Omega$ is bounded, and so is $\Omega$ by finite volume.
If $0<s<1$ and $G\diff\Omega\subset B_t(x)$,
\[
 |\partial\Omega|-|\partial G|
 \le Ct^3+Z\int_{B_t}|y|^{-s}\,dy
 = Ct^3+\frac{4\pi Z}{3-s}t^{3-s}
 =o(t^{2+2\alpha})\qquad(0<\alpha<(1-s)/2).
\]
We obtain (ii) by Tamanini's theorem~\cite[Theorem 1]{Tam} in the
form of \cite[Theorem 5.5]{MT}.

To prove (i) we consider $G_t=(\mathrm{Id}+tX)\Omega$ for
$X\in C_c^\infty(\R^3\sm\{0\};\R^3)$. Writing $a(t)=(V/|G_t|)^{1/3}$
and denoting the outer normal by $\nu$, we have
\begin{gather*}
 3Va'(0)=-\int_{\partial\Omega}X(x)\cdot\nu(x)\,dS_x,\\*
 \displayand
 \begin{aligned}
  3V\lambda&=\left.\frac{d}{da}\mathcal E_f(a\Omega)\right|_{a=1}\\
 &=2|\partial\Omega|+\tfrac52D(\Omega,\Omega)
     -\int_\Omega\bigl(3f(|x|)+|x|f'(|x|)\bigr)\,dx .
 \end{aligned}
\end{gather*}
We differentiate at $t=0$ and use minimality to get
\[
 \begin{aligned}
 0&=\left.\frac{d}{dt}\mathcal E_f(a(t)G_t)\right|_{t=0}\\
  &=\int_{\partial\Omega}\bigl[\Div_{\partial\Omega} X(x)+
          (\Phi_\Omega(x)-f(|x|))X(x)\cdot\nu(x)\bigr]\,dS_x+3V\lambda a'(0)\\
  &=\int_{\partial\Omega}\bigl[\Div_{\partial\Omega} X(x)+
          (\Phi_\Omega(x)-f(|x|)-\lambda)X(x)\cdot\nu(x)\bigr]\,dS_x .
 \end{aligned}
\]
This proves \eqref{EL} in weak form. Since $-\Delta\Phi_\Omega=4\pi\ind_\Omega$,
we have $\Phi_\Omega\in C^{1,\alpha}_{\rm loc}$ for every $\alpha<1$.
Local Schauder estimates for the mean curvature equation first give
$C^{2,\alpha}$ graphs. Their gradients are now locally Lipschitz.
Applying the estimates to the differentiated equation gives
$C^{3,\alpha}$ regularity for every $\alpha<1$.

\smallskip\noindent\textit{Step 3. Exclusion of the origin from the boundary.}
Assume \eqref{radialclass}. To prove (iii), suppose first that
$0\in\partial\Omega$. We shall derive two incompatible
estimates for the curvature near zero. By \eqref{signedlocal} with
$G=\Omega\cup B_t(x)$ and submodularity, we have
\[
 |\partial(\Omega\cap B_t(x))|+
 \int_{B_t(x)\sm\Omega}(f(|y|)-C)\,dy\le4\pi t^2 .
\]
For small $t$, $\mathcal H^2(\partial\Omega\cap B_t(x))\le 4\pi t^2+Ct^3$.
Fixing such a $t$ and summing over dyadic shells, we obtain
\[
 \begin{aligned}
 \int_{\partial\Omega}\frac{dS_y}{|x-y|}
 &\le \frac{|\partial\Omega|}{t}
  +\sum_{j=0}^\infty\frac{2^{j+1}}{t}\,
    \mathcal H^2(\partial\Omega\cap B_{2^{-j}t}(x))\\
 &\le \frac{|\partial\Omega|}{t}+Ct\sum_{j=0}^\infty2^{-j}
 \qquad(x\in\R^3).
 \end{aligned}
\]
At $x=0$ we obtain by isoperimetry
\[
 (f(t)-C)|B_t\sm\Omega|
 \le4\pi t^2-|\partial(\Omega\cap B_t)|
 \le\frac3t|B_t\sm\Omega|.
\]
Indeed, $1-a^{2/3}\le1-a$ for $a=|\Omega\cap B_t|/|B_t|\le1$.
Since $|B_t\sm\Omega|>0$, we obtain $g(t)\le(1+p)tf(t)\le(1+p)(3+Ct)$.
By \eqref{EL} and monotone convergence, as $x\to0$ along $\partial\Omega$ we have
\[
 |x|H(x)=|x|f(|x|)+O(|x|)=\int_1^\infty\frac{g(t|x|)}{t^2}\,dt+O(|x|)
 \longrightarrow g(0+)\in(0,\infty).
\]

To compute the second variation, we choose a smooth radial cutoff
$0\le\eta_\varepsilon\le1$ vanishing on
$B_\varepsilon$, equal to one outside $B_{2\varepsilon}$, with
$|\eta_\varepsilon'|\le C/\varepsilon$. For a fixed smooth radial bump
$\psi$ supported away from zero with $\int_{\partial\Omega}\psi(x)\,dS_x=1$, we put
\[
 \phi(x)=\eta_\varepsilon(x)-\psi(x)\int_{\partial\Omega}\eta_\varepsilon(y)\,dS_y .
\]
Then $\int_{\partial\Omega}\phi(x)\,dS_x=0$ and $\|\phi\|_\infty\le C$.
The area bound and $g'\le0$ give
\begin{gather*}
 \int_{\partial\Omega}|\nabla_{\partial\Omega}\phi(x)|^2\,dS_x
 \le C+C\varepsilon^{-2}\mathcal H^2(\partial\Omega\cap B_{2\varepsilon})\le C,\\*
 \displayand
 -\int_{\partial\Omega}\phi(x)^2\partial_\nu f(x)\,dS_x
 =\int_\Omega\frac{(\phi^2g)'(|x|)}{|x|^2}\,dx
 \le4\pi g(0+)\int_0^\infty |(\phi^2)'(r)|\,dr\le C .
\end{gather*}

For fixed $\varepsilon$, $\operatorname{supp}\phi\cap\partial\Omega$ is compact and
misses zero. In a tubular neighborhood of this set we form the normal graph
$x+t\phi(x)\nu(x)$ and rescale the deformed set $G_t$ by
$a(t)=(V/|G_t|)^{1/3}$. The normal
Jacobian is $(1+z\kappa_1)(1+z\kappa_2)=1+zH+z^2K$, where
$\kappa_1,\kappa_2$ are the principal curvatures and $K=\kappa_1\kappa_2$.
Hence
\begin{gather*}
 |G_t|-V
 =\int_{\partial\Omega}\int_0^{t\phi(x)}(1+zH(x)+z^2K(x))\,dz\,dS_x
 =\frac{t^2}{2}\int_{\partial\Omega}H(x)\phi(x)^2\,dS_x+O(t^3),\\*
 \displayand
 \begin{aligned}
 |\partial G_t|-|\partial\Omega|
 &=t\int_{\partial\Omega}H(x)\phi(x)\,dS_x\\
 &\quad+\frac{t^2}{2}\int_{\partial\Omega}
   \bigl(|\nabla_{\partial\Omega}\phi(x)|^2+2K(x)\phi(x)^2\bigr)\,dS_x+O(t^3).
 \end{aligned}
\end{gather*}
By bilinearity we have
\[
 \begin{aligned}
 &\tfrac12\bigl[D(G_t,G_t)-D(\Omega,\Omega)\bigr]
       -\int_{\R^3}\bigl(\ind_{G_t}(x)-\ind_\Omega(x)\bigr)f(|x|)\,dx\\
 &\quad=\int_{\partial\Omega}\int_0^{t\phi(x)}
      \bigl[\Phi_\Omega(x+z\nu(x))-f(|x+z\nu(x)|)\bigr]
      (1+zH(x)+z^2K(x))\,dz\,dS_x\\
 &\qquad+\tfrac12D(\ind_{G_t}-\ind_\Omega,\ind_{G_t}-\ind_\Omega).
 \end{aligned}
\]
Normal projection is Lipschitz near $\operatorname{supp}\phi\cap\partial\Omega$.
Thus $|x+z\nu(x)-y-w\nu(y)|^{-1}\le C|x-y|^{-1}$ in the two layers.
By the surface potential estimate and dominated convergence, we get
\[
 \lim_{t\to0}\frac{D(\ind_{G_t}-\ind_\Omega,\ind_{G_t}-\ind_\Omega)}{t^2}
 =\iint_{\partial\Omega\times\partial\Omega}
       \frac{\phi(x)\phi(y)}{|x-y|}\,dS_x\,dS_y .
\]
Since $a(t)-1=O(t^2)$, only the first dilation derivative is needed.
By $|rf'(r)|\le3f(r)$ and dominated convergence, this derivative at
$aG_t$ tends to $3V\lambda$ as $(a,t)\to(1,0)$. Thus
\[
 \mathcal E_f(a(t)G_t)-\mathcal E_f(G_t)
 =3V\lambda(a(t)-1)+o(t^2)
 =-\lambda(|G_t|-V)+o(t^2).
\]
Using minimality and \eqref{EL}, we obtain
\[
 \begin{aligned}
 0&\le\lim_{t\to0}\frac{2}{t^2}
 \bigl[\mathcal E_f(G_t)-\mathcal E_f(\Omega)-\lambda(|G_t|-V)\bigr]\\
 &=\int_{\partial\Omega}|\nabla_{\partial\Omega}\phi(x)|^2\,dS_x
   +\int_{\partial\Omega}\bigl[\partial_\nu(\Phi_\Omega-f)(x)+2K(x)\bigr]\phi(x)^2\,dS_x\\
 &\quad+\int_{\partial\Omega}H(x)\bigl[\Phi_\Omega(x)-f(|x|)-\lambda\bigr]\phi(x)^2\,dS_x\\
 &\quad+\iint_{\partial\Omega\times\partial\Omega}
          \frac{\phi(x)\phi(y)}{|x-y|}\,dS_x\,dS_y .
 \end{aligned}
\]
Using $2K+H(\Phi_\Omega-f-\lambda)=2K-H^2\le-H^2/2$, we obtain
\[
 \begin{aligned}
 \tfrac12\int_{\partial\Omega}H(x)^2\phi(x)^2\,dS_x
 &\le \int_{\partial\Omega}
       \bigl(|\nabla_{\partial\Omega}\phi(x)|^2-\phi(x)^2\partial_\nu f(x)\bigr)\,dS_x\\
 &\quad+|\partial\Omega|\|\phi\|_\infty^2
 \left(\|\nabla\Phi_\Omega\|_\infty+
     \sup_{x\in\R^3}\int_{\partial\Omega}\frac{dS_y}{|x-y|}\right)\le C .
 \end{aligned}
\]
As $\varepsilon\downarrow0$, $\phi\to1$ off $\operatorname{supp}\psi\cup\{0\}$.
By Fatou's lemma and regularity on $\operatorname{supp}\psi$ we have
$H\in L^2(\partial\Omega)$.

We now take $x\in\partial\Omega$ with $r=|x|\downarrow0$. Such points exist since
$0\in\operatorname{supp}|\nabla\ind_\Omega|$ and $|\nabla\ind_\Omega|(\{0\})=0$.
In $B_{r/2}(x)$ we have $f\le2g(0+)/r$. Rescaling \eqref{signedlocal}
to $B_{1/2}$ gives a uniform perimeter error $C$ times the changed volume.
The perimeter density estimate~\cite[Theorem 21.11]{Maggi} at a fixed
sufficiently small rescaled radius, together with $|y|H(y)\to g(0+)>0$, gives
\[
 o(1)=\int_{\partial\Omega\cap B_{2r}}H(y)^2\,dS_y
 \ge\int_{\partial\Omega\cap B_{r/4}(x)}H(y)^2\,dS_y
 \ge\frac{\mathcal H^2(\partial\Omega\cap B_{r/4}(x))}{Cr^2}\ge\frac1{C^2}>0 .
\]
This contradiction proves that $0\notin\partial\Omega$.

\smallskip\noindent\textit{Step 4. Connectedness.}
In both classes the local graph property now holds everywhere.
By compactness, $\Omega$ has finitely many components with disjoint closures.
Assume \eqref{radialclass} and suppose that $0\notin\overline{\Omega_1}$
for some component $\Omega_1$.
We translate $\overline{\Omega_1}$ until it first meets
$\{0\}\cup\overline{\Omega\sm \Omega_1}$. We denote a shortest such translation
by $h_*$ and set $\Omega(h)=(\Omega\sm\Omega_1)\cup(\Omega_1+h)$.
For $|h|<|h_*|$ we have
\begin{gather*}
 \begin{aligned}
  0&\le\mathcal E_f(\Omega(h))-\mathcal E_f(\Omega)\\
 &=\int_{\Omega_1}\bigl[\Phi_{\Omega\sm \Omega_1}(x+h)-f(|x+h|)-\Phi_{\Omega\sm \Omega_1}(x)+f(|x|)\bigr]\,dx,
 \end{aligned}\\*
 \displayand
 \Delta_h\mathcal E_f(\Omega(h))=-\int_{\Omega_1}\Delta f(x+h)\,dx\le0 .
\end{gather*}
By the strong minimum principle and lower semicontinuity we have
\[
 \mathcal E_f(\Omega)\le\mathcal E_f(\Omega(h_*))
 \le\liminf_{\tau\uparrow1}\mathcal E_f(\Omega(\tau h_*))
 =\mathcal E_f(\Omega).
\]
Continuity of the potential terms gives
$|\partial\Omega(h_*)|=|\partial(\Omega\sm \Omega_1)|+|\partial\Omega_1|$.
By subadditivity the perimeter measures also add. Thus a contact point
$x_*$ belongs to the support of the new perimeter measure, so
$x_*\ne0$ by Step~3. The contact must be between two components. At contact the two tangent half-spaces are opposite, giving
\[
 \frac12=\lim_{t\downarrow0}\frac{|\Omega(h_*)\cap B_t(x_*)|}{|B_t|}
 =\lim_{t\downarrow0}
 \frac{|(\Omega_1+h_*)\cap B_t(x_*)|+|(\Omega\sm \Omega_1)\cap B_t(x_*)|}{|B_t|}
 =\frac12+\frac12 ,
\]
a contradiction.
\end{proof}

\Needspace{10\baselineskip}
We adapt the density argument of Lu and Otto~\cite[Lemma 4]{LO2014}
to each component and to the complement.

\begin{lemma}[Uniform density estimate]\label{density}
Let $\Omega$ be a minimizer as in Proposition~\ref{boundarygeometry}.
Fix $x\in\R^3$ and let $E$ be $\Omega$, one of its components, or
$\R^3\sm\Omega$. Set
\[
 G_r=\Omega\diff(E\cap B_r(x))
 \quad\text{and}\quad w(r)=|E\cap B_r(x)|.
\]
For almost every $r$ with $0<w(r)\le V/8$,
\begin{equation}\label{densitycut}
 4\pi R_{w(r)}^2
 \le 2w'(r)+Cw(r)+\int_{\Omega\sm G_r}f(|y|)\,dy
 \le 2w'(r)+Cw(r)+\int_{B_{R_{w(r)}}}f(|y|)\,dy .
\end{equation}
The constant $C$ is uniform for $V$ in compact subintervals of
$(0,\infty)$ when $\int_{B_{R_{2V}}}f(|y|)\,dy$ is uniformly bounded.
If $0<w(r)\le V/8$ and
\[
 Cw(r)+\int_{\Omega\sm G_r}f(|y|)\,dy\le2\pi R_{w(r)}^2
 \qquad\text{for a.e. }r\in(0,t),
\]
then $|E\cap B_t(x)|\ge |B_{t/4}|$.
\end{lemma}
\begin{proof}
We remove $E\cap B_r(x)$ when $E\subseteq\Omega$ and fill the ball
when $E=\R^3\sm\Omega$. Since the components have disjoint closures,
the trace formula gives, for almost every $r$,
\begin{gather*}
 |\partial(E\cap B_r(x))|=\mathcal H^2(\partial E\cap B_r(x))+w'(r),\\*
 \displayand
 |\partial G_r|=|\partial\Omega|-\mathcal H^2(\partial E\cap B_r(x))+w'(r).
\end{gather*}
By isoperimetry and \eqref{signedlocal},
\[
 \begin{aligned}
 4\pi R_{w(r)}^2
 &\le|\partial(E\cap B_r(x))|
 =2w'(r)+|\partial\Omega|-|\partial G_r|\\
 &\le 2w'(r)+Cw(r)+\int_{\Omega\sm G_r}f(|y|)\,dy .
 \end{aligned}
\]
Rearrangement gives the last bound in \eqref{densitycut}.
Under the additional assumption, we obtain
\[
 2w'(r)\ge2\pi R_{w(r)}^2
 \quad\Longrightarrow\quad
 \frac{d}{dr}R_{w(r)}=\frac{w'(r)}{4\pi R_{w(r)}^2}\ge\frac14.
\]
Integrating from $\varepsilon$ to $t$ and letting $\varepsilon\downarrow0$
gives $R_{w(t)}\ge t/4$.
\end{proof}

\Needspace{8\baselineskip}
We use the equilibrium charge twice. Its potential controls the volume
inside each ball. Testing the boundary equation against this charge
reduces the Coulomb term to the volume of the drop.

For a bounded open set $F$ with $C^2$ boundary, let $U$ be its equilibrium potential. Thus $U=1$ on $\overline F$ and in its
bounded holes, $\Delta U=0$ in the unbounded component of the complement
and $U\to0$ at infinity. We write $d\gamma=dS/(4\pi)$ and denote by
$\sigma$ the exterior trace of $|\nabla U|$ on $\partial F$.
In particular, $\sigma=0$ on the boundaries of the holes.

\Needspace{16\baselineskip}
\begin{lemma}[Equilibrium charge]\label{equilibrium}
Let $F\subset\R^3$ be a nonempty bounded open set with $C^2$ boundary.
\begin{masscases}
\item \textup{Spherical means.} For $y\in\R^3$ and $t>0$,
\begin{equation}\label{layer}
 U(y)=\int_{\partial F}\frac{\sigma(x)}{|x-y|}\,d\gamma(x)
 \quad\text{and}\quad
 t\int_{\sph}U(t\theta)\,d\gamma(\theta)\ge R_{|F\cap B_t|}.
\end{equation}
\item \textup{Boundary estimate for a minimizer.} Let $\Omega$
minimize $\mathcal E_f$ at volume $V>0$ under \eqref{radialclass}.
Set $R=R_V$, $F=R^{-1}\Omega$, $f_R(r)=Rf(Rr)$ and $\ell=R\lambda$,
with $\lambda$ as in \eqref{EL}. Then
\begin{equation}\label{curvature}
 U(0)=1,\qquad
 \int_{\partial F}\sigma(x)\,d\gamma(x)\ge1
 \quad\text{and}\quad
 \int_{\partial F}\sigma(x)^2\,d\gamma(x)\ge1 .
\end{equation}
The weighted boundary inequality is
\begin{equation}\label{circle}
 \int_{\partial F}\bigl(\ell+f_R(|x|)-4\sigma(x)\bigr)\sigma(x)\,d\gamma(x)
 \ge V-2 .
\end{equation}
\end{masscases}
\end{lemma}
\begin{proof}
\textit{(i)} Since $-\Delta U=4\pi\sigma\,d\gamma$ in distributions and
$U$ vanishes at infinity, the Newton representation gives the first
identity in \eqref{layer}.

To bound the total charge we use the radius $r(a)=R_{|\{U>a\}|}$.
At each regular level $0<a<1$, flux conservation and coarea give
\[
 \begin{aligned}
 \left(\int_{\partial F}\sigma(x)\,d\gamma(x)\right)
 \frac{d}{da}\frac1{r(a)}
 &=\frac{\displaystyle\int_{\{U=a\}}|\nabla U(x)|\,dS_x
          \displaystyle\int_{\{U=a\}}\frac{dS_y}{|\nabla U(y)|}}
        {(4\pi r(a)^2)^2}\\
 &\ge\frac{\mathcal H^2(\{U=a\})^2}{(4\pi r(a)^2)^2}\ge1
 \end{aligned}
\]
by Cauchy--Schwarz and isoperimetry. Almost every level is regular by
Sard's theorem. Since $U>0$ and $U=1$ on $F$, the increasing function
$1/r(a)$ starts at zero and never exceeds $1/R_{|F|}$. Hence
\[
 1\le\left(\int_{\partial F}\sigma(x)\,d\gamma(x)\right)
       \int_0^1\frac{d}{da}\frac1{r(a)}\,da
 \le \frac1{R_{|F|}}\int_{\partial F}\sigma(x)\,d\gamma(x).
\]
If $F\cap B_t$ is empty, the bound is immediate. Otherwise take a smooth
open set $G$ compactly contained in $F\cap B_t$. Its equilibrium
potential satisfies $U_G\le U$ by the maximum principle.
By Newton's theorem,
\[
 t\int_{\sph}U(t\theta)\,d\gamma(\theta)
 \ge t\int_{\sph}U_G(t\theta)\,d\gamma(\theta)
 =\int_{\partial G}|\nabla U_G(x)|\,d\gamma(x)\ge R_{|G|}.
\]
Taking the supremum over $G$ proves \eqref{layer}.

\smallskip\noindent\textit{(ii)} By Proposition~\ref{boundarygeometry},
$F$ is connected, $0\in F$ and $\partial F$ is $C^{3,\alpha}$.
Hence $U(0)=1$, and the charge bound gives the first inequality in
\eqref{curvature} since $|F|=|B_1|$.
After filling the holes, both the body and its exterior are connected.
The Hopf lemma makes the outer boundary a regular level. We apply
Chodosh and Gianocca~\cite[Lemma 2.1 at $t=1$]{CG} and Agostiniani
and Mazzieri~\cite[Theorem 1.1(ii) and (1.6) with $n=3$, $\beta=1$]{AM}.
Since $\sigma$ vanishes on the inner boundaries, we obtain
\[
 \int_{\partial F}H(x)\sigma(x)\,d\gamma(x)
 \ge4\int_{\partial F}\sigma(x)^2\,d\gamma(x)-2
 \quad\text{and}\quad
 \int_{\partial F}\sigma(x)^2\,d\gamma(x)\ge1 ,
\]
where $H$ is the sum of the principal curvatures of $\partial F$.

We now test \eqref{EL} with the equilibrium charge as in
Chodosh and Gianocca~\cite[Section 2]{CG}. Since
$H(x)=R H_{\partial\Omega}(Rx)$ and $\Phi_\Omega(Rx)=R^2\Phi_F(x)$,
\[
 H(x)+R^3\Phi_F(x)=\ell+f_R(|x|),\qquad x\in\partial F.
\]
By \eqref{layer} and symmetry of the kernel~\cite[Lemma 2.3]{CG},
\[
 \begin{aligned}
 \int_{\partial F}\bigl(\ell+f_R(|x|)-H(x)\bigr)\sigma(x)\,d\gamma(x)
 &=R^3\int_F\int_{\partial F}\frac{\sigma(x)}{|x-y|}\,d\gamma(x)\,dy\\
 &=R^3\int_F U(y)\,dy=R^3|F|=V .
 \end{aligned}
\]
The curvature bound gives \eqref{circle}.
\end{proof}

\Needspace{8\baselineskip}
We now estimate the boundary terms in \eqref{circle} using the excess
area and the loss of Coulomb attraction.

\begin{lemma}[The boundary inequality]\label{flux}
In Lemma~\ref{equilibrium}\textup{(ii)}, let
$\delta=\gamma(\partial F)-1=|\partial\Omega|/(4\pi R^2)-1$.
For any $\bar\ell\ge\max\{0,\ell\}$ we have
\begin{equation}\label{radial}
 V+2-\int_{\partial F}\sigma(x)f_R(|x|)\,d\gamma(x)-\ell
 \le c\delta+2(c-4)_+\left(1-\frac{A_1(F)}{2\pi}\right),
 \qquad c=\max\left\{\frac{\bar\ell}2,\frac{\bar\ell^2}{16}\right\}.
\end{equation}
\end{lemma}
\begin{proof}
Since $\bar\ell\ge\ell$, we obtain from \eqref{curvature} and \eqref{circle}
\[
 V+2-\int_{\partial F}\sigma(x)f_R(|x|)\,d\gamma(x)-\ell
 \le\bar\ell\left(\int_{\partial F}\sigma(x)\,d\gamma(x)-1\right)
   -4\left(\int_{\partial F}\sigma(x)^2\,d\gamma(x)-1\right).
\]
For $\bar\ell\le8$, we use $2\sigma\le1+\sigma^2$ and \eqref{curvature}
to bound the right side by
\[
 \frac{\bar\ell}2\delta-
 \left(4-\frac{\bar\ell}2\right)\left(\int_{\partial F}\sigma(x)^2\,d\gamma(x)-1\right)
 \le c\delta .
\]
For $\bar\ell>8$, we instead complete the square and write the right side as
\[
 4\delta+(\bar\ell-8)\left(\int_{\partial F}\sigma(x)\,d\gamma(x)-1\right)
 -4\int_{\partial F}(\sigma(x)-1)^2\,d\gamma(x).
\]
We put $\chi(r)=(r-1)/\max\{1,r\}$. Since $U(0)=1$ and $1-1/r\le\chi(r)$,
\[
 \int_{\partial F}\sigma(x)\,d\gamma(x)-1
 =\int_{\partial F}\sigma(x)(1-1/|x|)\,d\gamma(x)
 \le\int_{\partial F}\sigma(x)\chi(|x|)\,d\gamma(x).
\]
Completing the square, we have
\[
 (\bar\ell-8)\sigma \chi(r)-4(\sigma-1)^2
 \le (\bar\ell-8)\chi(r)+\frac{(\bar\ell-8)^2}{16}\chi(r)^2 .
\]
We estimate the two moments by the same comparison. For $j=1,2$,
\[
 \Div\left((1-\chi(r)^j)\frac{x}{r}\right)-\frac4r-(j-4)
 =\begin{cases}
 -4(j-1)(1-r)^2/r,&r<1,\\
 (r-1)((4-j)r-j)/r^2,&r>1 .
 \end{cases}
\]
The right side has the sign of $r-1$ or vanishes. The constant
$j-4$ cancels on subtracting the integrals over $F$ and $B_1$.
Since $1-\chi(r)^j\ge0$ and $\chi(1)=0$, we apply the divergence
theorem off $B_\varepsilon$ and let $\varepsilon\downarrow0$. The flux
across $\partial B_\varepsilon$ is $O(\varepsilon^2)$. Thus
\begin{gather*}
 \begin{aligned}
 \int_{\partial F}(1-\chi(|x|)^j)\,d\gamma(x)
 &\ge \frac1{4\pi}\int_F\Div\left((1-\chi(|x|)^j)\frac{x}{|x|}\right)\,dx\\
 &\ge 1+\frac{A_1(F)-A_1(B_1)}{\pi},
 \end{aligned}\\*
 \displayand
 \int_{\partial F}\chi(|x|)^j\,d\gamma(x)
 \le\delta+2\left(1-\frac{A_1(F)}{2\pi}\right).
\end{gather*}
Hence
\[
 \begin{aligned}
 &V+2-\int_{\partial F}\sigma(x)f_R(|x|)\,d\gamma(x)-\ell\\
 &\quad\le 4\delta+\left(\bar\ell-8+\frac{(\bar\ell-8)^2}{16}\right)
     \left[\delta+2\left(1-\frac{A_1(F)}{2\pi}\right)\right]\\
 &\quad=c\delta+2(c-4)\left(1-\frac{A_1(F)}{2\pi}\right).
 \end{aligned}
\]
\end{proof}

\section{Splitting and comparison with balls}\label{secfree}
\subsection{The first split and the equal-area rule}\label{secpart}
We first compare the ball with two balls at infinite separation for
both classes of fields. Under \eqref{radialclass} we then determine
the optimal number of balls. In Section~\ref{sectransfer} below we
show that no drop has lower energy.

We call a family $(\Omega_1,\ldots,\Omega_k)$ of drops of positive
volume a generalized free minimizer of volume $w$ if
\[
 \sum_{i=1}^k|\Omega_i|=w\quad\text{and}\quad
 \sum_{i=1}^k\mathcal E_0(\Omega_i)=E_0(w).
\]
For the free problem we use the classification of minimizers by Chodosh
and Gianocca~\cite{CG} and of optimal partitions by the third author and Shi~\cite{LS}.

\begin{lemma}[Free partitions and comparison with the ball]\label{freecomparison}
For every $w>0$,
\begin{equation}\label{free}
 E_0(w)=\min_{k\ge1} k b_0(w/k)\quad\text{and}\quad
 \bigl(k\text{ is optimal}\ \Longleftrightarrow\ m_{k-1}\le w\le m_k\bigr).
\end{equation}
Each minimizing family of $k$ drops consists of balls of volume $w/k$.
For $F$ of finite perimeter with $|F|=|B_1|$, $V,Z>0$ and $0<s<3$, we have
\begin{equation}\label{deficits}
 \frac{\EE(R_V F)-b_{s,Z}(V)}{R_V^2}
 \ge \frac{m_1+\min\{s,1\}ZR_V^{1-s}-V}{2|B_1|}
       \bigl[D(B_1,B_1)-D(F,F)\bigr].
\end{equation}
Equality holds only for $F=B_1$. In particular, $M>m_1$.
\end{lemma}
\begin{proof}
By \cite[Theorem 1.1]{CG} and \cite[Corollary 1.2 and (1.5)]{LS}, the optimal free
partitions consist of equal balls. To pass from
\cite[(1.1)]{LS} at zero screening to our normalization, we use
\[
 |\partial(2^{-1/3}\Omega)|+D(2^{-1/3}\Omega,2^{-1/3}\Omega)
 =2^{-2/3}\mathcal E_0(\Omega).
\]
To identify the transition volumes we compare consecutive counts and find
\[
 \frac{k b_0(w/k)-(k+1)b_0(w/(k+1))}{4\pi R_w^2}
 =\frac{k^{-2/3}-(k+1)^{-2/3}}5
  \left(w-\frac{5[k(k+1)]^{2/3}}{k^{1/3}+(k+1)^{1/3}}\right).
\]
The transition volumes $m_k$ increase strictly with $k$, so this proves
\eqref{free}, including the tie at $w=m_k$.

At $w=m_1$ the free ball minimizes by \eqref{free}. For $|F|=|B_1|$
we therefore obtain from \eqref{norm} with $Z=0$
\[
 |\partial F|-4\pi\ge\frac{m_1}{2|B_1|}
       \bigl[D(B_1,B_1)-D(F,F)\bigr].
\]
Substituting this bound and \eqref{attractionbound} into \eqref{norm}
gives \eqref{deficits}, strictly unless $F=B_1$.
By rearrangement the bracket is nonnegative, and its coefficient is
positive for $V$ just above $m_1$.
\end{proof}

\Needspace{7\baselineskip}
The key to the first split is that the departing volume lies in the
range where the free ball energy is strictly convex.

\begin{lemma}[Volume of a departing ball]\label{departingbound}
For either class of fields, let $u>0$, $V-u>\max\{1,u\}$ and suppose that
\[
 b_f'(V-u)=b_0'(u)\quad\text{and}\quad b_f(V-u)+b_0(u)\le b_f(V).
\]
Then $u>7/5$. If the two energies agree, then $u<5/2$ as well.
\end{lemma}
\begin{proof}
Differentiating $b_f(w)=b_0(w)-4\pi\int_0^{R_w}f(t)t^2\,dt$, we find
\[
 R_w b_f'(w)=w+2-R_w f(R_w)\quad\text{and}\quad
 3R_w b_f''(w)=2+\frac{g(R_w)-2}{w}.
\]
Thus $b_f''(w)\ge b_0''(w)>0$ for $w>1$. Subtracting the common
marginal cost from the cost per unit volume, we obtain
\begin{equation}\label{secant}
 \begin{aligned}
 1-\frac{2u}5
 &=R_u\left(\frac{b_0(u)}u-b_0'(u)\right)\\
 &\le\frac{R_u}{u}\int_{V-u}^{V}\bigl(b_f'(w)-b_f'(V-u)\bigr)\,dw
 =\frac{R_u}{u}\int_{V-u}^{V}(V-w)b_f''(w)\,dw .
 \end{aligned}
\end{equation}
At a tie we have equality, so $u<5/2$.

Suppose $u\le7/5$. For $w\ge V-u$ put $a=R_u/R_w=(u/w)^{1/3}<1$.
Since $g(R_w)\le3R_w f(R_w)$ and $b_f'(w)\ge b_0'(u)$,
\[
 \begin{aligned}
 3R_u b_f''(w)
 &\le5a+\frac{a}{w}\bigl(4-3R_w b_f'(w)\bigr)
 \le 5a-\left(3+\frac{6-4a}{u}\right)a^3\\
 &\le\frac{35a-51a^3+20a^4}7<\frac{13}7 .
 \end{aligned}
\]
Indeed, the numerator is concave on $[0,1]$ and its tangent at $4/7$
is $30336/2401-11a/343<13$. Substitution in \eqref{secant} gives
\[
 1<\frac{2u}5+\frac{13}{21u}\int_{V-u}^{V}(V-w)\,dw
   =\frac{149u}{210}\le\frac{149}{150},
\]
a contradiction.
\end{proof}

\Needspace{7\baselineskip}
We now maximize the energy saved by splitting. We denote the first
volume at which a split costs no energy by $S$, as in \eqref{defM}.

\begin{lemma}[The first split]\label{merging}
For either class of fields, $S$ is the unique solution $V>m_1$ of
\eqref{threshold}. The pair $(S,V_1)$ is the unique solution with
$0<V_1<S/2$ of
\begin{equation}\label{matching}
 b_f(S)-b_f(S-V_1)=b_0(V_1)\quad\text{and}\quad
 b_f'(S-V_1)=b_0'(V_1).
\end{equation}
Among finite collections of balls at infinite separation the centered ball
is optimal precisely for $V\le S$. At $S$ the only other optimal partition
has volumes $V_0=S-V_1$ and $V_1$. Moreover,
\[
 m_1<S<\infty\quad\text{and}\quad \frac75<V_1<\frac52.
\]
Under \eqref{radialclass} we have $S=S_f$. For power fields we have
$m_1<M\le S$ and $\partial S/\partial Z>0$, and $(S,V_1)$ depends
real analytically on $(s,Z)$.
\end{lemma}
\begin{proof}
We center the larger ball. For $V\le m_1$ and $0<u\le V/2$,
\eqref{free} gives
\[
 b_f(V)-b_f(V-u)-b_0(u)
 \le-\int_{B_{R_V}\sm B_{R_{V-u}}}f(|x|)\,dx<0 .
\]
For $V\ge m_1$ a split of nonpositive cost exists precisely when
\[
 \max_{1\le u\le V/2}\bigl\{b_f(V)-b_f(V-u)-b_0(u)\bigr\}\ge0 .
\]
Indeed, the gain is $-(36\pi)^{1/3}u^{2/3}+O(u)$ as $u\downarrow0$
and its derivative at $u=V/2$ is $-f(R_{V/2})<0$. If the gain
is ever nonnegative, we therefore attain its maximum over
$0<u\le V/2$ in the interior. Lemma~\ref{departingbound} then
gives $u>7/5$, since $V-u\ge m_1/2>1$.

On $1\le u\le V/2$ we have
\begin{gather*}
 \partial_u^2\bigl[b_f(V)-b_f(V-u)-b_0(u)\bigr]
 =-b_f''(V-u)-b_0''(u)<0,\\*
 \displayand
 \partial_V\bigl[b_f(V)-b_f(V-u)-b_0(u)\bigr]
 =\int_{V-u}^V b_f''(w)\,dw>0 .
\end{gather*}
The maximizer on this interval is unique. As the interval expands
continuously, the maximum is continuous and strictly increasing in $V$.
It tends to infinity since $b_f(V)-b_f(V-1)\ge b_f'(V-1)\to\infty$.
Its unique zero is $S>m_1$. At $S$ the maximizer $V_1$ satisfies
\eqref{matching}. Conversely any solution of \eqref{matching} with
$0<V_1<S/2$ has $S>m_1$ and $7/5<V_1<5/2$ by
Lemma~\ref{departingbound}, so strict concavity makes it the same maximizer.

For $V\le S$ we center the largest ball and merge the others into it
one at a time.
Each merger strictly lowers the cost except possibly the last at $S$.
Thus only the pair in \eqref{matching} can tie the centered ball.
For $V>S$ we have $E_f(V)\le b_f(V-V_1)+b_0(V_1)<b_f(V)$.
This gives $S=S_f$ under \eqref{radialclass} and, by \eqref{deficits},
$m_1<M\le S$ for power fields.

For $V\ge m_1$ and $0\le u\le5/2$ we have $V-u>1$.
Hence $b_f'(V-u)-b_0'(\max\{1,u\})$ decreases strictly in $u$ and
increases strictly in $V$. At $V=S$ it vanishes at $V_1>1$.
By \eqref{matching},
\[
 \begin{aligned}
 &\int_0^{5/2}\bigl(b_f'(S-u)-b_0'(\max\{1,u\})\bigr)_+\,du\\
 &\qquad=\int_0^{V_1} b_f'(S-u)\,du-b_0'(1)-\int_1^{V_1}b_0'(u)\,du\\
 &\qquad=b_0(1)-b_0'(1)=\frac35\left(\frac{4\pi}3\right)^{1/3}.
 \end{aligned}
\]
This proves \eqref{threshold} and its uniqueness. For power fields with
$1\le s<3$ we can bisect on $[m_1,6+2Z]$ since for $0\le u\le1$,
\[
 R_1\bigl(b_f'(6+2Z-u)-b_0'(1)\bigr)
 \ge\frac{7+Z}{(5+2Z)^{1/3}}-3
 \ge\frac7{5^{1/3}}-3>\frac35 ,
\]
where $R_{5+2Z}>1$.

Finally, for $f(r)=Zr^{-s}$ we obtain directly from \eqref{matching}
\begin{equation}\label{marginalradius}
 V_0-ZR_{V_0}^{1-s}
 =(V_1+2)\left(\frac{V_0}{V_1}\right)^{1/3}-2>V_1 .
\end{equation}
The derivative of the first equation in \eqref{matching} with respect
to $V_1$ vanishes by the second. The Jacobian determinant in $(S,V_1)$ is
\[
 -\bigl[b_{s,Z}'(S)-b_{s,Z}'(V_0)\bigr]
  \bigl[b_{s,Z}''(V_0)+b_0''(V_1)\bigr]<0 .
\]
By uniqueness and the analytic implicit function theorem, $(S,V_1)$
depends real analytically on $(s,Z)$, with
\[
 \frac{\partial S}{\partial Z}(s,Z)
 =\frac{A_s(B_{R_S})-A_s(B_{R_{V_0}})}
        {b_{s,Z}'(S)-b_{s,Z}'(V_0)}>0.
\]
\end{proof}

From now on we assume \eqref{radialclass}. We seek the optimal partition at each volume.
By minimizing over the volume $w$ sent to infinity, we obtain
\begin{equation}\label{env}
 E_f(V)\le\partcost_f(V):=
 \min_{0\le w\le V}\{b_f(V-w)+E_0(w)\}\le b_f(V).
\end{equation}
Since centering a free ball lowers the energy, every optimal partition
has a centered ball, the \emph{core}. We let $k$ count only the other
balls, the \emph{satellites}. By~\cite[Corollary 1.2(ii)]{LS} they have
a common volume $u$, which may depend on $k$.

For $R=R_V$ and $f_R(r)=Rf(Rr)$, \eqref{radialclass} gives
\begin{equation}\label{scaled}
 0\le-r\frac{d}{dr}\bigl(r f_R(r)\bigr)
 =g(Rr)-r f_R(r)\le p r f_R(r).
\end{equation}
Consequently $rf_R(r)$ is nonincreasing and
$(r^3 f_R(r))'\ge(2-p)r^2 f_R(r)>0$. For a power field,
$rf_R(r)=Z(Rr)^{1-s}$.

\Needspace{7\baselineskip}
We first allow a real number of satellites. Convexity will then leave
only two integers to compare. We write $r_k=(1-ku/V)^{1/3}$ for the
relative core radius and set $r_0=1$.

\begin{lemma}[Rounding the number of satellites]\label{split}
For every optimal split with $k\ge1$ satellites of volume $u$ each,
\begin{equation}\label{exchange}
 b_f'(V-ku)=b_0'(u),\quad V-ku>u>7/5,\quad
 u\le m_1<88/25\quad\text{and}\quad 2u\ge m_1\ \ (k\ge2).
\end{equation}
For each count there is at most one optimal partition. We define
the preferred core volume $V_{\rm core}>5/2$ by
$b_f'(V_{\rm core})=b_0'(5/2)$.
The optimal count is the floor or ceiling of $\frac25\max\{V-V_{\rm core},0\}$.
For each $k\ge0$ the counts $k$ and $k+1$ tie at exactly one volume, lying in
\[
 V_{\rm core}+5k/2<V<V_{\rm core}+5(k+1)/2 .
\]
At such a tie, $r_k>r_{k+1}$.
\end{lemma}
\begin{proof}
Centering the largest ball gives $V-ku\ge u$. Transferring volume
between the core and one satellite gives $b_f'(V-ku)=b_0'(u)$,
so $V-ku>u$ since $b_f'(u)<b_0'(u)$. Applying \eqref{free} to one
satellite and then to two gives $u\le m_1$ and $2u\ge m_1$ if $k\ge2$.
For $k=1$ we have $V-u>V/2>m_1/2$ by Lemma~\ref{merging}.
Thus $V-ku>1$ in both cases. Since
\[
 b_f(V-ku)+b_0(u)\le b_f(V-(k-1)u),
\]
Lemma~\ref{departingbound} gives $u>7/5$, proving \eqref{exchange}.

For $V\ge1$ we may now restrict all volumes to $[1,\infty)$.
For a real count $0\le q\le V-1$, we subtract the same linear cost
from every partition and set
\[
 C_q(V)=\min_{\substack{v,u\ge1\\ v+qu=V}}
       \bigl\{b_f(v)+q b_0(u)\bigr\}-V b_0'(5/2).
\]
This is convex in $(V,q)$ and strictly convex in $V$ at fixed $q$.
Indeed, we interpolate $v,q,qu$ linearly. With weights
$\theta_i\ge0$, $\theta_1+\theta_2=1$ and $q=\sum_i\theta_iq_i>0$,
convexity gives
\[
 b_f\left(\sum_i\theta_i v_i\right)
 +q b_0\left(\frac{\sum_i\theta_iq_i u_i}{q}\right)
 \le\sum_i\theta_i\bigl[b_f(v_i)+q_i b_0(u_i)\bigr].
\]
For fixed $q>0$ equality requires coincident volume pairs if both
weights are positive. For $q=0$ only the core remains.
This also proves uniqueness at each optimal integer count.

By \eqref{bform}, $b_0(w)/w$ has its unique minimum $b_0'(5/2)$
at $w=5/2$ \cite[Corollary 1.2]{CG}. Since
$b_f'(5/2)<b_0'(5/2)$ and $b_f'(w)\to\infty$, the adjusted core
cost $b_f(v)-v b_0'(5/2)$ has a unique minimum at $V_{\rm core}>5/2$.
Thus for every $q$,
\[
 C_q(V)\ge b_f(V_{\rm core})-V_{\rm core}b_0'(5/2)
 \quad\text{with equality exactly at}\quad V=V_{\rm core}+5q/2 .
\]
For $1\le V<V_{\rm core}$ the adjusted core cost decreases up to $V$
and every adjusted satellite cost is nonnegative. Hence $q=0$ is
optimal. For $V<1$ Lemma~\ref{merging} already gives $k=0$. For $V\ge V_{\rm core}$
the unique real minimizer is $q=2(V-V_{\rm core})/5$. Convexity
in $q$ leaves only its floor and ceiling.

On $[V_{\rm core}+5k/2,V_{\rm core}+5(k+1)/2]$ the continuous costs
$C_k$ and $C_{k+1}$ respectively increase and decrease strictly.
They therefore cross exactly once in the interior. At the crossing,
\eqref{exchange} and strict convexity give, for $j=k,k+1$ with $j>0$,
\[
 \operatorname{sgn}(Vr_j^3-V_{\rm core})
 =\operatorname{sgn}(u-5/2)
 =\operatorname{sgn}(V-V_{\rm core}-5j/2),
\]
where $u$ is the satellite volume for count $j$. Hence
$Vr_k^3>V_{\rm core}>Vr_{k+1}^3$, also for $k=0$ since $r_0=1$.
\end{proof}

We now compare areas and marginal costs. For each optimal partition
we keep the volume fractions fixed under dilation.
For $k\ge1$ the relative excess area and the scaled marginal cost are
\begin{equation}\label{partdef}
 \delta_k=r_k^2+k(u/V)^{2/3}-1\quad\text{and}\quad
 \ell_k=R b_f'(V-ku)=\frac{V-ku+2}{r_k}-f_R(r_k).
\end{equation}
For the whole ball, $r_0=1$, $\delta_0=0$ and $\ell_0=V+2-f_R(1)$.
By \eqref{partdef},
\begin{equation}\label{splitid}
 V+2-r_k f_R(r_k)-\ell_k=ku-\ell_k(1-r_k).
\end{equation}

\subsection{Comparison by variation of the external field}\label{sectransfer}
We prove Theorem~\ref{unified} by contradiction. We fix $p\in(0,2)$
in \eqref{radialclass} and vary both $V$ and $f$.
The normalization by $V R_V^2$ makes the Coulomb term independent of dilation.

\begin{lemma}[Maximal difference]\label{maximalgap}
Suppose that Theorem~\ref{unified} fails for some field with this $p$.
Then there is a pair $(V,f)$ maximizing the normalized difference
\begin{equation}\label{gap}
 \frac{\partcost_f(V)-E_f(V)}{4\pi V R_V^2}\ge0 .
\end{equation}
For this pair $V>m_1+f_R(1)$ and a nonspherical drop attains $E_f(V)$.
\end{lemma}
\begin{proof}
We first prove the lower bound on $V$. As in Section~\ref{main}, we write
$\Omega=RF$ with $R=R_V$ and $|F|=|B_1|$. By \eqref{scaled},
$f_R(r)-f_R(1)/r$ is nonnegative for $r\le1$ and nonpositive for
$r\ge1$. Comparing $F$ with $B_1$, we obtain
\[
 \int_{B_1}f_R(|x|)\,dx-\int_F f_R(|x|)\,dx
 \ge f_R(1)\bigl(A_1(B_1)-A_1(F)\bigr).
\]
Applying Lemma~\ref{neutral} as in \eqref{deficits}, we find for $F\ne B_1$
\[
 \frac{\mathcal E_f(RF)-b_f(V)}{R^2}>
 \frac{m_1+f_R(1)-V}{2|B_1|}\bigl[D(B_1,B_1)-D(F,F)\bigr].
\]
A positive gap or a nonspherical minimizer therefore requires
$V>m_1+f_R(1)$.

If \eqref{gap} vanishes identically, Lemma~\ref{merging} gives the
threshold and the range on which the ball minimizes. Hence failure of
Theorem~\ref{unified} yields a minimizer other than the centered ball,
which is nonspherical by strict rearrangement. Its pair $(V,f)$ is
already a maximizer in this case. We now assume the supremum is positive.

To bound $V$ from above along a maximizing sequence, we use
$Rf(R)<V$. Since $rf(r)$ is nonincreasing, we can choose a unique
$r\in(0,R)$ with $|B_r|=rf(r)$. By Newton's theorem,
\[
 \Phi_{B_r}(t)\le |B_r|/t\le f(t)\quad(0<t\le r)
 \quad\text{and}\quad
 \Phi_{B_r}(t)=|B_r|/t\ge f(t)\quad(t\ge r).
\]
For $|\Omega|=V$ we expand
\[
 \begin{aligned}
 \mathcal E_f(\Omega)-b_f(|B_r|)
 &=|\partial\Omega|-4\pi r^2
  +\tfrac12D(\ind_\Omega-\ind_{B_r},\ind_\Omega-\ind_{B_r})\\
 &\quad+\int_{\R^3}\bigl(\ind_\Omega(x)-\ind_{B_r}(x)\bigr)
     \bigl[\Phi_{B_r}(x)-f(|x|)\bigr]\,dx.
 \end{aligned}
\]
Each term is nonnegative by isoperimetry, positivity of $D$ and the
preceding sign comparison. In \eqref{env} we take a core of volume
$|B_r|$ and divide the remainder into balls of unit volume and at most
one smaller ball. We obtain
\[
 0\le\frac{\partcost_f(V)-E_f(V)}{4\pi V R_V^2}
 \le\frac{E_0(V-|B_r|)}{4\pi V R_V^2}
 \le\frac{(V+1)b_0(1)}{4\pi V R_V^2}=O(V^{-2/3}).
\]

Thus, along a maximizing sequence with positive limiting gap, we have
$m_1<V\le C$ and $g(R)\le(1+p)Rf(R)\le C$. The bounds
\[
 |rg'(r)|\le pg(r)\quad\text{and}\quad
 rf(r)\le g(r)\le C\max\{r^{-p},1\}
\]
give local equicontinuity on $(0,\infty)$. Passing to a subsequence,
we obtain convergence of the volumes and locally uniform convergence
of the fluxes and fields. The limit preserves the integral in
\eqref{radialclass} by dominated convergence. The flux is locally
Lipschitz, with $g(r)$ nonincreasing and $r^p g(r)$ nondecreasing.
Thus it is admissible or identically zero. Since $f(r)\le Cr^{-1-p}$
near zero and $f(r)\le C/r$ near infinity, the field integrals
converge uniformly over sets of bounded volume.

To pass to the limit in the two infima we use the identity
\[
 \frac{\mathcal E_f(RF)}{4\pi V R^2}
 =\frac{|\partial F|}{4\pi V}
  +\frac{D(F,F)}{8\pi |B_1|}
  -\frac1{4\pi}\int_F\frac{f_R(|x|)}V\,dx.
\]
At fixed $f_R/V$ this expression is affine in $1/V$, as is each
normalized partition cost at fixed volume fractions. Both normalized
infima are therefore finite, concave and continuous in $1/V$.
By uniform convergence of the integrals of $f_R/V$, we obtain a
maximum. Its field is nonzero by \eqref{free}.

At this maximum we apply Lemma~\ref{basic} to a minimizing sequence
for $E_f(V)$. Appending a free partition of the missing volume to an
optimal partition at $|\Omega|>0$, we obtain
\[
 E_f(V)=E_f(|\Omega|)+E_0(V-|\Omega|)\quad\text{and}\quad
 \partcost_f(V)\le\partcost_f(|\Omega|)+E_0(V-|\Omega|).
\]
By maximality and $VR_V^2\propto V^{5/3}$, we deduce
\[
 1\le\frac{\partcost_f(|\Omega|)-E_f(|\Omega|)}
            {\partcost_f(V)-E_f(V)}
 \le\left(\frac{|\Omega|}{V}\right)^{5/3}\le1.
\]
Hence $|\Omega|=V$. In both cases we have found a nonspherical
minimizer $RF$ at a maximum of \eqref{gap}.
\end{proof}

We fix a maximizing pair $(V,f)$ and a nonspherical minimizer $RF$
as in Lemma~\ref{maximalgap}. The index $k$ runs over the optimal
satellite counts. We show that the same weights compare the areas,
the attractions and the marginal costs, even when two counts tie.

\Needspace{8\baselineskip}
\begin{lemma}[Simultaneous comparison]\label{commonweights}
There are weights $\omega_k\ge0$, $\sum_k\omega_k=1$, such that
\begin{equation}\label{contact}
 \delta=\sum_k\omega_k\delta_k
 \quad\text{and}\quad
 \int_F f_R(|x|)\,dx=\sum_k\omega_k\int_{B_{r_k}}f_R(|x|)\,dx .
\end{equation}
For every field $h$ satisfying \eqref{radialclass} with the same $p$,
\begin{equation}\label{support}
 \int_F h(|x|)\,dx\le\sum_k\omega_k\int_{B_{r_k}}h(|x|)\,dx .
\end{equation}
\end{lemma}
\begin{proof}
We use $1/V$ and $f_R/V$ as independent variables. The admissible fields
are closed under addition and positive rescaling of length and strength.
With $F$ and all volume fractions fixed, the normalized cost of a
partition minus that of $RF$ is affine in these variables. Indeed,
the repulsions are constant and the remaining difference is
\[
 \frac{\delta_k-\delta}V+\frac1{4\pi}
 \int_{\R^3}(\ind_F(x)-\ind_{B_{r_k}}(x))\frac{f_R(|x|)}V\,dx .
\]
For each new admissible pair we form the vector of changes in these
affine functions, one coordinate for each optimal count. These vectors
form a convex set in $\R$ or $\R^2$ containing zero, by Lemma~\ref{split}.

We claim that no such vector has all coordinates positive.
Otherwise join the original pair to the new pair by a segment with
parameter $\varepsilon\in[0,1]$. Write $C_P(\varepsilon)$ for the
normalized difference for a fixed partition $P$. For a partition
$P_\varepsilon$ optimal at $\varepsilon>0$, maximality in \eqref{gap}
and the trial shape $F$ give
\[
 C_{P_\varepsilon}(\varepsilon)\le\min_P C_P(0)\le C_{P_\varepsilon}(0)
 \quad\Longrightarrow\quad
 C_{P_\varepsilon}(1)-C_{P_\varepsilon}(0)
 =\frac{C_{P_\varepsilon}(\varepsilon)-C_{P_\varepsilon}(0)}{\varepsilon}\le0 .
\]
By \eqref{exchange}, along a subsequence as $\varepsilon\downarrow0$
the count is fixed and the fractions converge to positive limits.
The costs are continuous in the fractions by local integrability.
The first two inequalities give optimality of the limit at zero,
and the last gives a nonpositive coordinate, a contradiction.

Separating this convex set from the open positive orthant gives
nonnegative weights of sum one for which every weighted change is
nonpositive. Varying $1/V$ alone and multiplying $f_R/V$ by a positive
constant give \eqref{contact}. Replacing $f_R$ by $h$ then gives
\eqref{support}.
\end{proof}

\Needspace{8\baselineskip}
We now pass from volume integrals to the equilibrium charge. The
choice of variation comes from the derivative of the radius with
respect to volume.

\begin{lemma}[Enclosed volume and equilibrium charge]\label{balance}
Let $r_{\max}=\max_k r_k$. With the weights of Lemma~\ref{commonweights}, we have
\begin{equation}\label{balanced}
 \int_{\partial F}\sigma(x)f_R(|x|)\,d\gamma(x)\le\sum_k\omega_k r_k f_R(r_k)
 \quad\text{and}\quad \ell\le\sum_k\omega_k \ell_k.
\end{equation}
Moreover,
\[
 1-\frac{A_1(F)}{2\pi}
 \le \sum_k\omega_k\frac{r_{\max}}{r_k}(1-r_k^2).
\]
\end{lemma}
\begin{proof}
We first compare the slopes. By \eqref{contact} and \eqref{support}
the weighted normalized difference for the fixed fractions is maximal
at $(V,f)$. Dilating by a factor $a$ at fixed $f$ multiplies the
denominator in \eqref{gap} by $a^5$. At $a=1$, the derivative of
the drop energy is $3V\ell/R$ by \eqref{EL}, and that of each partition
is $3V\ell_k/R$ by \eqref{exchange}. Differentiating gives
\[
 \sum_k\omega_k\ell_k-\ell
 =5\,\frac{\partcost_f(V)-E_f(V)}{4\pi R^2}\ge0 .
\]

For the charge estimate we put $\rho(t)=R_{|F\cap B_t|}$.
By concavity of $v\mapsto R_v$,
\[
 \rho(t)-\sum_k\omega_k\min\{t,r_k\}
 \ge\frac{|F\cap B_t|-\sum_k\omega_k |B_{r_k}\cap B_t|}{4\pi\rho(t)^2}.
\]
We use the factor $\vartheta(t)=1/(4\pi\rho(t)^2)$ on the right,
extended by a constant near zero where all the intersections equal $B_t$.
It is nonincreasing, Lipschitz and eventually constant, since $F$ is
bounded and $0\le (d/dt)|F\cap B_t|\le4\pi t^2$ a.e.

In \eqref{support} we take the field with flux
$g(Rt(1+\varepsilon\vartheta(t)))$. For small $\varepsilon>0$ the
argument increases in $t$, so the flux is nonincreasing. Also
\[
 t^p g(Rt(1+\varepsilon\vartheta(t)))
 =\frac{[Rt(1+\varepsilon\vartheta(t))]^p g(Rt(1+\varepsilon\vartheta(t)))}
       {R^p(1+\varepsilon\vartheta(t))^p}
\]
is nondecreasing. For any bounded set $G$, Fubini gives
\[
 \int_G h(|x|)\,dx=\int_0^\infty
 \frac{g(Rt(1+\varepsilon\vartheta(t)))}{t^2}|G\cap B_t|\,dt .
\]
At $\varepsilon=0$ we have equality in \eqref{support} by \eqref{contact}.
Subtracting the perturbed inequality, dividing by $\varepsilon$ and
letting it tend to zero, we obtain
\[
 \begin{aligned}
 &\int_0^\infty\frac{-Rg'(Rt)}t
       \left(\rho(t)-\sum_k\omega_k\min\{t,r_k\}\right)\,dt\\
 &\quad\ge\int_0^\infty\frac{-Rg'(Rt)}t\,\vartheta(t)
       \left(|F\cap B_t|-\sum_k\omega_k |B_{r_k}\cap B_t|\right)\,dt\ge0 .
 \end{aligned}
\]
Indeed the volume difference vanishes near zero, and \eqref{radialclass} gives
\[
 0\le\frac{g(Rt)-g(Rt(1+\varepsilon\vartheta(t)))}{\varepsilon}
 \le g(Rt)\frac{1-(1+\varepsilon\vartheta(t))^{-p}}{\varepsilon}
 \le p\vartheta(t)g(Rt).
\]

Finally, integrating by parts and using Newton's theorem, we have
\begin{gather*}
 f_R(r)=\frac{\lim_{t\to\infty}g(t)}r+
 \int_0^\infty(-R g'(Rt))\left(\frac1r-\frac1t\right)_+\,dt,\\*
 \displayand
 \int_{\partial F}\sigma(x)\left(\frac1{|x|}-\frac1t\right)_+d\gamma(x)
 =U(0)-\int_{\sph}U(t\theta)\,d\gamma(\theta).
\end{gather*}
For a ball $B_{r_k}$ the corresponding mean is $\min\{1,r_k/t\}$.
Since all potentials equal one at the origin, \eqref{layer} gives
\begin{equation}\label{radiusgap}
 \begin{aligned}
 &\sum_k\omega_k r_k f_R(r_k)-\int_{\partial F}\sigma(x)f_R(|x|)\,d\gamma(x)\\
 &\qquad=\int_0^\infty\frac{-R g'(Rt)}t
 \left(t\int_{\sph}U(t\theta)\,d\gamma(\theta)
       -\sum_k\omega_k\min\{t,r_k\}\right)\,dt\\
 &\qquad\ge \int_0^\infty\frac{-R g'(Rt)}t
       \left(\rho(t)-\sum_k\omega_k \min\{t,r_k\}\right)\,dt\ge0 .
 \end{aligned}
\end{equation}

It remains to estimate the loss of Coulomb attraction.
By \eqref{scaled}, for $r=|x|$ we have
\[
 \bigl(\ind_{B_{r_{\max}}}(x)-\ind_F(x)\bigr)
 \left(f_R(r)-\frac{r_{\max} f_R(r_{\max})}{r}\right)\ge0.
\]
Integrating and using \eqref{contact} and $A_1(B_r)=2\pi r^2$, we obtain
\begin{equation}\label{aone}
 \begin{aligned}
 1-\frac{A_1(F)}{2\pi}
 &\le 1-r_{\max}^2+2\sum_k\omega_k\int_{r_k}^{r_{\max}}
       \frac{r^2 f_R(r)}{r_{\max}f_R(r_{\max})}\,dr\\
 &\le \sum_k\omega_k \frac{r_{\max}}{r_k}(1-r_k^2).
 \end{aligned}
\end{equation}
Indeed, $r^3f_R(r)$ is increasing and $2\log a\le a-a^{-1}$ for $a\ge1$.
Thus
\[
 2\int_{r_k}^{r_{\max}}\frac{r^2 f_R(r)}{r_{\max}f_R(r_{\max})}\,dr
 \le 2r_{\max}^2\log\frac{r_{\max}}{r_k}
 \le \frac{r_{\max}}{r_k}(r_{\max}^2-r_k^2).
\]
\end{proof}

\Needspace{7\baselineskip}
We show that every optimal split satisfies the strict reverse of \eqref{radial}.

\begin{lemma}[Comparison of radii]\label{reverse}
For $V>m_1$, let $r_{\max}$ be the largest optimal core radius in units
of $R_V$ and $\bar\ell$ any weighted mean of the optimal slopes
$\ell_k$ in \eqref{partdef}. With $c$ as in \eqref{radial},
every optimal split with $k\ge1$ satellites of volume $u$ each satisfies
\[
 ku-\ell_k(1-r_k)>
 c\delta_k+2(c-4)_+\frac{r_{\max}}{r_k}(1-r_k^2).
\]
\end{lemma}
\begin{proof}
We write $y=(u/V)^{1/3}$ for the satellite radius in units of $R$.
By \eqref{exchange},
\[
 0<y<r_k,\qquad r_k^3+ky^3=1,\qquad
 y\ell_k=u+2\quad\text{and}\quad \delta_k=r_k^2+ky^2-1 .
\]
We eliminate the repulsion from the dilation identity in \eqref{EL}
to obtain
\[
 3V\lambda=5\mathcal E_f(\Omega)-3|\partial\Omega|
       +\int_\Omega\bigl(2f(|x|)-|x|f'(|x|)\bigr)\,dx .
\]
The identity follows by dilation for any ball, with $\lambda$ the
derivative of its energy in the volume. We subtract the sum over the
split from the identity for the whole ball. Taking $f=0$ on the
satellites and using \eqref{exchange}, we find
\[
 \ell_0-\ell_k=3\delta_k+
 5\,\frac{b_f(V)-\partcost_f(V)}{4\pi R_V^2}
 +\int_{r_k}^1(2f_R(r)-rf_R'(r))r^2\,dr .
\]
In particular, $\ell_k<\ell_0$ for each split, so $\bar\ell\le\ell_0$.

We now divide the desired inequality by $k$ and substitute
$1-r_k=ky^3/(1+r_k+r_k^2)$. It remains to prove
\begin{equation}\label{radiusfactor}
 u-cy^2>
 y^3\,\frac{\ell_k+\bigl(2(c-4)_+r_{\max}/r_k-c\bigr)(1+r_k)}
              {1+r_k+r_k^2}.
\end{equation}
Since $r_{\max}\ge r_k$ and $y<2^{-1/3}$, we have
\[
 2(c-4)_+r_{\max}/r_k-c\ge-4
 \quad\text{and}\quad \ell_k>(7/5+2)2^{1/3}>4 .
\]
Holding $\ell_k$ and $r_{\max}/r_k$ fixed, we write the numerator at $r=r_k$ as
\[
 (\ell_k-4)+\left[2(c-4)_+r_{\max}/r_k-c+4\right](1+r)-4r .
\]
On division by $1+r+r^2$ each term is nonincreasing for $0<r<1$.
We therefore get an upper bound in \eqref{radiusfactor} by taking $r=y$. Since $y\ell_k=u+2$, it suffices to prove
\[
 u(1+y)>(c+2)y^2+2(c-4)_+\frac{r_{\max}}{r_k}y^3(1+y).
\]

\smallskip\noindent\emph{Case $\bar\ell\le8$.}
Here $c=\bar\ell/2\le4$. For $y\le1/2$ or $k\ge2$ we have
\[
 \frac{6y^2}{1+y}\le
 \begin{cases}
 1<7/5<u,&y\le1/2,\\
 147/85<7/4\le u,&k\ge2,
 \end{cases}
\]
where for $k\ge2$ we used $y<3^{-1/3}<7/10$ and $u\ge m_1/2>7/4$.

For $k=1$ and $y>1/2$ we return to the slope identity.
Since $r_1^3>1/2$, we have $5r^2>3$ for $r_1\le r\le1$.
By \eqref{scaled}, $0\le-(r f_R(r))'<2 f_R(r)$, whence
\[
 (2f_R(r)-r f_R'(r))r^2
 =\bigl(3 f_R(r)-(r f_R(r))'\bigr)r^2
 >-\tfrac52r^2(r f_R(r))'\ge-\tfrac32(r f_R(r))'.
\]
Integrating in the slope identity and using \eqref{splitid}, we find
\[
 \begin{aligned}
 u-\ell_1(1-r_1)
 &=\ell_0-\ell_1-\bigl[r_1 f_R(r_1)-f_R(1)\bigr]\\
 &>3\delta_1+\tfrac12\bigl[r_1 f_R(r_1)-f_R(1)\bigr].
 \end{aligned}
\]
To relate the slope to the excess area we put $\zeta=r_1+y-1$.
From $r_1^3+y^3=1$ we deduce
\[
 3(1+\zeta)\delta_1=\zeta^2(\zeta+3)
 \quad\text{and}\quad \frac{d\zeta}{dy}=1-\frac{y^2}{r_1^2}>0 .
\]
Thus $\sqrt6-2<\sqrt[3]{7/8}-1/2<\zeta<1$.
Using $u-\ell_1(1-r_1)=\zeta\ell_1-2$, we eliminate the field
difference and obtain
\[
 \zeta\ell_1-2>3\delta_1\quad\text{and}\quad
 2c\le\ell_0<\ell_1+3(\zeta\ell_1-2)-6\delta_1.
\]
If $c\le3$ we are done. For $c>3$ we use
$2\zeta>(1+3\zeta)\delta_1$, since $\delta_1\le2^{1/3}-1<1/3<\zeta$.
Multiplying the second bound by $\zeta$, we obtain
\[
 \begin{aligned}
 (1+3\zeta)\bigl[\zeta\ell_1-2-c\delta_1\bigr]
 &>c[2\zeta-(1+3\zeta)\delta_1]+6\zeta\delta_1-2\\
 &>6\zeta-2-3(1+\zeta)\delta_1
 =(1-\zeta)(\zeta^2+4\zeta-2)>0 .
 \end{aligned}
\]

\smallskip\noindent\emph{Case $\bar\ell>8$.}
Here $c=\bar\ell^2/16$. We first bound the scaled slopes.
For each split, by \eqref{exchange} we have
\[
 \frac{\ell_k}{V^{1/3}}=\frac{u+2}{u^{1/3}}
 \le\frac{88/25+2}{(88/25)^{1/3}}<\sqrt{40/3}.
\]
The same bound holds for $\bar\ell/V^{1/3}$ unless the whole
ball ties. At such a tie we have $k=1$, $u<5/2$ and
$V>6$ since $\ell_0=V+2-f_R(1)\ge\bar\ell>8$. Thus on $[V-u,V]$
we have $3Rb_f''(w)\ge2(1-1/w)>4/3$. By equality in \eqref{secant},
\[
 1-\frac{2u}5>\frac{4y}{9u}\int_{V-u}^V(V-w)\,dw=\frac{2yu}9 .
\]
It follows that $V-u>4$. Otherwise $u>2$ and $y>1/2$ would give
$1-2u/5<1/5<2yu/9$, contrary to the preceding inequality.
Both terms of $3R_1 b_f''(w)=2(w-1)w^{-4/3}+g(R_w)w^{-4/3}$
decrease for $w>4$. By concavity of $b_f'$ and \eqref{matching},
we obtain
\[
 \begin{aligned}
 y\bar\ell+u+2
 &\le y\ell_0+u+2=R_u\bigl(b_f'(V)+b_f'(V-u)\bigr)\\
 &\le\frac{2R_u}u\int_{V-u}^V b_f'(w)\,dw
 =\frac{2R_u b_0(u)}u=6+\frac{6u}5 .
 \end{aligned}
\]

For $u\ge7/4$ this gives the same bound even at a tie with the whole ball,
\[
 \frac{\bar\ell}{V^{1/3}}\le\frac{4+u/5}{u^{1/3}}
 \le \frac{4+7/20}{(7/4)^{1/3}}<\sqrt{40/3},
\]
since $(4+u/5)u^{-1/3}$ decreases on $[7/4,5/2]$.
We first treat $u\ge7/4$. If a larger core is optimal, it has one
fewer satellite by Lemma~\ref{split}. Its marginal cost is higher
since $b_f''>0$ above volume one. By \eqref{exchange} and $b_0''>0$
there, each remaining satellite is larger. Thus
\[
 \frac{r_{\max}}{r_k}\le\left(1+\frac{u}{V-ku}\right)^{1/3}
 <2^{1/3}<\frac{63}{50}.
\]
We divide the sufficient condition following \eqref{radiusfactor}
by $u(1+y)$ and use $x=6/(5V^{1/3})<y$, since $u^{1/3}>6/5$.
As $c\le 5V^{2/3}/6$, we obtain
\[
 \begin{aligned}
 \frac{(c+2)y^2}{u(1+y)}+
 2\frac{r_{\max}}{r_k}(c-4)\frac{y^3}u
 &\le \frac{5/6+2V^{-2/3}}{u^{1/3}(1+y)}
       +\frac{63}{25}\left(\frac{5}{6V^{1/3}}-\frac4V\right)\\
 &<\frac{25/36+125x^2/108}{1+x}+\frac74 x-\frac{35}6 x^3<1 .
 \end{aligned}
\]
Indeed, after multiplication by $108(1+x)$, the last difference is
\[
 \begin{aligned}
 108(1+x)\left(1-\frac74x+\frac{35}6x^3\right)-75-125x^2
 &=(3x-1)^2(70x^2+116x+33)\\
 &\quad+x(6x^2+15x+1)>0 .
 \end{aligned}
\]

Finally let $u<7/4$. Then $k=1$ by \eqref{exchange}. A tie with two
satellites would give two smaller satellites, contradicting $2u<m_1$.
With or without a tie with the whole ball, we have
\[
 8y<y\bar\ell\le 4+u/5,\qquad
 r_1=(1-y^3)^{1/3}>14/15\quad\text{and}\quad r_{\max}/r_1<15/14 .
\]
We scale $y$ by its upper bound. Put $a=1+u/20$ and $z=2y/a<1$.
Then $cy^2\le a^2$, $4y^2=a^2z^2$ and
\[
 r_1+\frac1{1+r_1}>\frac{29}{20}
 \quad\text{and}\quad
 \frac{u+2}{2a(1+r_1)}<\frac9{10}.
\]
Moving $cy^2$ to the right in \eqref{radiusfactor}, we bound the
resulting expression by
\[
 \begin{aligned}
 &cy^2+\frac{y}{r_1+1/(1+r_1)}
 \left[\frac{(u+2)y}{1+r_1}+2\frac{r_{\max}}{r_1}(cy^2-4y^2)-cy^2\right]\\
 &\quad\le a^2+\frac{a^3 z}{2(r_1+1/(1+r_1))}
             \left(\frac87+\frac9{10}z-\frac{15}7z^2\right)\\
 &\quad\le a^2+\frac{a^3}2 z(1-z^2)
 \le a^2(1+a/5)<u .
 \end{aligned}
\]
Indeed $z\le1/3+3z^2/4$ gives
$\frac87+\frac9{10}z-\frac{15}7z^2\le\frac{29}{20}(1-z^2)$,
and $\max_{[0,1]}z(1-z^2)=2/(3\sqrt3)<2/5$.
The ratio $a^2(1+a/5)/u$ decreases on $[7/5,7/4]$ and is less
than one at $7/5$.
\end{proof}

\Needspace{5\baselineskip}
To prove Theorem~\ref{unified}, we average Lemma~\ref{reverse} with the
weights of Lemma~\ref{commonweights}. By Lemma~\ref{balance}, the resulting
inequality contradicts \eqref{radial}.

\begin{proof}[Conclusion of the proof of Theorem~\ref{unified}]
With $\bar\ell=\sum_k\omega_k\ell_k$, we obtain from \eqref{balanced}
$\bar\ell\ge\ell$, and by \eqref{exchange} and $f_R(1)<V$ we have
$\bar\ell>0$. Since $F\ne B_1$, strict rearrangement and
\eqref{contact} give
\[
 \sum_k\omega_k\int_{B_{r_k}}f_R(|x|)\,dx=\int_F f_R(|x|)\,dx
 <\int_{B_1}f_R(|x|)\,dx\quad\Longrightarrow\quad \sum_{k\ge1}\omega_k>0 .
\]
Since $r_0=1$ and $\delta_0=0$, the whole ball contributes zero to
both sides. The averaged inequality is therefore strict. By \eqref{balanced},
\eqref{splitid}, \eqref{contact} and \eqref{aone}, we obtain
\[
\begin{aligned}
 V+2-\int_{\partial F}\sigma(x)f_R(|x|)\,d\gamma(x)-\ell
 &\ge \sum_k\omega_k \bigl(V(1-r_k^3)-\ell_k(1-r_k)\bigr)\\
 &>c\sum_k\omega_k \delta_k+2(c-4)_+
   \sum_k\omega_k \frac{r_{\max}}{r_k}(1-r_k^2)\\
 &\ge c\delta+2(c-4)_+\left(1-\frac{A_1(F)}{2\pi}\right).
\end{aligned}
\]
This contradicts \eqref{radial}. We have proved equality in
\eqref{env} and shown that only the centered ball can attain the
infimum. By Lemma~\ref{merging} we obtain the characterization of
$S_f$ and the full range of attained volumes.
\end{proof}

\Needspace{7\baselineskip}
We conclude with two applications of Theorem~\ref{unified}.

\begin{corollary}[Two classes of radial fields]\label{fieldexamples}
Theorem~\ref{unified} applies to both fields
\[
 f(r)=\sum_{j=1}^N Z_jr^{-s_j}\quad(Z_j>0,\ 1\le s_j<3)
 \qquad\text{and}\qquad
 f(r)=Z\left(\frac1r-\frac1{r+a}\right)\quad(Z,a>0).
\]
\end{corollary}
\begin{proof}
For the sum of powers we obtain
\[
 0\le-\frac{r g'(r)}{g(r)}
 =\frac{\sum_{j=1}^N (s_j-1)s_j Z_jr^{1-s_j}}
        {\sum_{j=1}^N s_j Z_jr^{1-s_j}}\le\max_{1\le j\le N}(s_j-1)<2 .
\]
The second field has Coulomb behavior near zero and inverse-square
decay at infinity. We compute
\[
 g(r)=\frac{Za(2r+a)}{(r+a)^2}\quad\text{and}\quad
 -\frac{rg'(r)}{g(r)}=\frac{2r^2}{(r+a)(2r+a)}<1 .
\]
\end{proof}

\section{Coexistence and the geometry of bound drops}\label{seccoex}
For $0<s<1$, Lemma~\ref{basic} gives existence and compactness.
As $V\downarrow M$, can nonspherical minimizers converge to the ball?
We exclude this possibility by proving strict positivity of the second variation.

At a zero mode of even degree the cubic term changes sign.
For odd degrees it vanishes. We then vary the logarithm of the radius
and correct one neighboring mode. Averaging over the neutral eigenspace
will give a negative fourth variation in some direction.

\begin{prop}[Strict positivity]\label{strict}
Let $0<s<3$ and $Z,V>0$. If $B_{R_V}$ locally minimizes
\eqref{power} at fixed volume, then in each spherical harmonic degree
$k\ge1$ the second variation has positive coefficient
\begin{equation}\label{modesformula}
 \Lambda_k=\Lambda_k(s,Z,V)=k(k+1)-2-V+sZR_V^{1-s}+\frac{3V}{2k+1}>0 .
\end{equation}
\end{prop}

\begin{proof}
\textit{Step 1. Expansion at fixed volume.}
On $\sph$ we use $\nabla$ for the spherical gradient and take the
$L^2$ and $H^1$ norms with respect to $d\gamma=dS/(4\pi)$.
For a smooth radial graph $\partial\Omega_h=\{R_V r(\theta)\theta:\theta\in\sph\}$,
we use the radial volume as variable,
\begin{equation}\label{radialenergy}
 h(\theta)=\frac{r(\theta)^3-1}{3}
 \quad\text{and}\quad
 |\Omega_h|-V=3V\int_{\sph}h(\theta)\,d\gamma(\theta).
\end{equation}
We require $h$ to have mean zero. To expand the repulsion, we write
twice the integral over $[0,u]\times[0,v]$ of a symmetric kernel
as the sum over $[0,u]^2$ and $[0,v]^2$ minus the integral over the
square between $u$ and $v$. For $u=r(\theta)$ and $v=r(\phi)$ the
first two squares scale as $u^5$ and $v^5$. Rotation invariance and
\eqref{bform} therefore give
\[
 \begin{aligned}
 \frac{D(\Omega_h,\Omega_h)}{8\pi R_V^2}
 &=\frac V5\int_{\sph}r(\theta)^5\,d\gamma(\theta)\\
 &\quad-\frac{3V}4\iint_{\sph\times\sph}
 \int_{r(\phi)}^{r(\theta)}\!\!\int_{r(\phi)}^{r(\theta)}
 \frac{a^2b^2}{|a\theta-b\phi|}\,db\,da\,d\gamma(\theta)\,d\gamma(\phi).
 \end{aligned}
\]
On the remaining square we have
$|a-b|\le|r(\theta)-r(\phi)|\le C\|h\|_{C^1}|\theta-\phi|$.
For $\|h\|_{C^1}$ small we use
$|a\theta-b\phi|^2=ab|\theta-\phi|^2+(a-b)^2$ to obtain
\[
 \frac{a^2b^2}{|a\theta-b\phi|}
 =\frac{(ab)^{3/2}}{|\theta-\phi|}
 -\frac{\sqrt{ab}\,(a-b)^2}{2|\theta-\phi|^3}
 +O\left(\frac{\|h\|_{C^1}^4}{|\theta-\phi|}\right).
\]
We integrate the two leading terms using the identities, valid for $u,v>0$,
\[
 \int_v^u a^{3/2}\,da=\tfrac25(u^{5/2}-v^{5/2})
 \quad\text{and}\quad
 \int_v^u\!\int_v^u(a-b)^2\,db\,da=\frac{(u-v)^4}{6}.
\]
Since $\sqrt{ab}=1+O(\|h\|_\infty)$ and
$r(\theta)-r(\phi)=(h(\theta)-h(\phi))(1+O(\|h\|_\infty))$, we incur an error
$O(\|h\|_{C^1}^5|\theta-\phi|)$ in the quartic integrand.
Adding the perimeter and the attraction, we obtain
\begin{align*}
 \frac{\EE(\Omega_h)}{4\pi R_V^2}
 &=\int_{\sph}\left[r(\theta)^2\sqrt{1+\frac{|\nabla h(\theta)|^2}{r(\theta)^6}}
      +\frac V5r(\theta)^5-\frac{ZR_V^{1-s}}{3-s}r(\theta)^{3-s}\right]d\gamma(\theta)\\
 &\quad-\frac{3V}{25}\iint_{\sph\times\sph}
       \frac{\bigl(r(\theta)^{5/2}-r(\phi)^{5/2}\bigr)^2}{|\theta-\phi|}\,d\gamma(\theta)\,d\gamma(\phi)\\
 &\quad+\frac V{16}\iint_{\sph\times\sph}
       \frac{\bigl(h(\theta)-h(\phi)\bigr)^4}{|\theta-\phi|^3}\,d\gamma(\theta)\,d\gamma(\phi)
       +O(\|h\|_{C^1}^5).
\end{align*}

\smallskip\noindent\textit{Step 2. Spherical harmonics and the second variation.}
We denote by $h_k$ the projection of $h$ onto the degree-$k$ spherical
harmonics, with eigenvalue $\mu_k=k(k+1)$ of $-\Delta_{\sph}$.
For the Legendre polynomial $P_k$ with $P_k(1)=1$, the addition formula gives
\[
 h_k(\theta)=(2k+1)\int_{\sph}P_k(\theta\cdot\phi)h(\phi)\,d\gamma(\phi).
\]
For smooth $h$ we claim that
\begin{gather}
 \iint_{\sph\times\sph}\frac{(h(\theta)-h(\phi))^2}{|\theta-\phi|}\,
       d\gamma(\theta)\,d\gamma(\phi)
   =\sum_{k\ge1}\frac{4k}{2k+1}\|h_k\|_2^2,\notag\\*
 \displayand
 \iint_{\sph\times\sph}\frac{(h(\theta)-h(\phi))^2}{|\theta-\phi|^3}\,
       d\gamma(\theta)\,d\gamma(\phi)
   =\sum_{k\ge1} k\|h_k\|_2^2 .\label{twokernel}
\end{gather}
Indeed, for $0<z<1$ the generating function and its image under
$1+2z\partial_z$ are
\[
 \frac1{|z\theta-\phi|}=\sum_{k\ge0}z^kP_k(\theta\cdot\phi)
 \quad\text{and}\quad
 \frac{1-z^2}{|z\theta-\phi|^3}=\sum_{k\ge0}(2k+1)z^kP_k(\theta\cdot\phi).
\]
By the addition formula, the corresponding eigenvalues are
$z^k/(2k+1)$ and $z^k$. On expanding the squares with
$|\theta-\phi|$ replaced by $|z\theta-\phi|$ in \eqref{twokernel},
we thus obtain the respective coefficients
\[
 2\left(1-\frac{z^k}{2k+1}\right)\longrightarrow\frac{4k}{2k+1}
 \quad\text{and}\quad
 2\,\frac{1-z^k}{1-z^2}=\frac{2}{1+z}\sum_{\ell=0}^{k-1}z^\ell\longrightarrow k .
\]
We pass to the limit by dominated convergence. The coefficients are
bounded by $2k$ for $k\ge1$, and for $z\ge1/2$ both integrands
are bounded by $C/|\theta-\phi|$ since
$|z\theta-\phi|^2=(1-z)^2+z|\theta-\phi|^2$.

In the local terms we use
\[
 (1+3h)^{a/3}
 =1+ah+\frac{a(a-3)}2 h^2+\frac{a(a-3)(a-6)}6 h^3
   +\frac{a(a-3)(a-6)(a-9)}{24} h^4+O_a(h^5).
\]
By \eqref{twokernel} and local minimality, the coefficient of $\|h_k\|_2^2$
in $\EE(\Omega_h)/(4\pi R_V^2)$ satisfies
\[
 \frac{\mu_k}{2}-1+V+\frac{sZR_V^{1-s}}2-\frac{3Vk}{2k+1}
 =\frac{\Lambda_k}{2}\ge0 .
\]

\smallskip\noindent\textit{Step 3. The cubic term.}
Suppose $\Lambda_j=0$. Then $j\ge2$ since $\Lambda_1=sZR_V^{1-s}>0$.
We write $d=2j+1$, the dimension of the neutral eigenspace of degree $j$.
Since $\Lambda_{k+1}-\Lambda_k=2(k+1)-6V/((2k+1)(2k+3))$,
nonnegativity at $j\pm1$ gives
\begin{equation}\label{slabneutral}
 sZR_V^{1-s}=\frac{2V(j-1)}d-\mu_j+2
 \quad\text{and}\quad
 \frac{jd(d-2)}3\le V\le\frac{(j+1)d(d+2)}3 .
\end{equation}
We take $h=tY+t^2w$, where $Y$ is a real harmonic of degree $j$
and $w$ is smooth with mean zero. The quadratic term reduces to
$t^4\sum_{k\ge1}\Lambda_k\|w_k\|_2^2/2$. Thus the cubic term at $Y$
must vanish for every $Y$.

To compute the higher variations we use
\begin{gather*}
 r^2\sqrt{1+|\nabla h|^2/r^6}
 =r^2+\bigl(\tfrac12-2h+7h^2\bigr)|\nabla h|^2
 -\tfrac18|\nabla h|^4+O(\|h\|_{C^1}^5),\\*
 \displayand
 \tfrac25(r^{5/2}-1)=h-\tfrac14h^2+\tfrac7{24}h^3+O(h^4).
\end{gather*}
Integrating $-2h|\nabla h|^2$ by parts gives the integral of
$h^2\Delta_{\sph}h$. Polarizing the first identity in \eqref{twokernel}
with $h,h^2$, we obtain the cubic term
\begin{equation}\label{ballcubic}
 \sum_{k\ge1}
 \left(\frac{4-V}{3}-\frac{s(s+3)ZR_V^{1-s}}6-\mu_k+\frac{3Vk}{2(2k+1)}\right)
 \int_{\sph}h_k(\theta)h(\theta)^2\,d\gamma(\theta).
\end{equation}
For $k=j$ the coefficient becomes, by \eqref{slabneutral},
\[
 -\frac13\left(\frac32\mu_j-1+\frac{V(j-4)}{2d}
                           +\frac{s^2ZR_V^{1-s}}2\right).
\]
This is negative for $j\ge4$ and also for $j=2$, since then
$8-V/5\ge1$.

We give a short Legendre estimate for this and the next variation.
Write $P=P_j$ and $I_k=\int_{-1}^1P(x)^2P_k(x)\,dx$.
By the Legendre equation,
\begin{gather*}
 \big[(1-x^2)^2(P')^2+\mu_j(1-x^2)P^2\big]'=-2\mu_j xP^2,\\*
 \displayand
 \int_{-1}^1(1-x^2)P'(x)^2P_k(x)\,dx
 =\bigl(\mu_j-\tfrac12\mu_k\bigr)I_k .
\end{gather*}
For the second identity we integrate $((1-x^2)(P^2)')'$ against $P_k$.
We test the first against $P_n$ and integrate by parts, using
\[
 (2n+1)(1-x^2)P_n'=\mu_n(P_{n-1}-P_{n+1})
 \quad\text{and}\quad
 (2n+1)xP_n=nP_{n-1}+(n+1)P_{n+1}.
\]
It follows that
\[
 (n+1)^2\bigl(d^2-(n+1)^2\bigr) I_{n+1}
 =n^2(d^2-n^2) I_{n-1}\qquad(n=1,3,\ldots,2j-1).
\]
Since $(2n+3)n^2-(2n-1)(n+1)^2=1$ and $I_0=2/d$, we have
\[
 (2k+1)I_k\ge5I_2>\tfrac54 I_0=\frac5{2d}
 \qquad(k=2,4,\ldots,2j).
\]
For even $j$ we take $Y(\theta)=P_j(\theta_3)$. Then
$\int_{\sph}Y(\theta)^3\,d\gamma(\theta)=I_j/2>0$, a contradiction.

\smallskip\noindent\textit{Step 4. The neighboring mode.}
Let $j\ge3$ be odd. The cubic term at $Y$ vanishes by parity.
To compute the fourth-order coefficient, we use
\begin{gather*}
 3\int_{\sph}Y(\theta)^2|\nabla Y(\theta)|^2\,d\gamma(\theta)=\mu_j\|Y\|_4^4,\\*
 \displayand
 (a-b)^4=4(a-b)(a^3-b^3)-3(a^2-b^2)^2 .
\end{gather*}
Taking $a=Y(\theta)$ and $b=Y(\phi)$ and polarizing \eqref{twokernel},
we find the nonlocal coefficients of $\|Y\|_4^4$ and
$\|(Y^2)_k\|_2^2$, respectively,
\begin{gather*}
 -\frac{3V}{4}\frac7{12}\frac{4j}d+\frac V{16}\,4j
 =\frac{Vj(j-3)}{2d},\\*
 \displayand
 -\frac{3V}{4}\frac1{16}\frac{4k}{2k+1}-\frac{3V}{16}k
 =-\frac{3V\mu_k}{8(2k+1)}.
\end{gather*}
Adding the local terms, we obtain for $w=0$
\begin{equation}\label{ballquartic}
 \begin{aligned}
 &\left(\frac{7\mu_j+V-7}3+\frac{(18+9s+s^2)sZR_V^{1-s}}{24}
 +\frac{Vj(j-3)}{2d}\right)\|Y\|_4^4\\
 &\qquad-\frac18\|\nabla Y\|_4^4
 -\frac{3V}8\sum_{k=2}^{2j}\frac{\mu_k}{2k+1}\|(Y^2)_k\|_2^2 .
 \end{aligned}
\end{equation}

We first vary the logarithm of the radius. After volume normalization,
\[
 r(\theta)^3=\frac{e^{3tY(\theta)}}{\int_{\sph}e^{3tY(\phi)}\,d\gamma(\phi)}
 \quad\Longrightarrow\quad
 h=tY+\tfrac32t^2(Y^2-\|Y\|_2^2)+O(t^3).
\]
We keep the quadratic correction and discard higher powers of $t$,
which do not affect the fourth variation since $\Lambda_j=0$.
The term with denominator $2k+1$ will then contain the factor
$\mu_k-6\ge0$ for every nonconstant mode of $Y^2$.
Indeed, for $w_k=a(Y^2)_k$ the coefficient of $\|(Y^2)_k\|_2^2$
in the last sum of \eqref{ballquartic}, including the quadratic
and mixed cubic terms, becomes
\[
 -\frac{3V\mu_k}{8(2k+1)}+\frac{\Lambda_k}2a^2
 -a\left(\frac{3(\mu_j+\mu_k)}4-1+\frac{V(j-4)}{2d}
          +\frac{s^2ZR_V^{1-s}}2+\frac{\Lambda_k}4\right).
\]
Here the linear coefficient is twice the degree-$j$ coefficient of
\eqref{ballcubic} plus its degree-$k$ coefficient. At $a=3/2$ we use
$\Lambda_k=\mu_k-\mu_j+3V(1/(2k+1)-1/d)$ and obtain
\begin{equation}\label{savingfourth}
 -\frac{15\mu_j-12}8-\frac{3\mu_k}8-\frac{3s^2ZR_V^{1-s}}4
 -\frac{3V(j-1)}{4d}-\frac{3V(\mu_k-6)}{8(2k+1)} .
\end{equation}

Since $\mu_{j+1}$ grows quadratically while \eqref{slabneutral} gives
\[
 0\le\Lambda_{j+1}=2(j+1)-\frac{6V}{d(d+2)}
 \le\frac{6d}{d+2}<6,
\]
we increase the correction in this mode alone, taking
\[
 w=\tfrac32(Y^2-\|Y\|_2^2)+\tfrac12\mu_j(Y^2)_{j+1}.
\]
Increasing $a$ by $\mu_j/2$ at $k=j+1$ decreases \eqref{savingfourth} by
\[
 \frac{\mu_j}2\left(G_j+\frac{s^2ZR_V^{1-s}}2\right)
 \quad\text{where}\quad
 G_j=\frac32(j+1)^2-1+\frac{V(j-4)}{2d}
                 -\frac{\mu_j+5}4\Lambda_{j+1}.
\]
Indeed $\mu_j+\mu_{j+1}=2(j+1)^2$.
The slope of $G_j$ in $V$ is $(5j^2-2j+3)/(2d(d+2))>0$.
At the lower endpoint of \eqref{slabneutral} we have
\[
 G_j=\frac{4j^3(j-3)+17j^2-27j-36}{6(d+2)}>0 .
\]

\smallskip\noindent\textit{Step 5. Averaging.}
We average over a sphere in the real degree-$j$ eigenspace, choosing
its radius so that $\operatorname{Mean}_Y Y(\theta)^4=1$.
By orthogonal invariance and the addition formula,
\[
 \operatorname{Mean}_Y\bigl(Y(\theta)+tY(\phi)\bigr)^4
 =(1+2tP_j(\theta\cdot\phi)+t^2)^2 .
\]
Comparing the coefficients of $t^2$ and projecting onto degree $k$ gives
\begin{equation}\label{LegendreSquare}
 \frac{1+2P_j(x)^2}3=\sum_{k=0}^{2j}c_kP_k(x)
 \quad\text{and}\quad
 c_k=\operatorname{Mean}_Y\|(Y^2)_k\|_2^2
 =\frac{2k+1}{6}\int_{-1}^1(1+2P_j(x)^2)P_k(x)\,dx .
\end{equation}
Thus $c_0=(d+2)/(3d)$ and $c_{j+1}>5/(6d)$ by Step~3.
Evaluating at $1$ and differentiating twice, we use
$2P_k'(1)=\mu_k$ and $8P_k''(1)=\mu_k(\mu_k-2)$ to obtain
\[
 \sum_{k=0}^{2j}c_k=1,\qquad
 \sum_{k=0}^{2j}\mu_k c_k=\frac{4\mu_j}3
 \quad\text{and}\quad
 \sum_{k=0}^{2j}\mu_k^2 c_k=4\mu_j^2 .
\]
Since $|\nabla Y|^2=\mu_jY^2+\tfrac12\Delta_{\sph}(Y^2)$, we get
\[
 \operatorname{Mean}_Y\|\nabla Y\|_4^4
 =\sum_{k=0}^{2j}(\mu_j-\mu_k/2)^2c_k=\frac{2\mu_j^2}3 .
\]

For the last term of \eqref{savingfourth} we weight the modes by
$(\mu_k-6)c_k$, $2\le k\le2j$. Their total weight and weighted mean
of $(2k+1)^2=1+4\mu_k$ are
\begin{gather*}
 \sum_{k=2}^{2j}(\mu_k-6)c_k
 =\frac{4\mu_j}3-6(1-c_0)=\frac{4j(j-1)(2j+5)}{3d},\\*
 \displayand
 \frac{\sum_{k=2}^{2j}(2k+1)^2(\mu_k-6)c_k}{\sum_{k=2}^{2j}(\mu_k-6)c_k}
 =1+\frac{12(j+1)(j+2)d}{2j+5}
 \le\left(\frac{9d}5\right)^2 .
\end{gather*}
The difference is $8(j-2)(6j^2+33j+20)/(25(2j+5))$.
Jensen's inequality for $x^{-1/2}$ now gives
\[
 \sum_{k=2}^{2j}\frac{\mu_k-6}{2k+1}c_k
 \ge\frac5{9d}\sum_{k=2}^{2j}(\mu_k-6)c_k .
\]

The fourth-order coefficient is nonnegative for each $Y$, hence
also on average. We substitute \eqref{slabneutral} in the term
$18sZR_V^{1-s}/24$ of \eqref{ballquartic}. The remaining terms in
$s^2ZR_V^{1-s}$ may be dropped for an upper bound since their combined coefficient is
\[
 \frac{9+s}{24}-\frac34(1-c_0)-\frac{\mu_j}4 c_{j+1}
 <\frac1{2d}-\frac{5\mu_j}{24d}<0.
\]
In \eqref{ballquartic} and \eqref{savingfourth} we now use
\eqref{slabneutral} and the preceding bounds. This gives
\begin{equation}\label{affinefourth}
 \begin{aligned}
 0&\le\frac{19\mu_j-10-\mu_j^2}{12}+\frac{V(j-1)(3j+7)}{6d}
      -\frac{\mu_j}2\\
 &\quad-\frac{4j}{3d}\left(\frac{15\mu_j-12}8+\frac{3V(j-1)}{4d}\right)
     -\frac{5Vj(j-1)(2j+5)}{18d^2}-\frac{5\mu_jG_j}{12d}.
 \end{aligned}
\end{equation}
The right side is affine in $V$. At the lower and upper endpoints of
\eqref{slabneutral}, respectively, its negative equals
\begin{gather*}
 \frac{4j^6+40j^5+521j^4+122j^3-1497j^2-1350j+540}{216d(d+2)},\\*
 \displayand
 \frac{(j-1)(j+3)(2j^3+46j^2-37j-144)}{216d}.
\end{gather*}
Both are positive for $j\ge3$, since $521j^2>1497+1350/j$ and
$46j^2>37j+144$. This contradicts \eqref{affinefourth}.
\end{proof}

\Needspace{6\baselineskip}
We combine the density estimate in Lemma~\ref{density} with
Proposition~\ref{strict} to exclude convergence in volume to the ball.

\begin{lemma}[Uniform separation]\label{tube}
For fixed $0<s<1$ and $Z>0$, there are $\eta,c>0$ such that every
nonspherical minimizer $\Omega$ of volume $V$ with $|V-M|<\eta$ satisfies
\begin{equation}\label{distance}
                   |\Omega\diff B_{R_V}|/V\ge c .
\end{equation}
\end{lemma}
\begin{proof}
Arguing by contradiction, we take nonspherical minimizers
$\Omega$ with $V=|\Omega|\to M$ and $R_V^{-1}\Omega\to B_1$ in volume.
We first show that this convergence is $C^1$ on the boundary.
For $F=R_V^{-1}\Omega$ the perimeter estimate \eqref{signedlocal}
and Lemma~\ref{density} are uniform. Since $A_s(B_r)/(4\pi r^2)=r^{1-s}/(3-s)\to0$
as $r\downarrow0$, emptying and filling a ball gives
\[
 \min\{|F\cap B_t(x)|,|B_t(x)\sm F|\}\ge ct^3
 \qquad(x\in\partial F,\ t>0\ \text{small}).
\]
Hence $\sup_{x\in\partial F}\bigl||x|-1\bigr|\to0$. On a fixed
annulus about $\sph$ we obtain from \eqref{signedlocal} a perimeter
error $O(t^3)$ on balls of radius $t$. By Tamanini's theorem \cite[Theorem 5.5, $\alpha=1/2$]{MT},
$x\in\partial F$ and $x\to x_*\in\sph$ imply $\nu_F(x)\to x_*$.
By compactness this convergence is uniform. Thus
\[
 \inf_{x\in\partial F}x\cdot\nu_{F}(x)
 \ge1-\sup_{x\in\partial F}|x-\nu_{F}(x)|\longrightarrow1 .
\]
Since the boundary avoids $B_{1/2}$ and $F\to B_1$ in volume,
eventually $B_{1/2}\subset F$. Each ray then crosses the boundary
exactly once, since all crossings are transverse and outward. We can therefore use \eqref{radialenergy} with
$\|h\|_{C^1}\to0$.

We next bound the energy from below to second order. In the Coulomb
expansion of Proposition~\ref{strict} we estimate the subtracted
integral directly,
\[
 \begin{aligned}
 \int_{r(\phi)}^{r(\theta)}\!\!\int_{r(\phi)}^{r(\theta)}
 \frac{a^2b^2}{|a\theta-b\phi|}\,db\,da
 &\le \frac{4\bigl(r(\theta)^{5/2}-r(\phi)^{5/2}\bigr)^2}{25|\theta-\phi|}\\
 &\le (1+C\|h\|_\infty)\frac{|h(\theta)-h(\phi)|^2}{|\theta-\phi|}.
 \end{aligned}
\]
Here $|a\theta-b\phi|\ge\sqrt{ab}\,|\theta-\phi|$ and
$\frac{d}{dh}(\frac25r^{5/2})=r^{-1/2}$. By \eqref{twokernel} we thus
bound the error from below by $-C\|h\|_\infty\|h\|_2^2$.
Since $\Lambda_k=k(k+1)+O(1)$ uniformly near $M$, we need continuity
only for finitely many low degrees. Strict positivity at $M$ then gives
$\inf_{k\ge1}\Lambda_k/(1+k(k+1))\ge2c>0$. Expanding the local terms,
we obtain the contradiction
\[
 \begin{aligned}
 0\ge\frac{\EE(\Omega)-b_{s,Z}(V)}{4\pi R_V^2}
 &\ge\frac12\sum_{k\ge1}\Lambda_k\|h_k\|_2^2-C\|h\|_{C^1}\|h\|_{H^1}^2\\
 &\ge(c-C\|h\|_{C^1})\|h\|_{H^1}^2>0 .
 \end{aligned}
\]
\end{proof}

\Needspace{5\baselineskip}
We next show that a nonspherical minimizer has a nonellipsoidal component.
We compare the singularities of the curvature and the potentials along
a principal ellipse.

\begin{lemma}[Ellipsoid rigidity]\label{ell}
Let $0<s<1$ and $Z>0$. If every component of a minimizer is a
solid ellipsoid (an invertible affine image of a ball), the minimizer
is a single ball centered at zero.
\end{lemma}
\begin{proof}
Let $\Omega$ be such a minimizer. We first show that every component is a ball.
By Proposition~\ref{boundarygeometry} the components have disjoint
closures and on their boundaries away from the origin we have
\begin{equation}\label{sheetidentity}
 H(x)+\Phi_\Omega(x)-\lambda=Z(x\cdot x)^{-s/2}\qquad(x\in\partial\Omega,\ x\ne0).
\end{equation}
The bounded left side excludes the origin from the boundary.
We continue this identity along a principal ellipse.

We fix a component with center $a$ and squared semiaxes
$d_1\ge d_2\ge d_3$. In principal coordinates we set
\[
 x(t)=a+(\sqrt{d_1}\cos t,0,\sqrt{d_3}\sin t)
 \quad\text{and}\quad
 Q(t)=\frac{\cos^2 t}{d_1}+\frac{\sin^2 t}{d_3}.
\]
Taking the divergence of the unit normal, we find
\[
 H(x(t))=\frac{1/d_1+1/d_2+1/d_3}{\sqrt{Q(t)}}
 -\frac{\cos^2t/d_1^2+\sin^2t/d_3^2}{Q(t)^{3/2}}
 =\frac{Q(t)/d_2+1/(d_1d_3)}{Q(t)^{3/2}} .
\]
We suppose $d_1>d_3$. Then $Q$ has a simple zero at
$t_*=\mathrm i\operatorname{arctanh}\sqrt{d_3/d_1}$. Indeed,
\[
 Q'(t_*)=2\sin t_*\cos t_*(1/d_3-1/d_1)\ne0
 \quad\Longrightarrow\quad |H(x(t))|\asymp|t-t_*|^{-3/2}.
\]
For a real point $a+y$ we continue the squared distance bilinearly as
\[
 (x(t)-a-y)\cdot(x(t)-a-y)=|y|^2+d_3+(d_1-d_3)\cos^2t-2y_1\sqrt{d_1}\cos t-2y_3\sqrt{d_3}\sin t .
\]
Since $\cos t_*\in\R$ and $\sin t_*\in\mathrm i\R\sm\{0\}$, a zero at $t_*$
forces $y_3=0$. The expression is then quadratic in $\cos t$, with
$(\cos t)'|_{t_*}\ne0$. Its order of vanishing is at most two.
Thus, for any other ball $B_R(b)$, we obtain by Newton's theorem
\[
 Z(x(t)\cdot x(t))^{-s/2}=O(|t-t_*|^{-s})\quad\text{and}\quad
 \Phi_{B_R(b)}(x(t))
 =\frac{|B_R|}{[(x(t)-b)\cdot(x(t)-b)]^{1/2}}=O(|t-t_*|^{-1}).
\]

We next estimate the potential of a nonspherical ellipsoid $F$.
For $1\le i\le3$ we denote its squared semiaxes by $\alpha_i$ and the coordinates of
$x(t)$ relative to its center and principal axes by $z_i=z_i(t)$.
By Di Fratta's formula \cite[Theorem 2.1 and Remark 2.2]{DF} we have
\[
 \Phi_F(x(t))=\pi\int_{\xi(t)}^\infty
 \left(1-\sum_{i=1}^3\frac{z_i(t)^2}{\alpha_i+r}\right)
 \prod_{i=1}^3\left(\frac{\alpha_i}{\alpha_i+r}\right)^{1/2}\,dr .
\]
On $\overline F$ we have $\xi=0$, so the self-potential is quadratic.
For another component, $\xi>0$ on the real arc and
\[
 \sum_{i=1}^3\frac{z_i^2}{\alpha_i+\xi}=1
 \quad\Longleftrightarrow\quad
 \prod_{i=1}^3(\alpha_i+\xi)-\sum_{i=1}^3 z_i^2\prod_{\substack{1\le\ell\le3\\\ell\ne i}}(\alpha_\ell+\xi)=0 .
\]
The positive root is simple since
\[
 \partial_\xi\left(1-\sum_{i=1}^3\frac{z_i^2}{\alpha_i+\xi}\right)
 =\sum_{i=1}^3\frac{z_i^2}{(\alpha_i+\xi)^2}>0
\]
on the real arc. Over $\mathbb C(e^{\mathrm i t})$ we take the monic irreducible
factor containing this root. Its discriminant is nonzero and its values
at $-\alpha_i$ do not vanish identically. We continue \eqref{sheetidentity}
towards $t_*$ along a path in the $e^{\mathrm i t}$-plane avoiding the finitely
many zeros and poles of these rational functions, the poles of the
coefficients and the zeros of $Q$ and of the squared distances.
Along $\xi(t)$ we continue the primitives multiplying $1,z_1^2,z_2^2,z_3^2$.

We take the final approach to $t_*$ along a straight segment in the
$t$-plane. The original monic cubic has bounded coefficients near $t_*$,
so $\xi$ stays bounded. A loop around $t_*$ permutes the finitely many
branches. On a finite cover the branch is single-valued, and the
removable singularity theorem gives, for some $m\ge1$,
\[
 \xi(t)=\xi_*+\sum_{\ell\ge1}a_\ell(t-t_*)^{\ell/m}.
\]
If $\xi_*\ne-\alpha_i$ for each $i$, the continued primitives stay bounded.
Suppose $\xi_*=-\alpha_j$. At most two axes coincide, and hence
\[
 \prod_{i=1}^3\left|\frac{\alpha_i}{\alpha_i+r}\right|^{1/2}
 =O(|r+\alpha_j|^{-1})\quad\text{and}\quad
 \sum_{\alpha_i=\alpha_j}z_i^2=(\alpha_j+\xi)
 \left(1-\sum_{\alpha_i\ne \alpha_j}\frac{z_i^2}{\alpha_i+\xi}\right)=O(|\alpha_j+\xi|).
\]
On the cover $\xi+\alpha_j$ has a zero of some finite order $\ell\ge1$.
Along the segment we thus have $|\xi+\alpha_j|\asymp|t-t_*|^{\ell/m}$
and $|\xi'|=O(|t-t_*|^{\ell/m-1})$. Integrating the bounds
$C/|r+\alpha_j|$ and $C/|r+\alpha_j|^2$ for the integrands along
$r=\xi(t)$ and grouping equal axes, we obtain
\[
 \begin{aligned}
 |\Phi_F(x(t))|
 &\le C\left(1+\bigl|\log|\alpha_j+\xi|\bigr|
       +\frac{\big|\sum_{\alpha_i=\alpha_j}z_i^2\big|}{|\alpha_j+\xi|}\right)\\
 &=O(1+\bigl|\log|t-t_*|\bigr|).
 \end{aligned}
\]
Summing over the finitely many components, we would deduce from \eqref{sheetidentity}
\[
 |t-t_*|^{-3/2}
 \le C\left(|t-t_*|^{-s}+|t-t_*|^{-1}+1+\bigl|\log|t-t_*|\bigr|\right),
\]
which is impossible.

Thus every component is a ball. Choose a ball of radius $r$ whose
center $a$ is farthest from the origin. If $a\ne0$, take a unit vector
$e\perp a$ and set $x(t)=a+r((a/|a|)\cos t+e\sin t)$.
For $b=0$ and for every other center $b$ we have
$(a-b)\cdot a>0$. Thus, for $y\ge0$,
\[
 \operatorname{Re}\bigl[(x(\mathrm i y)-b)\cdot(x(\mathrm i y)-b)\bigr]
 =|a-b|^2+r^2+2r\,\frac{(a-b)\cdot a}{|a|}\cosh y\ge c_b e^y.
\]
We can continue \eqref{sheetidentity} along the imaginary axis.
By Newton's theorem the other balls contribute $O(e^{-y/2})$.
Letting $y\to\infty$ cancels the constant terms. Hence
\[
 0<Z(r|a|)^{-s/2}
 =\lim_{y\to\infty}\frac{Ze^{sy/2}}
 {(|a|^2+r^2+2r|a|\cosh y)^{s/2}}
 \le\lim_{y\to\infty}Ce^{-(1-s)y/2}=0 .
\]
Thus every center is the origin, and disjointness leaves only one ball.
\end{proof}

\Needspace{6\baselineskip}
We now combine the compactness of Lemma~\ref{basic} with the separation
in Lemma~\ref{tube}. The limit gives a second minimizer at $M$ and
a variational formula for $M$.
\begin{prop}[The first nonspherical competitor]\label{attained}
Let $0<s<1$ and $Z>0$. Then $M<S$, with
\[
 M(s,Z)=\min\bigl\{|\Omega|:\ |\partial\Omega|^3>36\pi|\Omega|^2,\quad
                \EE(\Omega)=b_{s,Z}(|\Omega|)\bigr\}.
\]
Here the strict isoperimetric inequality excludes all balls.
We can also test a set of any positive finite volume directly, without
requiring its energy to equal that of a ball.
Writing $V=|\Omega|$, we have
\begin{equation}\label{shapeformula}
 M(s,Z)=\min_{\substack{V>0\\|\Omega|=V}} 2V\,
   \frac{3[|\partial\Omega|-4\pi R_V^2]+(s+2)Z[A_s(B_{R_V})-A_s(\Omega)]}
        {3[D(B_{R_V},B_{R_V})-D(\Omega,\Omega)]-2(1-s)Z[A_s(B_{R_V})-A_s(\Omega)]}.
\end{equation}
We require finite perimeter and a positive denominator in \eqref{shapeformula}.
Both minima are attained precisely by the nonspherical minimizers of volume $M$.
\end{prop}
\begin{proof}
\textit{Step 1. Strict inequality between the thresholds.}
At $S$ the two balls tie the centered ball at infinite separation.
Since $s<1$, we can place the outer ball entirely where the attraction
dominates the potential of the inner ball. Choose $|e|=1$ and
\[
 r>R_{V_1}+\max\bigl\{R_{V_0},(V_0/Z)^{1/(1-s)}\bigr\}.
\]
By \eqref{matching} and Newton's theorem,
\[
 \begin{aligned}
 \EE\bigl(B_{R_{V_0}}\cup B_{R_{V_1}}(re)\bigr)-b_{s,Z}(S)
 &=\int_{B_{R_{V_1}}(re)}\left(\frac{V_0}{|x|}-\frac{Z}{|x|^s}\right)\,dx\\
 &=\int_{B_{R_{V_1}}(re)}\frac{V_0-Z|x|^{1-s}}{|x|}\,dx<0 .
 \end{aligned}
\]
By Lemmas~\ref{neutral} and~\ref{merging}, we have $M<S$.

\smallskip\noindent\textit{Step 2. Coexistence at the critical volume.}
By Lemma~\ref{basic} we can choose minimizers $\Omega_V$ as $V\downarrow M$. They are nonspherical by \eqref{defM}
and strict rearrangement. We shrink them to volume $M$, thereby
decreasing perimeter and repulsion. By rearrangement we obtain
\[
 \begin{aligned}
 \ez(M)&\le\EE\bigl((M/V)^{1/3}\Omega_V\bigr)\\
 &\le b_{s,Z}(V)+Z\bigl[1-(M/V)^{1-s/3}\bigr]A_s(\Omega_V)\\
 &\le b_{s,Z}(V)+Z\bigl[A_s(B_{R_V})-A_s(B_{R_M})\bigr]\longrightarrow\ez(M).
 \end{aligned}
\]
Lemma~\ref{basic} gives a subsequence of these rescaled sets converging
in volume to a minimizer $\Omega$ at $M$. Along this subsequence, \eqref{distance} gives
\[
 \frac{|\Omega\diff B_{R_M}|}{M}
 =\lim_{V\downarrow M}\frac{|\Omega_V\diff B_{R_V}|}{V}\ge c .
\]
Strict rearrangement excludes translated balls as well. Since only
$B_{R_V}$ minimizes below $M$, we have proved the first formula.

\smallskip\noindent\textit{Step 3. The variational formula.}
For the second formula we start with any set $\Omega$ of finite
perimeter and volume $V>0$. We dilate $\Omega$ and $B_{R_V}$ to
volume $M$ and divide the energy comparison by $(M/V)^{5/3}$.
By concavity, $(V/M)^{(s+2)/3}\le[(s+2)V/M+1-s]/3$. Thus
\begin{equation}\label{dilatecompare}
 \begin{aligned}
 \tfrac12[D(B_{R_V},B_{R_V})-D(\Omega,\Omega)]&\le\frac{V}{M}[|\partial\Omega|-4\pi R_V^2]
 +\left(\frac{V}{M}\right)^{(s+2)/3} Z[A_s(B_{R_V})-A_s(\Omega)]\\
 &\le\frac{V}{M}[|\partial\Omega|-4\pi R_V^2]
 +\frac{(s+2)V/M+1-s}{3} Z[A_s(B_{R_V})-A_s(\Omega)].
 \end{aligned}
\end{equation}
Multiplying by $6M$ and collecting terms, we find
\[
 \begin{aligned}
 &M\Bigl\{3[D(B_{R_V},B_{R_V})-D(\Omega,\Omega)]
        -2(1-s)Z[A_s(B_{R_V})-A_s(\Omega)]\Bigr\}\\
 &\qquad\le2V\Bigl\{3[|\partial\Omega|-4\pi R_V^2]
              +(s+2)Z[A_s(B_{R_V})-A_s(\Omega)]\Bigr\}.
 \end{aligned}
\]
It remains to identify the equality cases. For a positive denominator
in \eqref{shapeformula} we have $A_s(B_{R_V})>A_s(\Omega)$ by strict
rearrangement. Equality in the tangent bound then forces $V=M$,
and equality in the first bound means that $\Omega$ minimizes.
Conversely, every nonspherical minimizer at $M$ gives equality with
positive denominator by strict isoperimetry.
\end{proof}

\section{The critical volume and its consequences}\label{finish}
To prove Theorem~\ref{classification}, we parametrize the first split
by the departing volume fraction $t$.
For $1\le s<3$ we use Theorem~\ref{unified} to identify $M$ with $S$.
For $0<s<1$ we use Proposition~\ref{attained} to obtain $M<S$ and
coexistence at $M$. We estimate $S-M$ in Section~\ref{seclong} below.

\begin{proof}[Proof of the parametrization and classification in Theorem~\ref{classification}]
By Lemma~\ref{merging}, $m_1<M\le S<\infty$ and $0<V_1/S<1/2$.
For $0<t\le1/2$, we obtain from \eqref{bform} and \eqref{fractions}
\[
 \frac{b_{s,Z}((1-t)V)+b_0(tV)-b_{s,Z}(V)}{4\pi R_V^2}
 =\mathcal A(t)-\frac V5\mathcal B(t)+\frac{ZR_V^{1-s}}{3-s}\mathcal C_s(t).
\]
At $V=S$ and $t=V_1/S$, the splitting cost
and its derivative in $t$ vanish by \eqref{matching}. Hence
\[
 \frac S5\mathcal B(t)-\frac{ZR_S^{1-s}}{3-s}\mathcal C_s(t)=\mathcal A(t)
 \quad\text{and}\quad
 \frac S5\mathcal B'(t)-\frac{ZR_S^{1-s}}{3-s}\mathcal C_s'(t)=\mathcal A'(t).
\]
Since $\mathcal B(0)=\mathcal C_s(0)=0$ and $\mathcal B''(t)<0<\mathcal C_s''(t)$,
\[
 \frac{t\mathcal B'(t)}{\mathcal B(t)}<1<
 \frac{t\mathcal C_s'(t)}{\mathcal C_s(t)}
 \qquad\Longrightarrow\qquad
 \mathcal B(t)\mathcal C_s'(t)-\mathcal B'(t)\mathcal C_s(t)>0.
\]
Solving for $S$ and $ZR_S^{1-s}$, we obtain \eqref{splitparam}.

We next show that $V_1/S$ decreases strictly from $1/2$ to zero.
By Section~\ref{secpart}, $S$ increases strictly with $Z$ and
$V_1/S$ is continuous. For each $V>m_1$ we have
\[
 \lim_{Z\downarrow0}\bigl[b_{s,Z}(V/2)+b_0(V/2)-b_{s,Z}(V)\bigr]
 =2b_0(V/2)-b_0(V)<0.
\]
It follows that $S\downarrow m_1$ as $Z\downarrow0$. Since $V_1>7/5$,
we obtain a nontrivial optimal free partition at $m_1$ in the limit.
Its two balls have equal volumes. At the other endpoint, we deduce
from \eqref{marginalradius} that
\[
 V_0>ZR_{V_0}^{1-s}
 \quad\Longrightarrow\quad
 0<\frac{V_1}{S}<\frac{5}{2V_0}
 <\frac{15}{8\pi}\left(\frac{4\pi}{3Z}\right)^{3/(s+2)}.
\]
By \eqref{splitparam}, each $t=V_1/S$ determines a unique $Z$.
Continuity and the two endpoint limits now give the strict decrease.

We turn to the classification of minimizers. By \eqref{norm} the ball
minimizes at $M$ and uniquely below $M$. For $1\le s<3$, we obtain
$M=S$, uniqueness at $S$ and nonattainment above $S$ from
Theorem~\ref{unified} and Lemma~\ref{merging}. Sending the smaller ball
of the unique nontrivial optimal partition to infinity, we have
\[
 \lim_{r\to\infty}\EE\bigl(B_{R_{V_0}}\cup B_{R_{V_1}}(r e_1)\bigr)
 = b_{s,Z}(V_0)+b_0(V_1)=b_{s,Z}(S),
\]
where $e_1$ is the first coordinate vector.

For $0<s<1$, Lemma~\ref{basic} gives a minimizer at every volume.
By Proposition~\ref{attained}, we have $M<S$ and coexistence at $M$.
Above $M$ every minimizer is nonspherical, and Lemma~\ref{ell}
excludes collections of ellipsoids.
\end{proof}

\Needspace{9\baselineskip}
We now fix the volume and ask how much charge is needed to keep the ball optimal.

\begin{prop}[Critical charge]\label{criticalcharge}
Let $0<s<3$ and let $Z_c(s,V)$ be the least $Z\ge0$ for which
$B_{R_V}$ minimizes. Then $Z_c(s,V)=0$ for $0<V\le m_1$.
For $V>m_1$ we have
\begin{equation}\label{fixedcharge}
 Z_c(s,V)=
 \begin{cases}
 \displaystyle (3-s)R_V^{s-1}\max_{0<t\le1/2}
 \frac{V\mathcal B(t)/5-\mathcal A(t)}{\mathcal C_s(t)},&1\le s<3,\\[9pt]
 \displaystyle\max_{\substack{|\Omega|=V\\\Omega\ne B_{R_V}}}
 \frac{b_0(V)-\mathcal E_0(\Omega)}
      {A_s(B_{R_V})-A_s(\Omega)},&0<s<1 .
 \end{cases}
\end{equation}
On $(m_1,\infty)$ the map $V\mapsto Z_c(s,V)$ is the continuous,
strictly increasing inverse of $Z\mapsto M(s,Z)$. For $1\le s<3$
these maps are strictly convex and strictly concave, respectively.
\end{prop}
\begin{proof}
For $|\Omega|=V$ and $\Omega\ne B_{R_V}$, strict
rearrangement gives $A_s(B_{R_V})>A_s(\Omega)$. Hence
\[
 b_{s,Z}(V)\le\EE(\Omega)
 \quad\Longleftrightarrow\quad
 Z\ge\frac{b_0(V)-\mathcal E_0(\Omega)}
             {A_s(B_{R_V})-A_s(\Omega)} .
\]
Writing $\Omega=R_VF$ and using \eqref{norm}, we obtain
\[
 R_V^{1-s}Z_c(s,V)=
 \sup_{\substack{|F|=|B_1|\\ F\ne B_1}}
 \frac{\frac{V}{2|B_1|}\bigl(D(B_1,B_1)-D(F,F)\bigr)
       -(|\partial F|-4\pi)}
      {A_s(B_1)-A_s(F)} .
\]
As a supremum of affine functions of $V$, $R_V^{1-s}Z_c(s,V)$ is
convex. By testing with translated balls and applying isoperimetry
and \eqref{attractionbound}, we find
$0\le R_V^{1-s}Z_c(s,V)\le V/\min\{s,1\}$.
We may therefore extend this convex function by zero at $V=0$.
For $0<V'<V$ we obtain
\[
 R_{V'}^{1-s}Z_c(s,V')\le \frac{V'}V R_V^{1-s}Z_c(s,V)
 \quad\Longleftrightarrow\quad
 \frac{Z_c(s,V')}{(V')^{(s+2)/3}}\le\frac{Z_c(s,V)}{V^{(s+2)/3}} .
\]
By \eqref{free} the right side is positive precisely for $V>m_1$.
Hence $Z_c(s,\cdot)$ increases continuously and strictly from zero
to infinity on $(m_1,\infty)$. By \eqref{defM}, for $Z>0$,
\[
 \bigl[Z\ge Z_c(s,V)\ \Longleftrightarrow\ V\le M(s,Z)\bigr]
 \quad\text{and}\quad Z_c(s,M(s,Z))=Z .
\]

For $0<s<1$, we obtain the second maximum in \eqref{fixedcharge}
by taking a nonspherical minimizer at $M=V$. For $1\le s<3$, we
have $M=S$. The splitting cost must be nonnegative for every $t$
and vanish at $t=V_1/V$. This gives the first maximum, with uniqueness
of the maximizing fraction by \eqref{splitparam}.

For $1\le s<3$, we write the expression maximized in \eqref{fixedcharge} as
\[
 \frac{3-s}{\mathcal C_s(t)}\left(\frac3{4\pi}\right)^{(s-1)/3}
 \left[\frac{\mathcal B(t)}5 V^{(s+2)/3}
       -\mathcal A(t)V^{(s-1)/3}\right].
\]
For fixed $t$ this is convex in $V$ since $0\le(s-1)/3<1\le(s+2)/3$.
If equality held at an interior point of a chord of $Z_c$ in
$(m_1,\infty)$, the maximizing fraction there would maximize at both
endpoints, contrary to \eqref{splitparam}. We conclude that
$Z_c(s,\cdot)$ is strictly convex and its inverse $M(s,\cdot)$ strictly concave.
\end{proof}

\Needspace{6\baselineskip}
For $s=1$, we compute $N_c(Z)$ in Corollary~\ref{ion} by replacing
the volume fraction with the ratio of the two radii.

\begin{proof}[Proof of Corollary~\ref{ion}\textup{(i)}]
If a ball of volume $u$ departs, we set $n=R_{V-u}/R_u$.
Since $V-u=n^3u$, at a stationary split we have
\[
 b_{1,Z}'(V-u)=b_0'(u)
 \quad\Longleftrightarrow\quad n^3u+2-Z=n(u+2)
 \quad\Longleftrightarrow\quad Z=n(n^2-1)u-2(n-1).
\]
Hence
\begin{equation}\label{radiuscubic}
 u=\frac{V}{1+n^3}
 \quad\text{and}\quad
 Z=(n-1)\left(\frac{Vn}{n^2-n+1}-2\right).
\end{equation}
We write $d=R_V/R_u=(1+n^3)^{1/3}$. By \eqref{radiuscubic} and
$(d-n)(d^2+dn+n^2)=1$, we can factor the splitting cost as follows.
\begin{equation}\label{pointcost}
 \begin{aligned}
 &\frac{10[b_{1,Z}(V-u)+b_0(u)-b_{1,Z}(V)]}{4\pi R_V^2}\\
 &\quad=\frac{(10-5Z)n^2+10+2u(n^5+1)}{d^2}-(2V+10-5Z)\\
 &\quad=(d-n)\left[10-\frac{V}{(n^2-n+1)^2}
 \bigl(4n-2+(2-n)(d-n)(d+2n)\bigr)\right].
 \end{aligned}
\end{equation}
At $V=S$ and $u=V_1$, we obtain \eqref{pointparam} by setting this cost
equal to zero. By \eqref{splitparam}, $t=1/(1+n^3)$ decreases from $1/2$ to zero
as $Z$ increases from zero to infinity. Thus $n$ increases strictly from
one to infinity.

To bound $n$ from below, we use $V_1<5/2$ in \eqref{radiuscubic} and obtain
\[
 Z=n(n^2-1)V_1-2(n-1)<\tfrac52(n^3-1).
\]
For the upper bound we observe that
\[
 0<(d-n)(d+2n)=\frac{d+2n}{d^2+dn+n^2}\le\frac1n
 \quad\Longrightarrow\quad
 0<4n-2+(2-n)(d-n)(d+2n)<4n .
\]
Substituting into \eqref{pointparam}, we find
\[
 Z=(n-1)\left(\frac{nN_c(Z)}{n^2-n+1}-2\right)
 >(n-1)\left[\tfrac52(n^2-n+1)-2\right]>\tfrac52(n-1)^3.
\]
For $n=2$ we obtain $Z=8$ and $N_c(8)=15$. Here $t=1/9$,
$V_0=40/3$ and $V_1=5/3$, so the limit in \eqref{loggap} is $\log(3/5)$.
To locate $N_c(2)$, we set $Z=2$ in \eqref{radiuscubic}. Then
$u=2/(n^2-1)$ and $V=2n+2/(n-1)$. The cost in \eqref{pointcost}
reduces to $2[(3+Vn^2)/d^2-V]$. We compare the cubes of the two
positive terms by rational arithmetic and obtain
\begin{gather*}
 -4\cdot10^{-7}<(3+Vn^2)^3-V^3(1+n^3)^2<0
   \quad  (n=1.4941944482),\\*
 \displayand
 0<(3+Vn^2)^3-V^3(1+n^3)^2<7\cdot10^{-8}\quad  (n=1.4941944483).
\end{gather*}
By Lemma~\ref{merging} the intervening zero gives the first split.
Since $2n+2/(n-1)$ decreases on $(1,2)$, we obtain
$7.035378916<N_c(2)<7.035378917$.
\end{proof}

In Appendix~\ref{appalgebra} below we derive a polynomial of degree nine for
$N_c(Z)$ and show that $N_c(4)$ cannot be expressed by radicals over
$\mathbb Q$.

\subsection{Large charge, local stability and the energy barrier}\label{tension}

We compare consecutive splitting volumes as $Z\to\infty$.
At $s=1$ the first split gives Corollary~\ref{ion}\textup{(ii)}.

\begin{prop}[Large charge and successive splits]\label{largesplits}
For each fixed $0<s<3$ we have
\begin{equation}\label{generalexpansion}
 S(s,Z)=\frac{4\pi}{3}\left(\frac{3Z}{4\pi}\right)^{\!3/(s+2)}
 +\frac{27}{s+2}\left(\frac{\pi}{15}\right)^{\!1/3}
 \left(\frac{3Z}{4\pi}\right)^{\!1/(s+2)}
 +\frac54-\frac{6}{s+2}+O_s(Z^{-1/(s+2)})\qquad (Z\to\infty).
\end{equation}
The departing volume satisfies $V_1=5/2+O_s(Z^{-1/(s+2)})$ as $Z\to\infty$.
For $1\le s<3$, the optimal partitions with $k$ and $k+1$ satellites
have equal energy at
\[
 V=S+\frac{5k}{2}+O_{s,k}(S^{-1/3})\qquad(Z\to\infty,\ k\text{ fixed}).
\]
\end{prop}
\begin{proof}[Proof of Proposition~\ref{largesplits} and Corollary~\ref{ion}\textup{(ii)}]
We write $R_{\rm eq}=(3Z/(4\pi))^{1/(s+2)}$ for the radius where
the two boundary potentials coincide. By \eqref{marginalradius} and
$7/5<V_1<5/2$,
\[
 0<1-\left(\frac{R_{\rm eq}}{R_{V_0}}\right)^{s+2}
 =\frac{V_0-ZR_{V_0}^{1-s}}{V_0}
 =\frac{V_1+2}{V_1^{1/3}V_0^{2/3}}-\frac2{V_0}
 =O(R_{V_0}^{-2}).
\]
Hence $R_{V_0}=R_{\rm eq}+O_s(R_{\rm eq}^{-1})$ and
$S=|B_{R_{\rm eq}}|+O_s(R_{\rm eq})$. Uniformly for
$w=|B_{R_{\rm eq}}|+O_s(R_{\rm eq})$, we have
\[
 3R_{\rm eq}b_{s,Z}''(w)
 =\frac{R_{\rm eq}}{R_w}
  \left[2-\frac2w+s\left(\frac{R_{\rm eq}}{R_w}\right)^{s+2}\right]
 =s+2+O_s(R_{\rm eq}^{-2}).
\]
Equality in \eqref{secant} now gives
\[
 0<1-\frac{2V_1}5
 =\frac{R_{V_1}}{V_1}\int_{V_0}^S(S-w)b_{s,Z}''(w)\,dw
 =O_s(R_{\rm eq}^{-1}).
\]

We compare the two partitions at $V=S$ for $k=0$, or at the transition
from $k$ to $k+1$ satellites for $k\ge1$ and $1\le s<3$.
For $k\ge1$ Lemma~\ref{split} gives $0<V-S<5(k+1)/2$.
For $j\in\{k,k+1\}$ with $j>0$, we denote the common volume of the
$j$ satellites by $u$. Since
$|V-ju-V_0|\le |V-S|+V_1+jm_1=O_k(1)$, we deduce from
\eqref{exchange} and \eqref{matching} that
\[
 \begin{aligned}
 |u-5/2|\min_{7/5\le w\le m_1}b_0''(w)
 &\le|b_0'(u)-b_0'(5/2)|\\
 &=\left|\int_{V_0}^{V-ju}b_{s,Z}''(w)\,dw
          +\int_{5/2}^{V_1}b_0''(w)\,dw\right|=O_{s,k}(R_{\rm eq}^{-1}).
 \end{aligned}
\]
Thus $u=5/2+O_{s,k}(R_{\rm eq}^{-1})$, also for $k=0$ when $u=V_1$.
Expanding at $u$ and using stationarity, we obtain
\[
 \begin{aligned}
 &b_{s,Z}(V-5j/2)+jb_0(5/2)-b_{s,Z}(V-ju)-jb_0(u)\\
 &\qquad=j(5/2-u)\bigl[b_0'(u)-b_{s,Z}'(V-ju)\bigr]+O_{s,k}(R_{\rm eq}^{-2})
 =O_{s,k}(R_{\rm eq}^{-2}).
 \end{aligned}
\]
For $j=0$ the energy is unchanged. Subtracting the two energies at
the transition gives
\[
 \frac25\int_{V-5(k+1)/2}^{V-5k/2} b_{s,Z}'(w)\,dw
 =\frac{b_0(5/2)}{5/2}+O_{s,k}(R_{\rm eq}^{-2}).
\]
Since $R_{\rm eq}b_{s,Z}'(|B_{R_{\rm eq}}|)=2$, integration of the
expansion of $b_{s,Z}''$ gives, throughout this interval,
\[
 R_{\rm eq} b_{s,Z}'(w)
 =2+\frac{s+2}3(w-|B_{R_{\rm eq}}|)+O_{s,k}(R_{\rm eq}^{-1}).
\]
The midpoint of the interval is $V-5(2k+1)/4$. Averaging, we obtain
\[
 \begin{aligned}
 2+\frac{s+2}3\left(V-|B_{R_{\rm eq}}|-\frac{5(2k+1)}4\right)
 &=\frac{9R_{\rm eq}}{2R_{5/2}}+O_{s,k}(R_{\rm eq}^{-1})\\
 &=9(\pi/15)^{1/3}R_{\rm eq}+O_{s,k}(R_{\rm eq}^{-1}).
 \end{aligned}
\]
For $k=0$ we obtain \eqref{generalexpansion}. In particular, for $s=1$
we have $N_c(Z)=M(1,Z)=S(1,Z)$, $|B_{R_{\rm eq}}|=Z$ and $5/4-6/3=-3/4$. Subtracting the
identity for $k=0$ from that for general $k$, we obtain the asserted
spacing.
\end{proof}

\Needspace{7\baselineskip}
For a point nucleus we compare the binding threshold with the volume
selected by a chemical potential.

\begin{lemma}[Mass selected by a chemical potential]\label{chemical}
Let $s=1$, $Z\ge2$ and $0<\mu<b_0'(5/2)$. The function
$V\mapsto E_{1,Z}(V)-\mu V$ on $[0,\infty)$ has a unique minimum
at the solution of $b_{1,Z}'(V)=\mu$. As $\mu\uparrow b_0'(5/2)$,
this volume increases to $V_{\rm core}$ of Lemma~\ref{split}, with
\[
 0<N_c(Z)-V_{\rm core}<\frac52
 \quad\text{and}\quad
 N_c(Z)-V_{\rm core}=\frac54+O(Z^{-1/3})\qquad(Z\to\infty).
\]
\end{lemma}
\begin{proof}
By \eqref{free} and \eqref{bform}, we have
\[
 \min_{w>0}\frac{E_0(w)}w
 =\min_{u>0}\frac{b_0(u)}u
 =\frac{b_0(5/2)}{5/2}=b_0'(5/2).
\]
For $0<\mu<b_0'(5/2)$, Theorem~\ref{unified} gives
\[
 \begin{aligned}
 \inf_{V\ge0}\{E_{1,Z}(V)-\mu V\}
 &=\inf_{v\ge0}\{b_{1,Z}(v)-\mu v\}+
   \inf_{w\ge0}\{E_0(w)-\mu w\}\\
 &=\inf_{v\ge0}\{b_{1,Z}(v)-\mu v\},
 \end{aligned}
\]
since $E_0(w)-\mu w\ge[b_0'(5/2)-\mu]w$. No positive volume escapes.
Moreover,
\[
 b_{1,Z}'(V)=\frac{V+2-Z}{R_V}
 \quad\text{and}\quad
 b_{1,Z}''(V)=\frac{2V+Z-2}{3VR_V}>0 .
\]
Thus $b_{1,Z}'$ increases from a nonpositive limit to $+\infty$.
Solving $b_{1,Z}'(V)=\mu$, we obtain a unique minimizing volume.
As $\mu\uparrow b_0'(5/2)$, this volume increases to $V_{\rm core}$.
By Lemma~\ref{split} with $k=0$, $0<N_c(Z)-V_{\rm core}<5/2$.
Thus $V_{\rm core}=Z+O(Z^{1/3})$ by Corollary~\ref{ion}, and we find
\[
 \begin{aligned}
 V_{\rm core}-Z
 &=R_{V_{\rm core}}b_0'(5/2)-2\\
 &=3(27V_{\rm core}/20)^{1/3}-2
 =3(27Z/20)^{1/3}-2+O(Z^{-1/3}).
 \end{aligned}
\]
Subtracting this expansion from that in Corollary~\ref{ion}, we obtain
$N_c(Z)-V_{\rm core}=5/4+O(Z^{-1/3})$.
\end{proof}

\Needspace{9\baselineskip}
For $0<s<1$, we compare $R_M$ with the radius at which the radial forces balance,
\[
 \frac{|B_r|}{r^2}=\frac{sZ}{r^{s+1}}
 \quad\Longleftrightarrow\quad
 r=\left(\frac{3sZ}{4\pi}\right)^{1/(s+2)}.
\]
\begin{prop}[The radius at the loss of optimality]\label{forceradius}
For each $0<s<1$ there is a constant $c_s>0$ such that for all $Z>0$,
\begin{equation}\label{thinbound}
 c_s\le R_{M(s,Z)}-\left(\frac{3sZ}{4\pi}\right)^{\!1/(s+2)}
 <\frac{9}{4\pi^{1/3}} .
\end{equation}
In particular,
\[
 \lim_{Z\to\infty}\frac{M(s,Z)}{S(s,Z)}=s^{3/(s+2)}.
\]
\end{prop}
\begin{proof}
\textit{Step 1. The upper bound.}
We write $R=R_M$ for the critical radius.
If $M-sZR^{1-s}<m_1$, the ball would still minimize just above $M$
by \eqref{deficits}. Hence by \eqref{modesformula} we have
\[
 m_1\le M-sZR^{1-s}< k(k+1)-2+\frac{3M}{2k+1}\qquad(k\ge1).
\]
We take $x=(3M/4)^{1/3}=\pi^{1/3}R>1$ and $k=\lfloor x\rfloor$.
Since $|k+1/2-x|\le1/2$ and $x/(k+1/2)<2$,
\[
 \begin{aligned}
 k(k+1)-2+\frac{3M}{2k+1}
 &=(k+1/2)^2+\frac{2x^3}{k+1/2}-\frac94\\
 &=3x^2+(k+1/2-x)^2\left(1+\frac{2x}{k+1/2}\right)-\frac94
 <3\pi^{2/3}R^2 .
 \end{aligned}
\]
To pass from volume to radius, we apply
$1-t\le1-t^{s+2}\le(s+2)(1-t)$ for $0\le t\le1$ to the identity
\begin{equation}\label{forceid}
 \frac{3(M-sZR^{1-s})}{4\pi R^2}
 =R\left[1-\left(\frac{(3sZ/(4\pi))^{1/(s+2)}}R\right)^{s+2}\right]
\end{equation}
and obtain
\[
 \frac{3(M-sZR^{1-s})}{4\pi(s+2)R^2}
 \le R-\left(\frac{3sZ}{4\pi}\right)^{1/(s+2)}
 \le\frac{3(M-sZR^{1-s})}{4\pi R^2}<\frac9{4\pi^{1/3}}.
\]

\smallskip\noindent\textit{Step 2. A moment estimate at coexistence.}
For bounded $R$ the lower bound follows from $M-sZR^{1-s}\ge m_1$.
For large $R$ we have $R\ge4$ and $sZR^{1-s}\ge M/2$ by the upper
bound just proved. It remains to show that $M-sZR^{1-s}\ge c_sR^2$
in this range.

By Proposition~\ref{attained}, we can choose a nonspherical minimizer
$\Omega$ at volume $M$. To compare $\Omega$ with $B_R$, we write
$x=r\theta$ and set
\[
 \rho(x)=\ind_\Omega(x)-\ind_{B_R}(x)
 \quad\text{and}\quad
 d_R(r)=\frac{|r-R|}{\max\{1,r/R\}} .
\]
For the Lipschitz field $X(r\theta)=\min\{2r/R,1\}\theta$ with $X(0)=0$, we have
\[
 \Div X(x)=\begin{cases}6/R,&r<R/2,\\2/r,&r>R/2,\end{cases}
 \quad\text{and}\quad J=\int_{\partial\Omega}(1-X(x)\cdot\nu(x))\,dS_x\ge0.
\]
We apply the divergence theorem using $X=\nu_{B_R}$ on $\partial B_R$.
Since $\int_{\R^3}\rho(x)\,dx=0$ and $|\Div X-2/R|\le8d_R(r)/R^2$, we obtain
\[
 \begin{aligned}
 |\partial\Omega|-|\partial B_R|
 &=J+\int_{\R^3}\rho(x)\bigl(\Div X(x)-2/R\bigr)\,dx\\
 &\ge J-\frac{8}{R^2}\int_{\Omega\diff B_R}d_R(|x|)\,dx.
 \end{aligned}
\]
Similarly, we subtract the boundary values of the potentials to obtain
\[
 \begin{aligned}
 0=\EE(\Omega)-b_{s,Z}(M)
 &=|\partial\Omega|-|\partial B_R|+\tfrac12D(\rho,\rho)\\
 &\quad+\int_{\R^3}\rho(x)\left[\Phi_{B_R}(x)-\Phi_{B_R}(R)
                                -Z(|x|^{-s}-R^{-s})\right]\,dx.
 \end{aligned}
\]
By Newton's formula we have
\[
 \left|\Phi_{B_R}(r)-\Phi_{B_R}(R)\right|
 =\frac M{R^2}d_R(r)\begin{cases}(1+r/R)/2,&r\le R,\\1,&r>R.\end{cases}
\]
On $[0,1)$ both $(1-x)^{-s}-1$ and $1-(1-x)^s$ vanish at zero,
have slope $s$ there and have second derivative at least $s(1-s)$.
Taylor's inequality at $x=d_R(r)/R$ gives
\[
 R^s|r^{-s}-R^{-s}|=
 \begin{cases}
 (R/r)^s-1,&0<r\le R,\\
 1-(R/r)^s,&r>R
 \end{cases}
 \ \ge s\frac{d_R(r)}R+\frac{s(1-s)}2\frac{d_R(r)^2}{R^2}.
\]
Since $(|x|-R)\rho(x)\ge0$, we can now bound the potential integral from below by
\[
 \int_{\Omega\diff B_R}
 \left[\frac{sZR^{1-s}-M}{R^2}d_R(|x|)
             +\frac{s(1-s)Z}{2R^{s+2}}d_R(|x|)^2\right]\,dx .
\]
We conclude that
\begin{equation}\label{momentbound}
 J+\tfrac12 D(\rho,\rho)
 +\frac{s(1-s)Z}{2R^{s+2}}\int_{\Omega\diff B_R}d_R(|x|)^2\,dx
 \le\frac{M-sZR^{1-s}+8}{R^2}\int_{\Omega\diff B_R}d_R(|x|)\,dx .
\end{equation}

\smallskip\noindent\textit{Step 3. Projection onto the sphere.}
We control the first moment in \eqref{momentbound} by proving
\begin{equation}\label{layertrace}
 \int_{\Omega\diff B_R}d_R(|x|)\,dx\le C\left(J+D(\rho,\rho)
   +\int_{\Omega\diff B_R}d_R(|x|)^2\,dx\right).
\end{equation}
For $|r-R|\ge1/2$ we have $d_R(r)\ge1/3$, hence $d_R(r)\le3d_R(r)^2$.
To estimate the first moment in the remaining layer, we project onto
$\Sigma=\partial B_R$. We choose a smooth cutoff $0\le\chi_R\le1$
supported in $|r-R|<1$, equal to one on $|r-R|\le1/2$ and satisfying
$|\chi_R'|\le4$. We define the projected density by
\[
 \rho_\Sigma(R\theta)=\int_0^\infty\chi_R(r)\rho(r\theta)(r/R)^2\,dr,\qquad \theta\in\sph .
\]
We first consider rays along which $\ind_\Omega(r\theta)$ is
nonincreasing for $|r-R|<1$. On each such ray the intersections of $\Omega$ and $B_R$
with the layer are nested initial intervals. Hence $\rho$ has one
sign and its support in $|r-R|<1/2$ is an interval adjacent to $R$
or is empty. In either case we have
\[
 \int_{R-1/2}^{R+1/2}d_R(r)|\rho(r\theta)|(r/R)^2\,dr
 \le C\left(\int_{R-1/2}^{R+1/2}|\rho(r\theta)|\,dr\right)^2
 \le C|\rho_\Sigma(R\theta)|^2.
\]
On the other rays the first moment in the layer is uniformly bounded.
The map $x\mapsto Rx/|x|$ has surface Jacobian $R^2|\nu(x)\cdot x|/|x|^3$.
By the area formula tangencies project onto a null set. Each remaining
such ray has a transverse entry, where $\nu\cdot\theta<0$ and
$1-X\cdot\nu\ge1$. Thus the area covered by these rays on $\Sigma$ is at most
\[
 \int_{\partial\Omega\cap\{x:\,\bigl||x|-R\bigr|<1,\ \nu(x)\cdot x<0\}}
 \frac{R^2|\nu(x)\cdot x|}{|x|^3}\,dS_x\le CJ .
\]
Integrating over $\Sigma$, we conclude that
\[
 \int_{(\Omega\diff B_R)\cap(B_{R+1/2}\sm B_{R-1/2})} d_R(|x|)\,dx
 \le C\left(J+\int_\Sigma |\rho_\Sigma(y)|^2\,dS_y\right).
\]

\smallskip\noindent\textit{Step 4. A local estimate for the projected density.}
On a geodesic disk $P\subset\Sigma$ of radius one we use the Coulomb
energy to control the mean and the deviation of the normal from the radial
direction to control the variation. We write
\[
 P^*=\{r\theta:R\theta\in P,\ |r-R|<1\}
 \quad\text{and}\quad
 J_P=\int_{\partial\Omega\cap P^*}(1-X(x)\cdot\nu(x))\,dS_x .
\]
If $J_P>1$, then $|\rho_\Sigma|\le4$ gives
$\int_P|\rho_\Sigma(y)|^2\,dS_y\le CJ_P$. We now assume $J_P\le1$.

For every smooth tangent field $Y$ compactly supported in $P$ with $|Y|\le1$,
radial extension gives
\[
 \Div_x\bigl(\chi_R(r)(r/R)Y(R\theta)\bigr)
 =\chi_R(r)\Div_\Sigma Y(R\theta),\qquad x=r\theta .
\]
Since $Y\cdot X=0$, the flux through $\partial B_R$ vanishes.
By the divergence theorem and $|\nu-X|^2=2(1-X\cdot\nu)$ in the layer,
\[
 \begin{aligned}
 \left|\int_P\rho_\Sigma(y)\Div_\Sigma Y(y)\,dS_y\right|^2
 &=\left|\int_{\partial\Omega\cap P^*}\chi_R(r)\frac rR
  Y(R\theta)\cdot(\nu(x)-X(x))\,dS_x\right|^2\\
 &\le C J_P\int_{\partial\Omega\cap P^*}\chi_R(r)^2|Y(R\theta)|^2\,dS_x .
 \end{aligned}
\]
The last integral is uniformly bounded. Indeed $X\cdot\nabla_x|Y(R\theta)|^2=0$,
so writing $1=(1-X\cdot\nu)+X\cdot\nu$ gives
\[
 \int_{\partial\Omega\cap P^*}\chi_R(r)^2|Y(R\theta)|^2\,dS_x
 \le J_P+\int_{\Omega\cap P^*}|Y(R\theta)|^2
  \Div_x\bigl(\chi_R(r)^2X(x)\bigr)\,dx\le1+C|P^*|\le C .
\]
Taking the supremum over $Y$ proves that $\rho_\Sigma$ has bounded
variation on $P$, with $|D_\Sigma\rho_\Sigma|(P)^2\le CJ_P$.

We choose $\zeta\in C_c^\infty(P)$ with $\int_P\zeta(y)\,dS_y=1$ and
$\|\zeta\|_{C^1}\le C$. Testing $-\Delta\Phi_\rho=4\pi\rho$ gives
\[
 \left|\int_P\zeta(y)\rho_\Sigma(y)\,dS_y\right|^2
 =\left|\frac1{4\pi}\int_{P^*}\nabla\Phi_\rho(x)\cdot
    \nabla_x\bigl(\chi_R(r)\zeta(R\theta)\bigr)\,dx\right|^2
 \le C\int_{P^*}|\nabla\Phi_\rho(x)|^2\,dx .
\]
The two-dimensional Sobolev--Poincar\'e inequality is uniform on $P$,
since geodesic coordinates are uniformly bi-Lipschitz for $R\ge4$.
Writing $\bar\rho_P$ for the average of $\rho_\Sigma$ on $P$, we have
\[
 \left|\bar\rho_P-\int_P\zeta(y)\rho_\Sigma(y)\,dS_y\right|
 \le\|\zeta\|_{L^2(P)}\|\rho_\Sigma-\bar\rho_P\|_{L^2(P)}
 \le C|D_\Sigma\rho_\Sigma|(P).
\]
Thus
\[
 \begin{aligned}
 \int_P|\rho_\Sigma(y)|^2\,dS_y
 &\le C\left[\left|\int_P\zeta(y)\rho_\Sigma(y)\,dS_y\right|^2
             +|D_\Sigma\rho_\Sigma|(P)^2\right]\\
 &\le C\left(J_P+\int_{P^*}|\nabla\Phi_\rho(x)|^2\,dx\right).
 \end{aligned}
\]
The last bound holds also when $J_P>1$.
The disks centered at a maximal $1/2$-separated set on $\Sigma$
cover it with bounded overlap by area comparison. Summing gives
\[
 \int_\Sigma|\rho_\Sigma(y)|^2\,dS_y
 \le C\left(J+\int_{\R^3}|\nabla\Phi_\rho(x)|^2\,dx\right)
 = C\bigl(J+4\pi D(\rho,\rho)\bigr).
\]
This proves \eqref{layertrace}.

\smallskip\noindent\textit{Step 5. The lower bound.}
Since $|\Omega\diff B_R|>0$ and $d_R$ vanishes only at $R$, the first moment is positive. We divide
\eqref{momentbound} by this moment and use \eqref{layertrace} and
$sZR^{1-s}\ge M/2$ to get
\[
 \frac{M-sZR^{1-s}+8}{R^2}
 \ge\frac1C\min\left\{\frac12,\frac{s(1-s)Z}{2R^{s+2}}\right\}
 \ge\frac1C\min\left\{\frac12,\frac{\pi(1-s)}3\right\}.
\]
For large $R$ we can absorb $8/R^2$ and conclude by \eqref{forceid}.

Cubing the bounds for $R_M$ in \eqref{thinbound}, we obtain, for
some $0<c_s<C_s$ and all sufficiently large $Z$,
\[
 c_s Z^{2/(s+2)}
 \le M(s,Z)-\frac{4\pi}3\left(\frac{3sZ}{4\pi}\right)^{\!3/(s+2)}
 \le C_s Z^{2/(s+2)} .
\]
Comparing with \eqref{generalexpansion} gives the limit.
\end{proof}

For $s=1/2$ we obtain $M/S\to2^{-6/5}<1/2$.
It remains open whether
$Z^{-2/(s+2)}[M(s,Z)-\tfrac{4\pi}3(3sZ/(4\pi))^{3/(s+2)}]$
has a limit as $Z\to\infty$.

\Needspace{7\baselineskip}
To improve the upper bound as $s\uparrow1$, we place a ball of fixed
radius just outside the large drop.

\begin{prop}[A comparison at finite separation]\label{satelliteradius}
For $0<s<1$,
\[
 \limsup_{Z\to\infty}
 \left[R_{M(s,Z)}-\left(\frac{3sZ}{4\pi}\right)^{1/(s+2)}\right]
 \le\frac1{s+2}\min\left\{\frac9{4\pi^{1/3}},
 \left(\frac{45}{4\pi(7-s)}\right)^{1/3}
 \sqrt{\frac{3(1-s)(7-s)}5}\right\}.
\]
The second bound improves the first precisely when
$256(1-s)^3(7-s)<1215$.
\end{prop}
\begin{proof}
We again write $R=R_M$. Expanding \eqref{forceid} by \eqref{thinbound}
and using the upper estimate in the preceding proof, we obtain
\[
 (s+2)\left[R-\left(\frac{3sZ}{4\pi}\right)^{1/(s+2)}\right]+O(R^{-1})
 =R\left(1-\frac{sZR^{1-s}}M\right)<\frac9{4\pi^{1/3}} .
\]
For the second bound we fix a satellite radius $t>0$ and place its center at distance $a>t$ from $\partial B_R$. We compare $B_R$ with
$B_{R_{M-|B_t|}}\cup B_t((R+a)e_1)$. Since $b_{s,Z}''=O(R^{-1})$
on $[M-|B_t|,M]$, the saving per unit volume of the removed shell is
\[
 \frac{b_{s,Z}(M)-b_{s,Z}(M-|B_t|)}{|B_t|}
 = b_{s,Z}'(M)+O(R^{-1})=\frac MR-\frac Z{R^s}+O(R^{-1}).
\]
By Newton's theorem the repulsion between the two balls per unit
satellite volume is $(M-|B_t|)/(R+a)$. To compute the attraction,
we use the identities
\[
 \Delta |y|^{-s}=s(s-1)|y|^{-s-2}\quad(y\ne0)
 \quad\text{and}\quad
 \frac1{|B_t|}\int_{B_t}y_i y_j\,dy=\frac{t^2}5\delta_{ij}\qquad(1\le i,j\le3).
\]
Expanding about the center of the satellite, we find
\[
 \begin{aligned}
 \frac{A_s(B_t((R+a)e_1))}{|B_t|}
 &=\frac1{|B_t|}\int_{B_t}|(R+a)e_1+y|^{-s}\,dy\\
 &=(R+a)^{-s}+\frac{s(s-1)t^2}{10(R+a)^{s+2}}+O(R^{-s-3})\\
 &=R^{-s}-\frac{sa}{R^{s+1}}
   +\frac{s}{2R^{s+2}}\left[(s+1)a^2-\frac{1-s}{5}t^2\right]
   +O(R^{-s-3}).
 \end{aligned}
\]
Since $sZ/R^{s+2}=4\pi/3+O(R^{-1})$ and
$b_0(|B_t|)/|B_t|=3/t+4\pi t^2/5$, we obtain by optimality at $M$
\[
 \begin{aligned}
 0&\le\frac{b_0(|B_t|)}{|B_t|}
 +\frac{M-|B_t|}{R+a}-\frac MR
 -Z\left[\frac{A_s(B_t((R+a)e_1))}{|B_t|}-R^{-s}\right]+O(R^{-1})\\
 &=\frac3t+\frac{2\pi(7-s)}{15}t^2
   +\frac{2\pi(1-s)}3a^2-\frac{M-sZR^{1-s}}{R^2}a+O(R^{-1}).
 \end{aligned}
\]
Multiplying by $3/(4\pi a)$ and taking the upper limit, we get
\[
 \limsup_{Z\to\infty}R\left(1-\frac{sZR^{1-s}}M\right)
 \le\frac1a\left(\frac9{4\pi t}+\frac{7-s}{10}t^2\right)+\frac{1-s}{2}a .
\]
The right side has an unconstrained minimum on $(0,\infty)^2$.
Minimizing in $t$ and then in $a$ gives
\[
 t^3=\frac{45}{4\pi(7-s)}
 \quad\text{and}\quad
 \frac{a}t=\sqrt{\frac{3(7-s)}{5(1-s)}}>1 .
\]
Thus the minimizing pair is admissible. We obtain the upper bound
$t\sqrt{3(1-s)(7-s)/5}$. The sixth power of its ratio to
$9/(4\pi^{1/3})$ is $256(1-s)^3(7-s)/1215$, as claimed.
\end{proof}

\Needspace{7\baselineskip}
For a lower bound at fixed $Z$, we fill a small ball about the nucleus
and compare with a Coulomb field.

\begin{prop}[A sufficient condition for the ball]\label{finitecharge}
Let $0<s<1$ and $V,Z>0$. Choose a Coulomb charge $z$, a comparison
volume $V'$ and a radius fraction $c$ with $0<z<V'\le V$, $V'\le N_c(z)$
and $0<c<1$. Suppose that
\begin{equation}\label{finiteconditions}
 sZR_V^{1-s}\ge z+V-V',\qquad z\ge 3+\tfrac32 V'c(1+c^3)^{2/3}\quad\text{and}\quad
 ZR_V^{1-s}\frac{c^{1-s}-c}{1-c}\ge z+\tfrac12(V-V')c(1+c).
\end{equation}
Then $V<M(s,Z)$.
\end{prop}
\begin{proof}
We first show that the Coulomb energy at any volume at least $V'$
is bounded below by $b_{1,z}(V')$. For $v,w\ge0$ with $v+w\ge V'$,
we obtain from Theorem~\ref{unified} and \eqref{env} that
\[
 b_{1,z}(v)+E_0(w)\ge
 \begin{cases}
 b_{1,z}(v)+E_0(V'-v),&v<V',\\
 b_{1,z}(v),&v\ge V'
 \end{cases}
 \quad\ge b_{1,z}(V').
\]
Indeed $E_0$ increases with volume by \eqref{free} and strict increase
of $b_0$. The ball minimizes at $V'$, and $b_{1,z}'(v)=(v+2-z)/R_v>0$ for $v\ge V'$.

For $|\Omega|=V$ we set $\widetilde\Omega=\Omega\cup B_{cR_V}$.
Since $|(V'/V)^{1/3}\widetilde\Omega|\ge V'$, we can apply the
preceding bound to $(V'/V)^{1/3}\widetilde\Omega$. Scaling back, we find
\[
 |\partial \widetilde\Omega|+\frac{V'}{2V}D(\widetilde\Omega,\widetilde\Omega)-zA_1(\widetilde\Omega)
 \ge 4\pi R_V^2+\frac{V'}{2V}D(B_{R_V},B_{R_V})-zA_1(B_{R_V}).
\]
By submodularity of perimeter, isoperimetry and rearrangement, we have
\begin{gather*}
 |\partial\widetilde\Omega|-|\partial\Omega|
 \le4\pi(cR_V)^2-|\partial(\Omega\cap B_{cR_V})|
 \le\frac{3|\widetilde\Omega\sm\Omega|}{cR_V},\\*
 \displayand
 \tfrac12\big[D(\widetilde\Omega,\widetilde\Omega)-D(\Omega,\Omega)\big]
 \le\int_{\widetilde\Omega\sm\Omega}\Phi_{\widetilde\Omega}(x)\,dx
 \le 2\pi R_V^2(1+c^3)^{2/3}|\widetilde\Omega\sm\Omega|.
\end{gather*}
In the first bound we used $1-t^{2/3}\le1-t$ with
$t=|\Omega\cap B_{cR_V}|/|B_{cR_V}|$. For the remaining fraction $1-V'/V$ of the repulsion we use
positivity of $D$ and $|\Omega|=|B_{R_V}|$ to obtain
\[
 \tfrac12\big[D(\Omega,\Omega)-D(B_{R_V},B_{R_V})\big]
 \ge\int_{\R^3}(\ind_\Omega(x)-\ind_{B_{R_V}}(x))
     \left(\Phi_{B_{R_V}}(x)-V/R_V\right)\,dx.
\]
For $t=|x|/R_V$, Newton's formula gives
\[
 \frac{R_V}{V}\Phi_{B_{R_V}}(x)-1
 =\begin{cases}
 (1-t^2)/2,& t\le1,\\
 t^{-1}-1,&t>1.
 \end{cases}
\]
We subtract the boundary values of the potentials and factor out
$t^{-1}-1$ from the remaining radial terms. Thus we set
\[
 \Psi(t)=(t^{-1}-1)
 \left[ZR_V^{1-s}\frac{t^{1-s}-t}{1-t}-z
 -(V-V')\min\{t(1+t)/2,1\}\right]
 \quad (t\ne1).
\]
With $\Psi(1)=0$, we obtain from the preceding estimates
\[
 \begin{aligned}
 R_V\bigl(\EE(\Omega)-b_{s,Z}(V)\bigr)
 &\ge\int_{B_{cR_V}\sm\Omega}
 \left[\frac{zR_V}{|x|}-\frac3c-\frac{3V'}2(1+c^3)^{2/3}\right]\,dx\\
 &\quad+\int_{\R^3}(\ind_{B_{R_V}}(x)-\ind_\Omega(x))\Psi(|x|/R_V)\,dx .
 \end{aligned}
\]
To determine the sign of $\Psi$, we use the identity
\[
 \frac{t^{1-s}-t}{1-t}
 =1-(1-s)\int_0^1[1+\theta(t-1)]^{-s}\,d\theta.
\]
The fraction on the left is strictly increasing and concave, with
limit $s$ at $t=1$. By \eqref{finiteconditions}, the bracket in
$\Psi$ is nonnegative at $c$ and $1$. Since it is concave on
$[c,1]$ and strictly increasing on $(1,\infty)$, we have
\[
 \Psi(t)\ge0\quad(c\le t\le1)
 \quad\text{and}\quad
 \Psi(t)<0\quad(t>1).
\]
For $0<t<c$ we combine the two integrands. By $sZR_V^{1-s}\ge z+V-V'$,
we have
\[
 (\Psi(t)+z/t)'=-sZR_V^{1-s}t^{-s-1}+(V-V')t<0\quad\text{and}\quad
 \Psi(t)+z/t\ge\Psi(c)+z/c\ge z/c\ge 3/c+\tfrac32V'(1+c^3)^{2/3}.
\]
Thus for $\Omega\ne B_{R_V}$ we obtain
\[
 R_V\bigl(\EE(\Omega)-b_{s,Z}(V)\bigr)
 \ge-\int_{\Omega\sm B_{R_V}}\Psi(|x|/R_V)\,dx>0 .
\]
The ball therefore minimizes uniquely at $V$. By coexistence at $M$
we conclude that $V<M$.
\end{proof}

\Needspace{5\baselineskip}
We combine this criterion with a two-ball test to bound $M$ from both sides.

\begin{lemma}[A numerical example]\label{halfchargeexample}
We have $97<M(1/2,100)<133.664$.
\end{lemma}
\begin{proof}
For the lower bound we apply Proposition~\ref{finitecharge} with
$V=97$ and $(V',z,c)=(72,59.4,0.48)$. To verify \eqref{finiteconditions},
we compute
\begin{gather*}
 50\sqrt{R_{97}}-84.4>0.014,\qquad
 56.4-108c(1+c^3)^{2/3}>0.805,\\*
 \displayand
 100\sqrt{R_{97}}\,\frac{\sqrt c-c}{1-c}-59.4-12.5c(1+c)>0.816.
\end{gather*}
To check $V'\le N_c(z)$, we take $n=3.358$ in \eqref{pointparam}.
We obtain a charge in $(59.305,59.306)$ and a threshold in
$(72.107,72.108)$. By monotonicity, $V'=72<72.107<N_c(59.4)$.

For the upper bound we take $V=133.664$ and use the competitor
\[
 \Omega=B_{R_{131.094}}(-0.019e_1)\cup B_{R_{2.57}}(6.82e_1).
\]
The balls are disjoint since their radii sum to less than $4.002$.
For $y>0$ we integrate first in angle and then in radius to obtain
\[
 \begin{aligned}
 A_{1/2}(B_{R_w}(ye_1))
 &=2\pi\int_0^{R_w}\int_{-1}^1\frac{r^2}{(r^2+y^2+2ryt)^{1/4}}\,dt\,dr\\
 &=\frac{4\pi}{3y}\int_0^{R_w}r\big[(r+y)^{3/2}-|r-y|^{3/2}\big]\,dr\\
 &=\frac{8\pi}{105y}\left[(5R_w-2y)(R_w+y)^{5/2}
 -(5R_w+2y)(R_w-y)|R_w-y|^{3/2}\right].
 \end{aligned}
\]
By Newton's theorem we can write the excess energy as the sum of
the three terms on the left in the following estimates.
\begin{gather*}
 b_0(131.094)+b_0(2.57)-b_0(V)<-95.495546,\qquad
 131.094\cdot2.57/6.839<49.263282,\\*
 \displayand
 100\left[\frac{6V}{5\sqrt{R_V}}-A_{1/2}(\Omega)\right]<46.232106.
\end{gather*}
Thus $\mathcal E_{1/2,100}(\Omega)-b_{1/2,100}(V)<-0.000158$.
For these rational bounds we use $3.141592653589793<\pi<3.141592653589794$.
At each square or cube root we round the two endpoints outwards to
multiples of $10^{-15}$, checking them by squaring or cubing.
\end{proof}

\Needspace{8\baselineskip}
By dilation we pass from large charge to small surface tension.

\begin{corollary}[Weak surface tension]\label{weakperimeter}
Let $Z>0$ and replace $|\partial\Omega|$ in \eqref{power} by $\tau|\partial\Omega|$.
For fixed $0<s<1$ the two critical volumes satisfy, as $\tau\downarrow0$,
\[
 \tau M(s,Z\tau^{-(s+2)/3})
 =\frac{4\pi}3\left(\frac{3sZ}{4\pi}\right)^{3/(s+2)}
    +O_{s,Z}(\tau^{1/3})\quad\text{and}\quad
 \tau S(s,Z\tau^{-(s+2)/3})
 =\frac{4\pi}3\left(\frac{3Z}{4\pi}\right)^{3/(s+2)}
    +O_{s,Z}(\tau^{2/3}).
\]
In particular, if we fix $V$ such that
\[
 \left(\frac{3sZ}{4\pi}\right)^{1/(s+2)}
 <R_V<\left(\frac{3Z}{4\pi}\right)^{1/(s+2)}
\]
then for all sufficiently small $\tau>0$ the centered ball has lower
energy than every nontrivial partition into balls at infinity, while
every minimizer has a nonellipsoidal component.
For $s=1$ the two thresholds coincide and the largest bound volume satisfies
\[
 \tau N_c(Z/\tau)=Z+3(27Z/20)^{1/3}\tau^{2/3}
                 -\frac34\tau+O_Z(\tau^{4/3})\qquad(\tau\downarrow0).
\]
For $s=1$ and $\tau=0$, the infimum is constant for $V\ge Z$ and is
attained in this range only at $V=Z$ \cite{LO,LW}.
\end{corollary}
\begin{proof}
We have
\[
 \tau |\partial\Omega|+\tfrac12 D(\Omega,\Omega)-ZA_s(\Omega)
 =\tau^{5/3}\mathcal E_{s,\,Z\tau^{-(s+2)/3}}(\tau^{-1/3}\Omega).
\]
The dilation multiplies volume by $\tau^{-1}$. For $0<s<1$,
\eqref{thinbound} and \eqref{generalexpansion} give the two expansions.
The radius condition places $V$ strictly between the two thresholds for
small $\tau$. We conclude by Theorem~\ref{classification} and
Lemma~\ref{merging}. For $s=1$ we apply Corollary~\ref{ion}\textup{(ii)}
with charge $Z/\tau$.

Finally, let $s=1$, $\tau=0$ and $V\ge Z$. We put $B=B_{R_Z}$ and
$\rho=\ind_\Omega-\ind_B$. Since $\Phi_B(x)=Z/|x|$ outside $B$, Newton's theorem gives
\[
 \begin{aligned}
 &\tfrac12[D(\Omega,\Omega)-D(B,B)]-Z[A_1(\Omega)-A_1(B)]\\
 &\qquad=\tfrac12D(\rho,\rho)+\int_{B\sm\Omega}
                \left(\frac Z{|x|}-\Phi_B(x)\right)\,dx
 \ge\tfrac12D(\rho,\rho)\ge0 .
 \end{aligned}
\]
Equality forces $\Omega=B$ up to a null set. For $V>Z$ we keep $B$ and
send $n$ equal balls of total volume $V-Z$ to infinity with all pairwise
distances tending to infinity. Their total self-energy is
$3(V-Z)^2/(5nR_{(V-Z)/n})=O(n^{-2/3})$. We now let $n\to\infty$.
\end{proof}

\Needspace{6\baselineskip}
To prove Corollary~\ref{localgap}, we return to unit surface tension
and compare $N_c(Z)$ with the first volume at which a spherical harmonic
mode becomes neutral.

\begin{proof}[Proof of Corollary~\ref{localgap}]
For $s=1$ and $k\ge2$, we obtain from \eqref{modesformula}
\[
 \Lambda_k=\frac{2(k-1)}{2k+1}
 \left(\frac{(2k+1)[k(k+1)-2+Z]}{2(k-1)}-V\right).
\]
The first zero over all degrees occurs at
\[
 V_{\mathrm{loc}}=\min_{k\ge2}
 \frac{(2k+1)[k(k+1)-2+Z]}{2(k-1)}.
\]
The minimum is attained since the terms tend to infinity with $k$.
To compare with La Manna's normalization in dimension three, we write
\[
 |\partial\Omega|+D(\Omega,\Omega)-ZA_1(\Omega)
 =2^{-2/3}\mathcal E_{1,Z}(2^{1/3}\Omega).
\]
Thus $V=2|B_r|$ for a ball of radius $r$ in his normalization.
By \cite[(2.7)]{LM}, the term of degree $k$ in \cite[(2.10)]{LM} is
\[
 \frac{k(k+1)-2+Z}{8\pi(1/3-1/(2k+1))}-r^3
 =\frac{3(2k+1)}{16\pi(k-1)}\Lambda_k .
\]
Hence \cite[Lemma 2.1 and Theorem 5.1]{LM} give strict local minimality
for $V<V_{\rm loc}$. At and above $V_{\rm loc}$ some $\Lambda_k\le0$,
so Proposition~\ref{strict} rules out local minimality.
Since all modes are positive at $N_c(Z)$, we obtain
\[
 N_c(Z)<V_{\mathrm{loc}}
 \quad\text{and}\quad
 V_{\mathrm{loc}}-Z
 =\min_{k\ge2}\left((k-1)^2+\frac{3Z}{2(k-1)}+\frac92k\right).
\]
To estimate the minimum, we factor the difference
\[
 \begin{aligned}
 &(k-1)^2+\frac{3Z}{2(k-1)}-3(3Z/4)^{2/3}\\
 &\qquad=\bigl(k-1-(3Z/4)^{1/3}\bigr)^2
 \left(1+\frac{2(3Z/4)^{1/3}}{k-1}\right)\ge0 .
 \end{aligned}
\]
For the upper bound we choose $k-1$ to be a nearest integer to
$(3Z/4)^{1/3}$. Thus, as $Z\to\infty$, we have
\[
 3(3Z/4)^{2/3}\le V_{\mathrm{loc}}-Z
 \le3(3Z/4)^{2/3}+\tfrac92(3Z/4)^{1/3}+O(1).
\]
\end{proof}

\Needspace{8\baselineskip}
We now estimate the cost of leaving the ball while it is still locally minimizing.

\begin{prop}[Energy barrier]\label{barrier}
Let $s=1$, $Z>0$ and let $V_{\mathrm{loc}}$ be the upper endpoint
in Corollary~\ref{localgap}. For $N_c(Z)<V<V_{\mathrm{loc}}$, consider all
volume-preserving paths $(\Omega_t)_{0\le t\le1}$ continuous in
symmetric difference from $B_{R_V}$ to a drop of lower energy.
Then
\[
 0<\inf_{(\Omega_t)}\sup_{0\le t\le1}
 \bigl[\mathcal E_{1,Z}(\Omega_t)-b_{1,Z}(V)\bigr]
 \le C_Z(V_{\mathrm{loc}}-V)^2 .
\]
If an even degree attains the minimum defining $V_{\mathrm{loc}}$,
the upper bound improves to $C_Z(V_{\mathrm{loc}}-V)^3$.
\end{prop}
\begin{proof}
For positivity we apply La Manna's quantitative estimate
\cite[Theorem 5.1]{LM} at $r=2^{-1/3}R_V$.
After scaling back, there exist $c,\delta>0$ depending on $V,Z$
such that, for $|\Omega|=V$,
\[
 |\Omega\diff B_{R_V}|\le\delta
 \quad\Longrightarrow\quad
 \mathcal E_{1,Z}(\Omega)-b_{1,Z}(V)\ge c|\Omega\diff B_{R_V}|^2 .
\]
Every admissible path must therefore cross
$|\Omega_t\diff B_{R_V}|=\delta$, where the excess energy is at least
$c\delta^2$.

For the upper bound we first construct a path valid throughout the
interval. By Lemma~\ref{merging}, sending the volume $V_1$ to infinity
still lowers the energy at $V>N_c(Z)$. Thus for sufficiently large $r$
we can take
\[
 \Omega_t=B_{R_{V-tV_1}}\cup B_{R_{tV_1}}(r e_1),\qquad 0\le t\le1.
\]
The endpoint has lower energy than the ball. By rearrangement we have
\[
 \begin{aligned}
 \mathcal E_{1,Z}(\Omega_t)-b_{1,Z}(V)
 &\le 4\pi\bigl(R_{V-tV_1}^2+R_{tV_1}^2-R_V^2\bigr)+ZA_1(B_{R_V})\\
 &\le 4\pi R_V^2+ZA_1(B_{R_V})
 =2\pi(2+Z)R_V^2 .
 \end{aligned}
\]
Since $V\le V_{\mathrm{loc}}$, this proves the upper bound away
from $V_{\mathrm{loc}}$.

Near $V_{\mathrm{loc}}$ we use the perturbations in the proof of
Proposition~\ref{strict}. For an even neutral degree we take $h=tY$
with the sign of $Y$ chosen to make the cubic term negative.
For an odd neutral degree, the averaging argument gives a harmonic $Y$
and a correction $w$ for which $h=tY+t^2w$ has negative fourth-order
coefficient.

We take $p=3$ if an even degree is neutral and $p=4$ otherwise.
Let $F_t$ denote the perturbed drop rescaled to volume $|B_1|$, with
$Y$ of degree $j$. In the normalized energy only the Coulomb term
depends on $V$. By Step~2 in the proof of Proposition~\ref{strict},
\[
 \frac{D(F_t,F_t)-D(B_1,B_1)}{8\pi|B_1|}
 =\left(1-\frac{3j}{2j+1}\right)t^2\|Y\|_2^2+O_Z(t^3).
\]
Thus the dependence on $V$ is exactly affine, and for small $t>0$,
\[
 \begin{aligned}
 \frac{\mathcal E_{1,Z}(R_V F_t)-b_{1,Z}(V)}{4\pi R_V^2}
 &=\frac{\mathcal E_{1,Z}(R_{V_{\rm loc}} F_t)-b_{1,Z}(V_{\rm loc})}
          {4\pi R_{V_{\rm loc}}^2}
 +(V-V_{\rm loc})\frac{D(F_t,F_t)-D(B_1,B_1)}{8\pi|B_1|}\\
 &\le -c_Zt^p+C_Z(V_{\rm loc}-V)t^2 .
 \end{aligned}
\]
Writing $t=(V_{\mathrm{loc}}-V)^{1/(p-2)}u$, we obtain
\[
 C_Z(V_{\mathrm{loc}}-V)t^2-c_Zt^p
 =(V_{\mathrm{loc}}-V)^{p/(p-2)}(C_Zu^2-c_Zu^p).
\]
The last factor has a finite maximum and is negative at some fixed
$u>0$. We stop the path there and rescale its parameter to $[0,1]$.
Since $p/(p-2)$ equals $3$ or $2$, we obtain both estimates.
\end{proof}

\subsection{The number and positions of the components in a weak field}\label{weak}
We first count the components. We then recover the limiting interaction of
Alama, Bronsard, Choksi and Topaloglu~\cite{ABCT2} by translating the components.

\Needspace{9\baselineskip}
We also use the following compactness lemma in Section~\ref{seclong} below.

\begin{lemma}[Compactness of the components]\label{weakcompact}
Let $(\Omega^{(n)})$ be a sequence of open sets of finite perimeter,
each with finitely many components of pairwise disjoint closures.
Suppose that
\[
 |\Omega^{(n)}|\to V>0
 \quad\text{and}\quad \mathcal E_0(\Omega^{(n)})\to E_0(V).
\]
Assume that for some $t_0>0$ each component $\Omega_i^{(n)}$ satisfies
\[
 |\Omega_i^{(n)}\cap B_t(x)|\ge |B_{t/4}|
 \qquad (x\in\Omega_i^{(n)},\ 0<t<t_0).
\]
The number of components and their diameters are uniformly bounded.
Along a subsequence there are exactly $k$ components with
$m_{k-1}\le V\le m_k$. Their mutual distances tend to infinity, and
after translating each barycenter to the origin, the components
converge in volume to $B_{R_{V/k}}$.
\end{lemma}
\begin{proof}
We suppress $n$ and fix $0<t<t_0$. For distinct $x,y\in\Omega_i$,
the projection of $\Omega_i$ onto the line through $x,y$ contains $[x,y]$.
Choosing projections $2t$ apart, we find at least $|x-y|/(2t)$ disjoint
balls of radius $t$ centered in $\Omega_i$. Thus
\[
 |\Omega_i|\ge |B_{t/4}|\max\left\{1,\frac{\operatorname{diam}(\Omega_i)}{2t}\right\}.
\]
This bounds the number and diameters of the components. Since their
closures are disjoint, the perimeters add. Sending them apart gives
$\sum_i\mathcal E_0(\Omega_i)\ge E_0(|\Omega|)$. Hence, for $i\ne j$,
\[
 \frac{|\Omega_i|\,|\Omega_j|}{\operatorname{diam}(\Omega_i\cup\Omega_j)}
 \le D(\Omega_i,\Omega_j)
 \le\mathcal E_0(\Omega)-E_0(|\Omega|)\longrightarrow0 .
\]
By \eqref{free}, $E_0$ is continuous. Hence the mutual distances
tend to infinity. We pass to a subsequence
with a fixed number of components and translate each barycenter to
the origin. By perimeter compactness we may assume that the translated
components converge in volume to sets $F_i$. By lower semicontinuity,
\[
 E_0(V)\le\sum_i\mathcal E_0(F_i)
 \le\liminf\sum_i\mathcal E_0(\Omega_i)\le E_0(V).
\]
We have $\sum_i|F_i|=V$ and each $|F_i|\ge |B_{t/4}|$.
By Lemma~\ref{freecomparison}, the $F_i$ are equal balls and
$m_{k-1}\le V\le m_k$. Uniform boundedness of the diameters
preserves the zero barycenters in the limit.
\end{proof}

\Needspace{7\baselineskip}
To break the tie at $V=m_k$, we compare the attraction of the two free partitions.

\begin{lemma}[Selection and limiting positions]\label{weakpositions}
Fix $0<s<1$ and $m_{k-1}<V\le m_k$. Every minimizer $\Omega_Z$
with components $\Omega_i$ satisfies
\begin{equation}\label{selection}
 0\le\sum_{i<j}D(\Omega_i,\Omega_j)\le\mathcal E_0(\Omega_Z)-E_0(V)
 \le Z\big[A_s(\Omega_Z)-A_s(B_{R_{V/k}})\big].
\end{equation}
For sufficiently small $Z>0$ there are exactly $k$ components, with
one barycenter tending to the origin as $Z\downarrow0$.
For $k\ge2$, from any sequence $Z\downarrow0$ we can select a
subsequence and label the components so that the limits
\[
 y_j=\lim_{Z\downarrow0}\left(\frac{ksZ}{V}\right)^{1/(1-s)}
 \frac{1}{|\Omega_j|}\int_{\Omega_j} x\,dx,\qquad 0\le j<k
\]
exist and are distinct. With $y_0=0$, they minimize
\begin{equation}\label{locations}
 \sum_{0\le i<j<k}\frac1{|y_i-y_j|}
 -\frac1s\sum_{i=1}^{k-1}\frac1{|y_i|^s}.
\end{equation}
Equivalently, the limiting shapes minimize
\[
 \frac{\displaystyle\sum_{0\le i<j<k}|y_i-y_j|^{-1}}
      {\displaystyle\left(\sum_{i=1}^{k-1}|y_i|^{-s}\right)^{1/s}} .
\]
\end{lemma}
\begin{proof}
\textit{Step 1. Selection.}
By \eqref{free}, $k$ is the least optimal number of free balls for $m_{k-1}<V\le m_k$.
Only at $V=m_k$ can $k+1$ balls have the same energy.
For a minimizer $\Omega_Z$ with components $\Omega_i$, we separate
the components in the free problem. In the field we keep one of the
$k$ equal balls at the origin and send the others to infinity. We obtain
\[
 E_0(V)\le\sum_i\mathcal E_0(\Omega_i)
 =\mathcal E_0(\Omega_Z)-\sum_{i<j}D(\Omega_i,\Omega_j)\quad\text{and}\quad
 \EE(\Omega_Z)\le E_0(V)-ZA_s(B_{R_{V/k}}).
\]
This proves \eqref{selection}, whose right side is $O(Z)$ by rearrangement.
The density estimate \eqref{densitycut} is uniform for $0<Z\le1$, since
\[
 \frac{C|B_r|+ZA_s(B_r)}{4\pi r^2}
 =\frac C3r+\frac{Z}{3-s}r^{1-s}\longrightarrow0
 \qquad(r\downarrow0).
\]
We may therefore apply Lemma~\ref{weakcompact}. Along a
subsequence the translated components converge to equal balls of
volume at most $V/k$.

Since $A_s(\Omega_Z)\ge A_s(B_{R_{V/k}})>0$, one component must remain
near the origin. The mutual distances diverge, so the other components
contribute $o(1)$ to the attraction. Passing to a further subsequence,
we denote by $F$ the limit of the bounded component without translation.
Since $|A_s(E)-A_s(F)|\le A_s(B_{R_{|E\diff F|}})$, rearrangement gives
\[
 A_s(B_{R_{V/k}})\le\lim_{Z\downarrow0} A_s(\Omega_Z)=A_s(F)
 \le A_s(B_{R_{|F|}})\le A_s(B_{R_{V/k}}).
\]
Equality forces $F=B_{R_{V/k}}$ and excludes $k+1$ components.
Since we started from an arbitrary sequence, there are eventually $k$
components and the innermost barycenter tends to zero.

\smallskip\noindent\textit{Step 2. Separation at the interaction scale.}
Let $k\ge2$ and denote the barycenters by $\bar x_i$, with
$\bar x_0\to0$. We measure distances in units of
$d=(V/(ksZ))^{1/(1-s)}$. Thus $Zd^{1-s}=V/(ks)$.

We translate one outer component $\Omega_i$ at a time. For fixed
$A>1$ we can place its barycenter at one of the $k$ points
$4jAd\,e_1$, $1\le j\le k$, at distance at least $2Ad$ from all
other barycenters. Indeed, each of the $k-1$ other barycenters
excludes at most one point. The diameters are bounded. For large
$A$ and then small $Z$, minimality gives
\[
 \frac{\sum_{j\ne i}D(\Omega_i,\Omega_j)-ZA_s(\Omega_i)}{|\Omega_i|}
 \le\frac{V}{Ad}-\frac{Z}{(5kAd)^s}
 =\frac Vd\left(\frac1A-\frac{1}{ks(5kA)^s}\right)\le-\frac cd .
\]
Here we used $s<1$. Since $|\bar x_i|\to\infty$, it follows that
\[
 \frac cd+\sum_{j\ne i}\frac{|\Omega_j|}{|\bar x_i-\bar x_j|+C}
 \le\frac{Z}{(|\bar x_i|-C)^s}\le\frac{C}{d^{1-s}|\bar x_i|^s}.
\]
The first term gives $|\bar x_i|\le Cd$, and the term $j=0$ gives
$|\bar x_i|\ge cd$. Substitution yields $|\bar x_i-\bar x_j|\ge cd$
for all $i\ne j$.

\smallskip\noindent\textit{Step 3. Limiting positions.}
Along a subsequence $\bar x_i/d\to y_i$ with $y_0=0$ and the $y_i$
distinct. Since $|\Omega_i|\to V/k$, the interaction satisfies
\[
 \frac{k^2d}{V^2}\left[\sum_{i<j}D(\Omega_i,\Omega_j)
                     -Z\sum_{i=1}^{k-1}A_s(\Omega_i)\right]
 \longrightarrow
 \sum_{i<j}\frac1{|y_i-y_j|}-\frac1s\sum_{i=1}^{k-1}\frac1{|y_i|^s}.
\]
Indeed, $x/d\to y_i$ uniformly for $x\in\Omega_i$. Keeping $\Omega_0$
fixed and moving the other barycenters to $dz_i$, for any distinct
$z_i\ne0$, gives the same limit with $z$ in place of $y$ and $z_0=0$.
All remaining energy terms are unchanged, so $y$ minimizes \eqref{locations}.
Finally, scaling the points by $1/t$ and using
\[
 \min_{t>0}\left(at-bt^s/s\right)
 =-\frac{1-s}{s}\left(\frac{a}{b^{1/s}}\right)^{-s/(1-s)}
 \qquad(a,b>0)
\]
gives the quotient in the statement.
\end{proof}

To complete Corollary~\ref{weakcount}, we solve \eqref{locations} for $k=2$.

\begin{proof}[Proof of Corollary~\ref{weakcount}]
By Lemmas~\ref{weakcompact} and~\ref{weakpositions}, we obtain
the stated count, the limiting balls and the separation of their centers.
For $k=2$, the only minimizing radius in \eqref{locations} is
$|y_1|=1$, since
\[
 \frac{d}{dr}\left(\frac1r-\frac1{sr^s}\right)
 =r^{-2}(r^{1-s}-1).
\]
Thus the rescaled distance tends to one along the full sequence.
\end{proof}

Since $m_{k-1}/k\to5/2$ and $m_k/k\to5/2$, we obtain $2/5$ components
per unit volume in the limit $Z\downarrow0$ followed by $V\to\infty$.
The corresponding limit at fixed $Z>0$ remains open.

\Needspace{6\baselineskip}
We first minimize the quotient in Lemma~\ref{weakpositions} for two outer points.

\begin{prop}[Three components in a weak field]\label{three}
Let $0<s<1$ and $m_2<V\le m_3$. As $Z\downarrow0$, the angle at the
nucleus between the two outer barycenters tends to $\pi$. After division by
$(V/(3sZ))^{1/(1-s)}$, their ordered distances from the nucleus converge
to two limits $0<|y_1|\le|y_2|$ satisfying
\[
 |y_i|^{1-s}=1+\left(\frac{|y_i|}{|y_1|+|y_2|}\right)^2,\qquad i=1,2.
\]
If $s\le3/5$, then $|y_1|=|y_2|=(5/4)^{1/(1-s)}$. If $s>3/5$, the
limiting distances are the unique solution with $0<|y_1|<|y_2|$.
\end{prop}
\begin{proof}
At fixed radii we minimize repulsion by taking opposite rays,
$|y_1-y_2|=|y_1|+|y_2|$. Differentiating
\eqref{locations} with respect to the two radii, we obtain
\[
 0=-|y_i|^{-2}-(|y_1|+|y_2|)^{-2}+|y_i|^{-s-1},\qquad i=1,2.
\]
To determine the ratio $t=|y_2|/|y_1|\ge1$, we differentiate the
logarithm of the shape quotient and find
\[
 \begin{aligned}
 t\frac{d}{dt}\log\frac{1+t^{-1}+(1+t)^{-1}}{(1+t^{-s})^{1/s}}
 &=\frac1{1+t^s}-\frac{2t^2+2t+1}{(1+t)(t^2+3t+1)}\\
 &=\frac{t^s[t^{1-s}(t^2+2t+2)-(2t^2+2t+1)]}
 {(1+t^s)(1+t)(t^2+3t+1)}.
 \end{aligned}
\]
To determine the sign, we consider
$\log[t^{1-s}(t^2+2t+2)/(2t^2+2t+1)]$. This logarithm vanishes at
$t=1$ and tends to $+\infty$ as $t\to\infty$. Moreover,
\[
 t\frac{d}{dt}\log\left(t^{1-s}\frac{t^2+2t+2}{2t^2+2t+1}\right)
 =1-s-\frac{2(t+t^{-1}+3)}{2(t+t^{-1})^2+6(t+t^{-1})+5}.
\]
The right side increases strictly from $3/5-s$ to $1-s$.
If $s\le3/5$, we therefore obtain the unique minimum at $t=1$, and
the stationary equations give $|y_1|=|y_2|=(5/4)^{1/(1-s)}$.
If $s>3/5$, the logarithm first decreases and then increases. Its
unique zero in $(1,\infty)$ gives the minimizing ratio. Conversely,
dividing the two stationary equations in the statement gives exactly
$t^{1-s}(t^2+2t+2)=2t^2+2t+1$. Each ratio fixes both radii.
Uniqueness of the ordered minimizing pair gives convergence along
the full sequence.
\end{proof}

\Needspace{7\baselineskip}
For three outer points we show that the centered equilateral triangle
loses global optimality while it is still a strict local minimum up to rotations.

\begin{prop}[Four components in a weak field]\label{four}
For $0<s<1$ and $m_3<V\le m_4$ consider the limiting problem \eqref{locations}
with $k=4$. There is an exponent
\[
 \frac14<s_4<1-\frac{9}{5(1+\sqrt3)}
\]
such that the three outer points form an equilateral triangle centered
at the nucleus for $0<s<s_4$. Its circumradius in the rescaled coordinates is
$(1+1/\sqrt3)^{1/(1-s)}$. At $s=s_4$ this triangle coexists with a minimizer whose three
distances from the nucleus are not all equal. For $s_4<s<1$ no
minimizer has all three distances equal.
\end{prop}
\begin{proof}
\textit{Step 1. Reduction to a power mean.}
We rescale the three outer points so that
$\sum_{i=1}^3q_i=3$, where $q_i=1/|y_i|$.
By minimizing over the scale, we see that the centered equilateral
triangle minimizes if and only if every normalized shape satisfies
\begin{equation}\label{fourineq}
 3+\sum_{1\le i<j\le3}\frac1{|y_i-y_j|}
 \ge (3+\sqrt3)\left(\frac{q_1^s+q_2^s+q_3^s}{3}\right)^{1/s}.
\end{equation}
Optimizing the scale of this triangle, we recover its circumradius from
\[
 \frac d{dt}\left[(3+\sqrt3)t-3t^s/s\right]=0
 \quad\Longleftrightarrow\quad 1/t=(1+1/\sqrt3)^{1/(1-s)}.
\]
For unequal radii the power mean on the right of \eqref{fourineq}
increases strictly with $s$. By continuity, the exponents for which
\eqref{fourineq} holds for all shapes form an interval closed relative
to $(0,1)$. We shall locate its upper endpoint.

We bound the repulsion at prescribed radii. For $a\in\R$ we have
\[
 \sum_{i<j}(q_iq_j)^a |y_i-y_j|^2
 =\left(\sum_i q_i^a\right)\sum_i q_i^{a-2}
          -\left|\sum_i q_i^a y_i\right|^2 ,
\]
where $\sum_i$ runs over $1\le i\le3$ and $\sum_{i<j}$ over $1\le i<j\le3$
throughout this proof. Applying Jensen's inequality to $x^{-1/2}$
with weights $(q_iq_j)^{a/3}$, we obtain
\begin{equation}\label{anglebound}
 \begin{aligned}
 \sum_{i<j}\frac1{|y_i-y_j|}
 &=\sum_{i<j}(q_iq_j)^{a/3}
 \left[(q_iq_j)^{2a/3}|y_i-y_j|^2\right]^{-1/2}\\
 &\ge\frac{\bigl(\sum_{i<j}(q_iq_j)^{a/3}\bigr)^{3/2}}
 {\bigl(\sum_{i<j}(q_iq_j)^a|y_i-y_j|^2\bigr)^{1/2}}\\
 &\ge\frac{\bigl(\sum_{i<j}(q_iq_j)^{a/3}\bigr)^{3/2}}
 {\bigl((\sum_i q_i^a)\sum_i q_i^{a-2}\bigr)^{1/2}} .
 \end{aligned}
\end{equation}
At equal radii both inequalities are equalities precisely when the
sides are equal and $\sum_i y_i=0$. This fixes the triangle up to rotation.

\smallskip\noindent\textit{Step 2. The lower bound.}
At $s=1/4$ we take $a=3/2$ and set $\xi_i=q_i^{1/4}$. Since $\sum_i\xi_i^4=3$ and
$\sum_i\xi_i^{-2}=(\sum_{i<j}\xi_i^2\xi_j^2)/(\xi_1\xi_2\xi_3)^2$,
we deduce from \eqref{anglebound} that
\[
 \sqrt3\sum_{i<j}\frac1{|y_i-y_j|}
 \ge \left(\sum_{i<j}\xi_i^2\xi_j^2\right)
 \sqrt{\frac{3(\xi_1\xi_2\xi_3)^2}{\sum_i\xi_i^6}} .
\]
To estimate the square root we use $\sqrt z\ge2z/(1+z)$ and obtain
\[
 \begin{aligned}
 &\left(\sum_{i<j}\xi_i^2\xi_j^2\right)
 \left(1-\sqrt{\frac{3(\xi_1\xi_2\xi_3)^2}{\sum_i \xi_i^6}}\right)\\
 &\quad\le\left(3-\sum_{i<j}\xi_i^2\xi_j^2\right)
 \frac{(\sum_{i<j}\xi_i^2\xi_j^2)\sum_i \xi_i^2}
      {\sum_i \xi_i^6+3(\xi_1\xi_2\xi_3)^2}
 \le\frac32\left(3-\sum_{i<j}\xi_i^2\xi_j^2\right).
 \end{aligned}
\]
Here we used the identity
\[
 \sum_i \xi_i^6-3(\xi_1\xi_2\xi_3)^2
 =\left(3-\sum_{i<j}\xi_i^2\xi_j^2\right)\sum_i \xi_i^2\ge0
\]
and Schur's inequality,
\[
 \begin{aligned}
 &3\left(\sum_i \xi_i^6+3(\xi_1\xi_2\xi_3)^2\right)
 -2\left(\sum_{i<j}\xi_i^2\xi_j^2\right)\sum_i \xi_i^2\\
 &\qquad=\sum_i \xi_i^6-3(\xi_1\xi_2\xi_3)^2
 +2\sum_{\rm cyc}\xi_i^2(\xi_i^2-\xi_j^2)(\xi_i^2-\xi_\ell^2)\ge0 .
 \end{aligned}
\]
Here $(i,j,\ell)$ runs over the cyclic permutations of $(1,2,3)$.
For the attraction we use the identity
\[
 1-\frac{14}{45}\left(3-\sum_{i<j}\xi_i^2\xi_j^2\right)
 -\left(\frac{\xi_1+\xi_2+\xi_3}{3}\right)^4
 =\frac{2}{405}\sum_{\rm cyc}(\xi_i-\xi_j)^2(\xi_i+\xi_j-5\xi_\ell)^2\ge0 .
\]
Combining these two estimates, we find
\[
 \begin{aligned}
 &3+\sum_{i<j}\frac{1}{|y_i-y_j|}
 -(3+\sqrt3)\left(\frac{\xi_1+\xi_2+\xi_3}{3}\right)^4\\
 &\qquad\ge
 \left(\frac{14(3+\sqrt3)}{45}-\frac5{2\sqrt3}\right)
 \frac12\sum_{i<j}(\xi_i^2-\xi_j^2)^2\ge0 .
 \end{aligned}
\]
Since the coefficient is positive, we have proved \eqref{fourineq}
at $s=1/4$, with equality only for equal radii and hence, by
\eqref{anglebound}, only for the centered equilateral triangle.

\smallskip\noindent\textit{Step 3. The upper bound.}
We compute the minimum repulsion through third order near equal radii. We write $q_i=1+\eta_i$ with
$\sum_i\eta_i=0$. For fixed $a$ and small $|\eta|$, the lengths
$q_i^{a-1}$ satisfy the strict triangle inequalities. We can therefore
choose the directions so that $\sum_i q_i^a y_i=0$. For distinct
$i,j,\ell$, we obtain by the cosine law
\[
 \begin{aligned}
 (q_iq_j)^{2a/3}|y_i-y_j|^2
 &=\frac{(q_i^a+q_j^a)(q_i^{a-2}+q_j^{a-2})-q_\ell^{2a-2}}
         {(q_iq_j)^{a/3}}\\
 &=3+(5a-6)(\eta_i+\eta_j)+O(|\eta|^2).
 \end{aligned}
\]
We take $a=6/5$ to cancel the linear terms. The three arguments
of $x^{-1/2}$ in \eqref{anglebound} are then $3+O(|\eta|^2)$.
Expanding about their weighted mean, we obtain a Jensen error of
order $|\eta|^4$. Since equality holds in the second inequality for
our choice of directions, the lower bound agrees with the minimum
through third order.

For $\alpha\in\R$ we use $\sum_i\eta_i=0$ to write
\[
 \sum_i q_i^\alpha=3+\frac{\alpha(\alpha-1)}2\sum_i \eta_i^2
 +\frac{\alpha(\alpha-1)(\alpha-2)}6\sum_i \eta_i^3+O(|\eta|^4).
\]
In particular, we obtain the two expansions
\begin{gather*}
 \begin{aligned}
  \sum_{i<j}(q_iq_j)^{2/5}
 &=\tfrac12\left[\left(\sum_i q_i^{2/5}\right)^2-\sum_i q_i^{4/5}\right]\\
 &=3-\tfrac8{25}\sum_i \eta_i^2+\tfrac{22}{125}\sum_i \eta_i^3+O(|\eta|^4),
 \end{aligned}\\*
 \displayand
 \left(\sum_i q_i^{6/5}\right)\sum_i q_i^{-4/5}
 =9+\tfrac{63}{25}\sum_i \eta_i^2-\tfrac{264}{125}\sum_i \eta_i^3+O(|\eta|^4).
\end{gather*}
Substituting into \eqref{anglebound} and expanding the power mean
in \eqref{fourineq}, we get
\begin{gather*}
 \min_{|y_i|=1/q_i}\sum_{i<j}\frac1{|y_i-y_j|}
 =\sqrt3\left(1-\frac3{10}\sum_i \eta_i^2+\frac{77}{375}\sum_i \eta_i^3\right)
   +O(|\eta|^4),\\*
 \displayand
 \left(\frac{q_1^s+q_2^s+q_3^s}{3}\right)^{1/s}
 =1+\frac{s-1}{6}\sum_i \eta_i^2+\frac{(s-1)(s-2)}{18}\sum_i \eta_i^3
   +O(|\eta|^4).
\end{gather*}
Subtracting the right side of \eqref{fourineq} from the left, we
find that the coefficient of $\sum_i\eta_i^2$ satisfies
\[
 \frac{(3+\sqrt3)(1-s)}6-\frac{3\sqrt3}{10}>0
 \quad\Longleftrightarrow\quad
 s<1-\frac9{5(1+\sqrt3)}.
\]
Together with the equality case in \eqref{anglebound}, this proves
strict local minimality up to rotations, uniformly on compact
subintervals of this range. At the upper endpoint we take
$\eta=(2t,-t,-t)$. The quadratic term vanishes, and at the optimal
angles we obtain the difference
\[
 6\left[\frac{77\sqrt3}{375}
 -\frac{(3+\sqrt3)(s-1)(s-2)}{18}\right]t^3+O(t^4)
 =\frac{293\sqrt3-405}{250}t^3+O(t^4)<0
\]
for small $t<0$. By continuity, the largest exponent $s_4$ for which
\eqref{fourineq} holds for every shape lies strictly below this endpoint.

\smallskip\noindent\textit{Step 4. Coexistence.}
We choose normalized shapes
violating \eqref{fourineq} along a sequence $s\downarrow s_4$.
Since $s_4$ lies strictly below the local threshold, the uniform
quadratic estimate keeps the $q_i$ away from $(1,1,1)$.
We can also exclude $q_i\to0$. Indeed, eventually $s\le2/5$, and
on the face $q_3=0$ concavity gives
\[
 (3+\sqrt3)\left(\frac{q_1^s+q_2^s}3\right)^{1/s}
 \le(3+\sqrt3)(2/3)^{1/s-1}\le(3+\sqrt3)(2/3)^{3/2}<3.
\]
The left side of \eqref{fourineq} is at least $3$ and diverges at
collisions. We may therefore pass to a convergent subsequence.
The limiting shape has unequal radii and gives equality at $s_4$.
By strictness at $s=1/4$ for unequal radii, we conclude that $s_4>1/4$.
For $s<s_4$, strict increase of the power mean excludes equality at
unequal radii. For $s>s_4$ the centered equilateral triangle fails to
minimize, and by \eqref{anglebound} no other shape with equal radii
can minimize either.
\end{proof}

\section{The difference between the two critical volumes}\label{seclong}
We determine the leading term of $S-M$ as $Z\downarrow0$ or $s\uparrow1$.
Throughout this section $0<s<1$ and $Z>0$. We use subscripts for
partial derivatives and suppress $s,Z$ in the cost of sending a ball
of volume $w$ to infinity,
\begin{equation}\label{eq:paircost}
 \mathsf{F}(V,w)=b_{s,Z}(V-w)+b_0(w)-b_{s,Z}(V),\qquad 0<w<V .
\end{equation}
At the first split we have
\[
 \mathsf{F}(S,V_1)=\mathsf{F}_w(S,V_1)=0
 \quad\text{and}\quad
 -\mathsf{F}_V(S,V_1)=b_{s,Z}'(S)-b_{s,Z}'(V_0)>0 .
\]
The main point is that we may keep the departing volume fixed at $V_1$
when computing the leading term. Its first variation vanishes at the split.

\subsection{Two components at coexistence}\label{pairsection}
We first locate the two components. We then compare the outer component
with a ball at the same distance.

\begin{lemma}[Limiting components]\label{limitingcomponents}
Let $\Omega$ be a nonspherical minimizer at $M$ along a sequence with
$Z\downarrow0$ at fixed $s$ or $s\uparrow1$ at fixed $Z$. Eventually
$\Omega$ has exactly two components $\Omega_0,\Omega_1$ of uniformly
bounded diameter. We order them so that
\[
 \bar x_i=\frac{1}{|\Omega_i|}\int_{\Omega_i}x\,dx\quad(i=0,1)
 \quad\text{and}\quad |\bar x_0|\le|\bar x_1|.
\]
Then $|\bar x_0|=O(1)$, $|\bar x_1|\to\infty$ and
\[
 (M,|\Omega_0|,|\Omega_1|)\longrightarrow
 \begin{cases}
 (m_1,m_1/2,m_1/2), & Z\downarrow0,\\
 (S(1,Z),V_0(1,Z),V_1(1,Z)), & s\uparrow1 .
 \end{cases}
\]
The conclusion in the first case remains valid if we assume only
$M\to m_1$, $Z$ bounded and $s\le s_*<1$.
\end{lemma}
\begin{proof}
Proposition~\ref{attained} gives a nonspherical minimizer at $M$.
We identify the limiting partition in each case.

\smallskip\noindent\textit{The free limit.}
For fixed $s$ we have $m_1<M<S\to m_1$ and $V_0,V_1\to m_1/2$ as
$Z\downarrow0$. More generally, suppose $M\to m_1$, $Z$ is bounded
and $s\le s_*<1$. By coexistence and rearrangement,
\[
 E_0(M)\le\mathcal E_0(\Omega)
 =b_0(M)-Z[A_s(B_{R_M})-A_s(\Omega)]\le b_0(M)\to E_0(m_1).
\]
In \eqref{densitycut} the last term is $O(w^{1-s_*/3})=o(w^{2/3})$
uniformly. Hence by Lemma~\ref{weakcompact} we have either a single
component approaching a ball up to translation, or two separating
components of limiting volume $m_1/2$ each.

In the first case we center at the barycenter and rescale to volume
$|B_1|$. The perimeter error in \eqref{signedlocal} on balls of radius
$t$ is $O(t^{3-s_*})$, uniformly under translation. As in
Lemma~\ref{tube}, we apply \cite[Theorem 5.5]{MT} with
$0<\alpha<(1-s_*)/2$ and obtain \eqref{radialenergy} with $\|h\|_{C^1}\to0$.
Centering gives
\[
 0=\int_{\sph}\theta(1+3h(\theta))^{4/3}\,d\gamma(\theta)
   =4\int_{\sph}\theta h(\theta)\,d\gamma(\theta)+O(\|h\|_2^2)
 \quad\Longrightarrow\quad \|h_1\|_2=O(\|h\|_2^2),
\]
since the coordinate functions span degree one. For $k\ge2$ and $M$
near $m_1<4$ we have $\Lambda_k(s,0,M)\ge k(k+1)-2-M\ge c(1+k(k+1))$.
The quadratic estimate in the proof of Lemma~\ref{tube} at $Z=0$
now contradicts nonsphericity,
\[
 0\ge\mathcal E_0(\Omega)-b_0(M)
 \ge(c-C\|h\|_{C^1})\|h\|_{H^1}^2-C\|h\|_2^4>0 .
\]

For two components, we show that $|\bar x_0|$ stays bounded even if
$s\downarrow0$. Otherwise, along a subsequence both components go to
infinity. Translating the whole drop leaves its free energy unchanged,
so $A_s(\Omega+z)$ has a maximum at $z=0$. Thus
\[
 0=\sum_{i=0}^1\int_{\Omega_i}\frac{x}{|x|^{s+2}}\,dx
 =\sum_{i=0}^1\frac{|\Omega_i|}{|\bar x_i|^{s+1}}
       \left(\frac{\bar x_i}{|\bar x_i|}+o(1)\right)
\]
by the diameter bound. The two directions must therefore be asymptotically
opposite. For $e=\bar x_0/|\bar x_0|$ this gives
$(x\cdot e)^2/|x|^2\to1$ uniformly on $\Omega$, contradicting
\[
 0\ge\left.\frac1s\frac{d^2}{dt^2}A_s(\Omega+te)\right|_{t=0}
 =\int_\Omega\left((s+2)\frac{(x\cdot e)^2}{|x|^2}-1\right)
     \frac{dx}{|x|^{s+2}}>0 .
\]

\smallskip\noindent\textit{The Coulomb limit.}
Fix $Z>0$ and let $s\uparrow1$. By continuity of $S$ we may suppose
$M\to M_*\in[m_1,S(1,Z)]$. Uniformly on sets of bounded volume,
\[
 \begin{aligned}
 |A_s(\Omega)-A_1(\Omega)|
 &\le\int_{B_1}\bigl(|x|^{-1}-|x|^{-s}\bigr)\,dx
    +|\Omega|\sup_{r\ge1}(r^{-s}-r^{-1})\\
 &=\frac{2\pi(1-s)}{3-s}+|\Omega|(1-s)s^{s/(1-s)}=O(1-s).
 \end{aligned}
\]
Since $\mathcal E_0(\Omega)\le b_0(M)$ and $M_*\le S(1,Z)$, we obtain
\[
 \begin{aligned}
 \mathcal E_{1,Z}\bigl((M_*/M)^{1/3}\Omega\bigr)
 &=\EE(\Omega)+o(1)=b_{s,Z}(M)+o(1)\\
 &\longrightarrow b_{1,Z}(M_*)=E_{1,Z}(M_*).
 \end{aligned}
\]
By Lemma~\ref{basic} and Theorem~\ref{classification} at $s=1$,
a subsequence of the dilated sets converges locally in volume to
$B_{R_{v_*}}$. Since the dilations tend to the identity, the same holds
before dilation, and
\[
 0<v_*\le M_*\quad\text{and}\quad
 b_{1,Z}(M_*)=b_{1,Z}(v_*)+E_0(M_*-v_*).
\]

If $v_*=M_*$, convergence holds globally in volume. We apply the
argument of Lemma~\ref{tube} at the limiting ball. Indeed, in
\eqref{densitycut} filling costs no attraction, and emptying away
from the origin costs $O(w)$. Hence for $0<\delta<R_{v_*}$,
\[
 B_{R_{v_*}-\delta}\subset\Omega\subset B_{R_{v_*}+\delta}
\]
eventually, since a violation gives a fixed positive volume discrepancy.
Near the limiting sphere the perimeter error is uniformly $O(t^3)$,
so $\|h\|_{C^1}\to0$ in \eqref{radialenergy}. Proposition~\ref{strict}
at $(1,Z,M_*)$ and $\Lambda_k=k(k+1)+O(1)$ uniformly give
\[
 0=\frac{\EE(\Omega)-b_{s,Z}(M)}{4\pi R_M^2}
 \ge(c-C\|h\|_{C^1})\|h\|_{H^1}^2>0 .
\]
Thus $v_*<M_*$. By Lemma~\ref{merging} and \eqref{marginalradius},
\[
 M_*=S(1,Z),\qquad v_*=V_0(1,Z)>Z\quad\text{and}\quad
 M_*-v_*=V_1(1,Z)<5/2<m_1 .
\]

By the same density bounds, for any fixed $R>R_{v_*}+\delta$ we have
$B_{R_{v_*}-\delta}\subset\Omega\cap B_R\subset B_{R_{v_*}+\delta}$
eventually. The component $\Omega_0$ containing zero thus converges
in volume to $B_{R_{v_*}}$ and stays bounded. Every other component
escapes, since one meeting $B_R$ would lie in the shrinking annulus
yet have volume bounded below by Lemma~\ref{density}.
For $F=\Omega\sm\Omega_0$ we have $A_s(F)\to0$. As the centered ball
minimizes at $|\Omega_0|\le M$, we obtain
\[
 \begin{aligned}
 E_0(|F|)\le\mathcal E_0(F)
 &\le b_{s,Z}(M)-b_{s,Z}(|\Omega_0|)+ZA_s(F)\\
 &\longrightarrow b_{1,Z}(M_*)-b_{1,Z}(v_*)=E_0(M_*-v_*).
 \end{aligned}
\]
By Lemma~\ref{weakcompact}, $F$ eventually consists of one component of
bounded diameter. Uniqueness of the limits removes the subsequence.
\end{proof}

\Needspace{8\baselineskip}
We translate the outer component to find its distance from the nucleus.
At this distance we compare the drop with two balls of prescribed volumes.

\begin{lemma}[Force balance and volume comparison]\label{componentforce}
Let $\Omega_0,\Omega_1$ be as in Lemma~\ref{limitingcomponents}.
Write $w=|\Omega_1|$ and $r=|\bar x_1|$. Then
\[
 sZr^{1-s}=(M-w)(1+O(r^{-1})).
\]
For $u$ near the limiting outer volume, we have
\begin{equation}\label{eq:pairtaylor}
 \begin{aligned}
 -Cr^{-2}
 &\le \mathsf F(M,u)+u\left(\frac{M-u}{r}-\frac Z{r^s}\right)\\
 &\le C\left[r^{-2}+\left|\mathsf F_w(M,u)-\frac Z{r^s}\right|^2\right]-c(w-u)^2 .
 \end{aligned}
\end{equation}
In particular, as $Z\downarrow0$ at fixed $s$ or $s\uparrow1$ at fixed $Z$,
\[
 S-M+|w-V_1|=O(L^{-1})\quad\text{and}\quad
 |\bar x_1-\bar x_0|=L+O((1-s)^{-1}).
\]
\end{lemma}
\begin{proof}
Translating $\Omega_1$ along $e=\bar x_1/r$ preserves volume. Since
$y-x=re+O(1)$ and $y=re+O(1)$ on $\Omega_0\times\Omega_1$, stationarity gives
\[
 \begin{aligned}
 \frac{w(M-w)}{r^2}(1+O(r^{-1}))
 &=\iint_{\Omega_0\times\Omega_1}
       \frac{(y-x)\cdot e}{|y-x|^3}\,dx\,dy\\
 &=sZ\int_{\Omega_1}\frac{y\cdot e}{|y|^{s+2}}\,dy
 =\frac{sZw}{r^{1+s}}(1+O(r^{-1})).
 \end{aligned}
\]
In particular $sZr^{-s-1}=O(r^{-2})$ even as $s\downarrow0$.
For $r/2\le d\le 2r$ and $u$ near the limiting outer volume, Newton's
theorem and the mean value theorem give
\[
 \begin{aligned}
 0&\le\EE(B_{R_{M-u}}\cup B_{R_u}(de))-b_{s,Z}(M)\\
 &=\mathsf F(M,u)+u\left(\frac{M-u}d-\frac Z{d^s}\right)+O(sZd^{-s-1}).
 \end{aligned}
\]
Taking $d=r$ proves the first inequality of \eqref{eq:pairtaylor}.

Conversely, since $w<m_1$ and $M-w<M$, the two component energies
are bounded below by the ball energies. Using the diameter bounds, we get
\begin{equation}\label{eq:pairlower}
 \begin{aligned}
 0=\EE(\Omega)-b_{s,Z}(M)
 &\ge\mathsf F(M,w)+D(\Omega_0,\Omega_1)-ZA_s(\Omega_1)\\
 &\ge\mathsf F(M,w)+w\left(\frac{M-w}r-\frac Z{r^s}\right)-Cr^{-2}.
 \end{aligned}
\end{equation}
Both limiting volumes exceed one. Since
$b_{s,Z}''(v)=2(v-1)/(3vR_v)+sZ/(3vR_v^s)$, we have
\[
 \mathsf F_{ww}(M,u)-2/r=b_{s,Z}''(M-u)+b_0''(u)-2/r\ge4c>0 .
\]
Taylor's inequality from $u$ to $w$ in \eqref{eq:pairlower} gives
\[
 \begin{aligned}
 &\mathsf F(M,u)+u\left(\frac{M-u}r-\frac Z{r^s}\right)+2c(w-u)^2\\
 &\qquad\le Cr^{-2}+
 (u-w)\left(\mathsf F_w(M,u)+\frac{M-2u}r-\frac Z{r^s}\right).
 \end{aligned}
\]
Completing the square proves \eqref{eq:pairtaylor}.

In the two limits of Theorem~\ref{classification}, $s$ stays away from zero,
so $Zr^{-s}=O(r^{-1})$. At $u=V_1$, \eqref{matching} gives
\[
 \mathsf F(M,V_1)=\int_M^S[b_{s,Z}'(v)-b_{s,Z}'(v-V_1)]\,dv\ge c(S-M)
 \quad\text{and}\quad
 \mathsf F_w(M,V_1)=O(S-M).
\]
As $S-M\to0$, \eqref{eq:pairtaylor} implies
\[
 c(S-M)\le C/r+C(S-M)^2
 \quad\Longrightarrow\quad S-M=O(r^{-1}).
\]
Using both sides of \eqref{eq:pairtaylor}, we now obtain
\[
 c(w-V_1)^2\le C\bigl[r^{-2}+(S-M)^2+Z^2r^{-2s}\bigr]\le C'r^{-2}.
\]
Comparing the force identity with $sZL^{1-s}=V_0$, we deduce
\begin{equation}\label{eq:pairforce}
 |w-V_1|=O(r^{-1})\quad\text{and}\quad
 (1-s)\log(r/L)=\log((M-w)/V_0)+O(r^{-1})=O(r^{-1}).
\end{equation}
As $s\uparrow1$, $r^{1-s}\to V_0(1,Z)/Z>1$,
so $r\ge e^{c/(1-s)}$. In both cases $(1-s)r\to\infty$, whence
$r\sim L$ and $|\bar x_1-\bar x_0|=r+O(1)=L+O((1-s)^{-1})$.
\end{proof}

\Needspace{6\baselineskip}
It remains to balance the cost of splitting against the gain from
bringing the outer ball back from infinity.

\begin{proof}[Proof of the asymptotic assertions in Theorem~\ref{classification}]
The function $d\mapsto V_0/d-Z/d^s$ takes its minimum at $L$.
By Lemma~\ref{componentforce}, replacing $M-V_1$ by $V_0$ in the
interaction at $r$ or $L$ costs $O(L^{-2})$. Testing at $L$ and
using \eqref{eq:pairtaylor} at $r$, we obtain
\[
 \begin{aligned}
 -CL^{-2}
 &\le\mathsf F(M,V_1)+V_1\left(\frac{V_0}L-\frac Z{L^s}\right)\\
 &\le\mathsf F(M,V_1)+V_1\left(\frac{V_0}r-\frac Z{r^s}\right)\le CL^{-2}.
 \end{aligned}
\]
Since $\mathsf F(S,V_1)=0$ and $sZL^{1-s}=V_0$, this gives
\[
 [b_{s,Z}'(S)-b_{s,Z}'(V_0)](S-M)
 =\frac{(1-s)V_0V_1}{sL}+O(L^{-2}).
\]
The coefficient on the left is bounded below by a positive constant.
This proves \eqref{bindinggap}. As $(1-s)L\to\infty$, the remainder
is of lower order. In particular, for fixed $Z$,
\[
 \begin{aligned}
 (1-s)\log(S-M)
 &=-\log\frac{V_0}{sZ}+(1-s)\log(1-s)+O(1-s)\\
 &\longrightarrow\log\frac{Z}{V_0(1,Z)}<0 .
 \end{aligned}
\]
This proves \eqref{loggap}. Since $S$ is analytic and $S-M=o((1-s)^N)$ for every $N>0$,
the Taylor polynomials of $S$ at $s=1$ approximate $M$ to every finite order.
If $M$ were analytic at $s=1$, the identity $M=S$ for $s\ge1$ would
extend to the left of $1$, contradicting $M<S$.
\end{proof}

\Needspace{8\baselineskip}
To measure the error made by restricting the two components to balls,
we keep the first moments in the interaction. We write
$L_v=(v/(sZ))^{1/(1-s)}$, so $L_{V_0}=L$, and set
\begin{equation}\label{eq:reducedcost}
 \begin{aligned}
 \mathsf{G}(V,w)&=\mathsf{F}(V,w)+w\min_{d>0}\left(\frac{V-w}{d}-\frac{Z}{d^s}\right)\\
 &=\mathsf{F}(V,w)-\frac{1-s}{s}w(V-w)
          \left(\frac{sZ}{V-w}\right)^{1/(1-s)},\qquad 0<w<V .
 \end{aligned}
\end{equation}

\Needspace{8\baselineskip}
\begin{lemma}[Interaction at finite distance]\label{pairinteraction}
As $Z\downarrow0$ at fixed $s$ or $s\uparrow1$ at fixed $Z$, let $e\in\sph$ and
$|V-S|+|u-V_1|=O(L^{-1/2})$. Then
\[
 \EE(B_{R_{V-u}}\cup B_{R_u}(L_{V-u}e))-b_{s,Z}(V)
 =\mathsf G(V,u)+O(L^{-3}).
\]
For $w=|\Omega_1|$ as in Lemma~\ref{componentforce},
\[
 \mathsf G(M,w)-CL^{-3}\le0\le\mathsf G(M,u)+CL^{-3}.
\]
\end{lemma}
\begin{proof}
We have $\log(L_{V-u}/L)=\log((V-u)/V_0)/(1-s)=o(1)$, since
$L^{-1/2}=o(1-s)$. With $d=L_{V-u}$, Newton's theorem gives
\[
 D(B_{R_{V-u}},B_{R_u}(de))=\frac{(V-u)u}{d}.
\]
By symmetry the linear term in the attraction vanishes. Thus
\[
 Z\int_{B_{R_u}}\frac{dy}{|de+y|^s}
 =\frac{Zu}{d^s}+O(sZd^{-s-2})=\frac{Zu}{d^s}+O(L^{-3})
\]
since $sZd^{1-s}=V-u$. This proves the first assertion and, by
minimality of the ball at $M$, the right-hand inequality.

For the lower bound take $v=M-w$. We first show
\begin{equation}\label{eq:innerdisplacement}
 \EE(\Omega_0)-b_{s,Z}(v)\ge cZ|\bar x_0|^2 .
\end{equation}
Choose a fixed $R$ with $\Omega_0\cup B_{R_v}\subset B_R$.
Since $v/M$ stays below one by a fixed amount, \eqref{dilatecompare}
and isoperimetry give
\[
 \begin{aligned}
 \EE(\Omega_0)-b_{s,Z}(v)
 &\ge cZ[A_s(B_{R_v})-A_s(\Omega_0)]\\
 &\ge \frac{cZs}{2R^{s+2}}\left(\int_{\Omega_0}|x|^2\,dx-
                                \int_{B_{R_v}}|x|^2\,dx\right)
 \ge\frac{cZsv}{2R^{s+2}}|\bar x_0|^2 .
 \end{aligned}
\]
Indeed, $t^{-s}+st^2/(2R^{s+2})$ is decreasing on $(0,R)$ and
$\int_{\Omega_0}|x-\bar x_0|^2\,dx\ge\int_{B_{R_v}}|x|^2\,dx$.

We expand only the inner potential. Uniformly for $y\in\Omega_1$,
$|y|\sim L$ and
\[
 \begin{aligned}
 \Phi_{\Omega_0}(y)-\frac Z{|y|^s}
 &=\frac{v}{|y|}-\frac Z{|y|^s}
    +\frac{v\,\bar x_0\cdot y}{|y|^3}+O(L^{-3})\\
 &\ge \min_{d>0}\left(\frac vd-\frac Z{d^s}\right)
       -C|\bar x_0|L^{-2}-CL^{-3}.
 \end{aligned}
\]
Integrating over $\Omega_1$, using $\mathcal E_0(\Omega_1)\ge b_0(w)$
and completing the square in \eqref{eq:innerdisplacement}, we find
\[
 \begin{aligned}
 0&\ge\mathsf G(M,w)+cZ|\bar x_0|^2-C|\bar x_0|L^{-2}-CL^{-3}\\
 &\ge\mathsf G(M,w)-C/(ZL^4)-CL^{-3}\ge\mathsf G(M,w)-C'L^{-3},
 \end{aligned}
\]
since $(ZL^4)^{-1}=sL^{-3-s}/V_0$.
\end{proof}

\Needspace{11\baselineskip}
We now restrict the two components to balls and allow both centers to vary. We set
\[
 \begin{aligned}
 T(s,Z)=\inf\{V>0:\ &\text{for some }0<w\le V/2\text{ and }x,y\in\R^3,\\
 & |x-y|\ge R_{V-w}+R_w\quad\text{and}\quad
 \EE(B_{R_{V-w}}(x)\cup B_{R_w}(y))\le b_{s,Z}(V)\}.
 \end{aligned}
\]
We show that this restriction raises the threshold by only $O(L^{-3})$ in either limit.

\begin{prop}[Approximation by two balls]\label{prop:pairapprox}
For $0<s<1$ and $Z>0$ we have $M<T<S$. As $Z\downarrow0$ with
$s$ fixed or $s\uparrow1$ with $Z$ fixed, the system
\[
 \mathsf{G}(\widehat M,\widehat w)=0\quad\text{and}\quad \mathsf{G}_w(\widehat M,\widehat w)=0
\]
has a unique solution in a fixed neighborhood of the limit of
$(S,V_1)$. In either limit,
\[
 M=\widehat M+O(L^{-3})\quad\text{and}\quad 0<T-M=O(L^{-3}).
\]
\end{prop}
\begin{proof}
We first prove $M<T<S$. Uniqueness below $M$ gives $M\le T$.
At $S$ we lower the energy by bringing the departing ball back from
infinity, so $T<S$ by continuity. To prove strictness at $M$, we
show that $T$ is attained. Along a minimizing sequence $V\to T$ we
can exclude a vanishing smaller volume $w$, since by rearrangement
the excess is at least
\[
 \begin{aligned}
 b_{s,Z}(V-w)+b_{s,Z}(w)-b_{s,Z}(V)
 &\ge b_0(w)-O(w)-O(w^{1-s/3})\\
 &>0\qquad(w\downarrow0).
 \end{aligned}
\]
If a center escaped, we could pass to limiting volumes $w,T-w$ with
$0<w\le T/2$. The attraction of the escaping ball tends to zero.
Bounding the remaining attraction by that of the larger centered
ball and discarding the mutual repulsion, we would obtain
\[
 b_{s,Z}(T)\ge b_{s,Z}(T-w)+b_0(w)>b_{s,Z}(T)
 \qquad(T<S).
\]
By compactness and continuity we obtain a pair of balls at $T$. If $T=M$, we can exclude
disjoint closures by Lemma~\ref{ell}. Tangency contradicts
Proposition~\ref{boundarygeometry}, since the contact point lies
in the support of the perimeter measure and has liquid density one.
This proves $M<T$.

We next minimize $\mathsf G$ in $w$ near the limiting split. By \eqref{eq:reducedcost},
\[
 \partial_V(\mathsf G-\mathsf F)=\frac{w}{L_{V-w}}
 \quad\text{and}\quad
 \partial_w(\mathsf G-\mathsf F)=-\frac{w+(1-s)(V-w)/s}{L_{V-w}}.
\]
Here $sZ/(V-w)$ stays uniformly below one in a fixed neighborhood
since $V_0(1,Z)>Z$. As $Z\downarrow0$ it tends to zero. Thus
\[
 |\nabla^2(\mathsf G-\mathsf F)|\le\frac C{(1-s)L_{V-w}}=o(1)
 \quad\Longrightarrow\quad
 \mathsf G_{ww}\ge c>0\quad\text{and}\quad\mathsf G_V\le-c<0 .
\]
Since $\mathsf G_w(S,V_1)=O(L^{-1})$, strict monotonicity gives a unique
nearby zero $w(V)$ of $\mathsf G_w(V,\cdot)$ for $V$ near $S$, with
\[
 |w(V)-V_1|\le c^{-1}|\mathsf G_w(V,V_1)|\le C(L^{-1}+|V-S|).
\]
Indeed, $\mathsf G_w$ has opposite signs at a fixed small distance
on either side of $V_1$. By the implicit function theorem,
\[
 \frac{d}{dV}\mathsf G(V,w(V))=\mathsf G_V(V,w(V))\le-c.
\]
At $M$, Lemmas~\ref{componentforce} and~\ref{pairinteraction} yield
\[
 -CL^{-3}\le\mathsf G(M,w(M))\le\mathsf G(M,|\Omega_1|)\le CL^{-3}.
\]
Thus the minimum vanishes at a unique $\widehat M=M+O(L^{-3})$,
with $\widehat w=w(\widehat M)$. Finally, keeping $w(M)$ fixed and
increasing the total volume by $AL^{-3}$, we obtain by
Lemma~\ref{pairinteraction} a two-ball excess of at most
\[
 \mathsf G(M,w(M))-cAL^{-3}+O(L^{-3})<0
\]
for $A$ sufficiently large. The error is uniform since
$|M+AL^{-3}-S|+|w(M)-V_1|\le L^{-1/2}$ eventually for each fixed $A$.
Relabeling the balls if necessary, we conclude $M<T\le M+AL^{-3}$.
\end{proof}

\Needspace{10\baselineskip}

\subsection{Weak attraction and the limit of a constant field}\label{smallcharge}

By \eqref{bindinggap}, $S-M$ has order $Z^{1/(1-s)}$ as $Z\downarrow0$.
We compute the quadratic term of $M$ when $s=1/2$.

\begin{prop}[Expansion at zero charge]\label{smallfield}
For fixed $0<s<1$, as $Z\downarrow0$,
\begin{equation}\label{zerofield}
 S(s,Z)-M(s,Z)\sim
 \frac{(1-s)m_1^2R_{m_1}}{12s(2^{1/3}-1)}\left(\frac{2sZ}{m_1}\right)^{1/(1-s)} .
\end{equation}
For $s=1/2$ we have
\[
 M(1/2,Z)=m_1+S_Z(1/2,0)Z
 +\left[\frac{S_{ZZ}(1/2,0)}2-\frac{R_{m_1}}{12(2^{1/3}-1)}\right]Z^2+O(Z^3).
\]
\end{prop}
\begin{proof}
Since $V_0,V_1\to m_1/2$, we obtain from \eqref{bform}
\[
 \begin{aligned}
 -\mathsf{F}_V(S,V_1)&\longrightarrow b_0'(m_1)-b_0'(m_1/2)\\
 &=\frac{m_1(1-2^{-2/3})-2(2^{1/3}-1)}{R_{m_1}}
 =\frac{3(2^{1/3}-1)}{R_{m_1}}>0 .
 \end{aligned}
\]
Here we used $m_1(1-2^{-2/3})=5(2^{1/3}-1)$. Substitution in
\eqref{bindinggap} gives \eqref{zerofield}.

For $s=1/2$ we regard $Z$ as a variable in \eqref{eq:paircost}.
At $(V,w,Z)=(m_1,m_1/2,0)$ the Jacobian of $(\mathsf{F},\mathsf{F}_w)$
in $(V,w)$ is triangular with $\mathsf{F}_V<0$ and
$\mathsf{F}_{ww}=2b_0''(m_1/2)>0$. Thus $S,V_1$ extend analytically
through $Z=0$.

To compute the correction, we expand in $w$ about the equal split.
Since $\mathsf F_w(S,S/2)=ZR_{S/2}^{-1/2}$, stationarity gives
\[
 0=\mathsf F_w(S,V_1)
 =ZR_{m_1/2}^{-1/2}+2b_0''(m_1/2)(V_1-S/2)+O(Z^2).
\]
Substituting into the quadratic expansion, we obtain
\[
 \begin{aligned}
 0=\mathsf F(S,V_1)
 &=\mathsf F(S,S/2)-b_0''(m_1/2)(V_1-S/2)^2+O(Z^3)\\
 &=2b_0(S/2)-b_0(S)+Z[A_{1/2}(B_{R_S})-A_{1/2}(B_{R_{S/2}})]\\
 &\quad-\frac{Z^2}{4R_{m_1/2}b_0''(m_1/2)}+O(Z^3).
 \end{aligned}
\]
Comparing the coefficients of $Z$ and $Z^2$, with derivatives of $S$
evaluated at $(1/2,0)$, we find
\begin{gather*}
 S_Z=\frac{A_{1/2}(B_{R_{m_1}})-A_{1/2}(B_{R_{m_1/2}})}
              {b_0'(m_1)-b_0'(m_1/2)},\\*
 \displayand
 \begin{aligned}
 \bigl[b_0'(m_1)-b_0'(m_1/2)\bigr]S_{ZZ}
 &=\left[\tfrac12 b_0''(m_1/2)-b_0''(m_1)\right]S_Z^2\\
 &\quad+(2R_{m_1}^{-1/2}-R_{m_1/2}^{-1/2})S_Z
          -\frac{1}{2R_{m_1/2}b_0''(m_1/2)} .
 \end{aligned}
\end{gather*}
Finally, using $L^{-1}=Z^2/(4V_0^2)$ in \eqref{bindinggap}, we obtain
\[
 S-M=\frac{V_1 Z^2}{4V_0[b_{1/2,Z}'(S)-b_{1/2,Z}'(V_0)]}+O(Z^4)
     =\frac{R_{m_1}Z^2}{12(2^{1/3}-1)}+O(Z^3).
\]
Subtracting from the Taylor expansion of $S$, we obtain the asserted
formula for $M$. By \eqref{bform} the two coefficients are
\[
 S_Z(1/2,0)\approx 2.3028393944
 \quad\text{and}\quad
 \frac{S_{ZZ}(1/2,0)}2-\frac{R_{m_1}}{12(2^{1/3}-1)}
 \approx-1.1039599373 .
\]
\end{proof}

\Needspace{7\baselineskip}
At fixed $Z$, we show how the separation of the two components produces a logarithmic term as $s\downarrow0$.

\begin{prop}[The limit as $s\downarrow0$]\label{constantslow}
For fixed $Z>0$, as $s\downarrow0$ we have
\begin{equation}\label{zeroexponent}
 M(s,Z)=m_1+\frac{Zm_1R_{m_1}}{6(2^{1/3}-1)}\,s
 \left[\log\frac{m_1}{2sZ}+\frac43-\log R_{m_1}-\frac{\log 2}{3}\right]+O_Z(s^2\log^2 s).
\end{equation}
\end{prop}
\begin{proof}
For fixed $V>m_1$ we test two equal balls at $0$ and $e/s$, with $|e|=1$.
Their free energy tends to $2b_0(V/2)<b_0(V)$, while their attraction
integral and that of $B_{R_V}$ both tend to $V$, since $s^s\to1$.
Thus $m_1<M<V$ for small $s$, proving $M\to m_1$.

We next show that the equal split gives the correct energy through
order $s$. By Lemma~\ref{limitingcomponents}, a nonspherical
minimizer at $M$ has two components. The outer component has volume
$w\to m_1/2$ and barycenter at distance $r\to\infty$ from the origin.
The force identity in Lemma~\ref{componentforce} now yields
\[
 r^{1-s}=\frac{M-w}{sZ}\bigl(1+O(r^{-1})\bigr)
 \quad\Longrightarrow\quad r\sim\frac{m_1}{2sZ},
\]
since $s|\log s|\to0$. At $u=M/2$,
\[
 \mathsf F_w(M,M/2)-\frac Z{r^s}
 =Z\left(R_{M/2}^{-s}-r^{-s}\right)=O_Z(s|\log s|).
\]
By \eqref{eq:pairtaylor} and the definition of $\mathsf G$,
\[
 \mathsf G(M,M/2)\le
 \mathsf F(M,M/2)+\frac M2\left(\frac{M}{2r}-\frac Z{r^s}\right)
 \le C_Zs^2\log^2s .
\]
Conversely, we test two equal balls at the optimal distance
$d=L_{M/2}\sim r$ as in the proof of Lemma~\ref{componentforce},
\[
 0\le\mathsf G(M,M/2)+O_Z(s d^{-1-s})=\mathsf G(M,M/2)+O_Z(s^2).
\]
We now expand \eqref{eq:reducedcost} at $w=V/2$,
\[
 \begin{aligned}
 \mathsf G(V,V/2)
 &=2b_0(V/2)-b_0(V)\\
 &\quad+\frac{ZV}2\left[
 \frac{3R_V^{-s}}{3-s}(2-2^{s/3})
 -(1-s)\left(\frac{2sZ}V\right)^{s/(1-s)}\right].
 \end{aligned}
\]
Uniformly for $V$ near $m_1$,
\begin{gather*}
 \frac{3R_V^{-s}}{3-s}(2-2^{s/3})
 =1+s\left(\frac13-\log R_V-\frac{\log 2}3\right)+O(s^2),\\*
 \displayand
 (1-s)\left(\frac{2sZ}{V}\right)^{s/(1-s)}
 =1+s\left(\log\frac{2sZ}{V}-1\right)+O_Z(s^2|\log s|^2).
\end{gather*}
Subtracting at $V=M$, we obtain
\[
 b_0(M)-2b_0(M/2)
 =\frac{ZMs}2\left[\log\frac{M}{2sZ}+\frac43-\log R_M-\frac{\log2}3\right]+O_Z(s^2\log^2s).
\]
The left side vanishes at $m_1$ with derivative
$b_0'(m_1)-b_0'(m_1/2)=3(2^{1/3}-1)/R_{m_1}>0$.
Thus $M-m_1=O_Z(s|\log s|)$. Taylor expansion on the left and
replacement of $M$ by $m_1$ on the right both cost
$O_Z(s^2\log^2s)$. This proves \eqref{zeroexponent}.
\end{proof}

\section{Mass splitting and the sharp-interface limit}\label{diffuselimit}

We first study mass splitting and the sign of the multiplier.
To pass to the sharp-interface limit at fixed mass, we bound the escaping
mass from below (Lemma~\ref{escapediff} below). Aguirre Salazar, Alama
and Bronsard~\cite[Theorem 1.5(b)]{AAB} proved convergence at nearby masses.

We fix $Z>0$ and $0<s\le1$. All $L^p$ norms in this section are on $\R^3$
unless otherwise indicated. For $\varepsilon>0$ and nonnegative
$u\in H^1(\R^3)$ of mass $V=\int_{\R^3}u(x)^2\,dx$, we set
\begin{gather}
 \mathcal F_\varepsilon(u)
 =\frac{\varepsilon}{2}\|\nabla u\|_2^2
  +\frac{1}{2\varepsilon}\|u-u^{5/3}\|_2^2
  +\tfrac12 D(u^2,u^2)-Z\int_{\R^3}\frac{u(x)^2}{|x|^s}\,dx,\notag\\*
 \displayand
 I_\varepsilon(V)=\inf\{\mathcal F_\varepsilon(u):u\in H^1(\R^3),\ u\ge0,\ \|u\|_2^2=V\}.\label{diffusenergy}
\end{gather}
We suppress $s,Z$ in the notation for the diffuse and limiting energies.
The surface tension is $\int_0^1 t(1-t^{2/3})\,dt=1/8$ in this
normalization~\cite[(1.2)--(1.4)]{AAB}.
Since perimeter, repulsion and attraction scale with powers $2,5,3-s$,
respectively, we have
\[
 \mathcal F_0(\Omega)
 =\tfrac18|\partial\Omega|+\tfrac12D(\Omega,\Omega)-ZA_s(\Omega)
   =\tfrac1{32}\mathcal E_{s,2^{s+2}Z}(2\Omega)\quad\text{and}\quad
 I_0(V)=\inf_{|\Omega|=V}\mathcal F_0(\Omega)
        =\tfrac1{32}E_{s,2^{s+2}Z}(8V).
\]

\Needspace{7\baselineskip}
For $s=1$, we show that the same rescaling gives the limiting binding threshold.

\begin{theorem}[Convergence of the binding threshold]\label{diffusethm}
Fix $Z>0$ and $s=1$. For all sufficiently small $\varepsilon>0$ there is a threshold $V_\varepsilon=V_\varepsilon(Z)$ such that
\[
 \{V>0:I_\varepsilon(V)\text{ is attained}\}=(0,V_\varepsilon]
 \quad\text{and}\quad \lim_{\varepsilon\downarrow0}V_\varepsilon=\frac{N_c(8Z)}8.
\]
If $V_n\to V>0$, $\varepsilon_n\downarrow0$ and $u_n$ attains
$I_{\varepsilon_n}(V_n)$, then
$u_n\to\ind_{B_{R_V}}$ in $L^2(\R^3)$.
\end{theorem}

Thus for $0<V<N_c(8Z)/8$ we may take $V_n=V$ for all large $n$.
This proves the threshold conjecture in~\cite[p.~3498]{AAB} and answers
the interval question in~\cite[p.~021502-2]{AABsplit} for one nucleus
and small $\varepsilon$.

\Needspace{6\baselineskip}
We first rule out neutrality after splitting by translating the bound
profile away from a distant fragment.

\begin{lemma}[Mass retained by the nuclei]\label{strictretention}
In \eqref{diffusenergy} we replace $Z/|x|^s$ by
$\sum_{\ell=1}^m Z_{\ell}/|x-a_{\ell}|$ for $m$ nuclei at $a_{\ell}\in\R^3$,
where $Z_{\ell}>0$ and $Z=\sum_{\ell=1}^m Z_{\ell}$.
For each fixed $\varepsilon>0$, if a minimizing sequence splits into
a bound profile and one or more profiles at infinity, the mass of
the bound profile is strictly greater than $Z$. The assertion holds
also for arbitrary positive coefficients of $|\nabla u|^2$, $u^{10/3}$
and $-u^{8/3}$ in the molecular Thomas--Fermi--Dirac--von Weizs\"acker energy.
\end{lemma}
\begin{proof}
At fixed mass we drop the term $\|u\|_2^2/(2\varepsilon)$ in
\eqref{diffusenergy}. For any gradient coefficient $\kappa>0$ we set
$u(x)=\kappa^{-3/2}v(x/\kappa)$. Then
\begin{gather*}
 \|u\|_p^p=\kappa^{3-3p/2}\|v\|_p^p,\qquad
 \kappa^2\|\nabla u\|_2^2=\|\nabla v\|_2^2,\qquad
 \kappa D(u^2,u^2)=D(v^2,v^2),\\*
 \displayand
 \kappa\int_{\R^3}\frac{u(x)^2}{|x-a_\ell|}\,dx
 =\int_{\R^3}\frac{v(y)^2}{|y-a_\ell/\kappa|}\,dy .
\end{gather*}
Multiplying the energy by $\kappa$ gives the normalization of
\cite{AABsplit} with unchanged masses and nuclear charges.
The rescaled potential belongs to $L^{3/2}(\R^3)+L^\infty(\R^3)$
and tends to zero at infinity.

By~\cite[Theorem I.1]{AABsplit}, the profiles $u_0,\ldots,u_k$ in the
original variables minimize at their respective masses, with attraction
only for $u_0$. Their masses sum to $V$ and their energies sum to the
infimum. They share a multiplier for the energy with the mass term
removed. If $u_0=0$, moving a free profile $u_i$ to the nuclei lowers
the energy by
\[
 \sum_{\ell=1}^m Z_\ell\int_{\R^3}\frac{u_i(x)^2}{|x-a_\ell|}\,dx>0 .
\]

Suppose now that $0<\|u_0\|_2^2\le Z$ and choose $i\ge1$.
At this mass, \cite[Proposition II.2(ii)]{AABsplit} gives strict
negativity of the multiplier of $u_0$, hence also of $u_i$.
By~\cite[(2.2)]{AABsplit}, after undoing the rescaling,
\[
 |u_j(x)|+|\nabla u_j(x)|\le C e^{-c|x|}
 \qquad (j=0,i)\quad\text{for a.e. }x\in\R^3 .
\]
We cut off $u_0,u_i$ between radii $R/8$ and $R/4$ and normalize
the cutoffs so that $\|\widetilde u_j\|_2=\|u_j\|_2$ for $j=0,i$.
The $H^1$ errors are $O(e^{-cR})$ after decreasing $c$. The same bound
holds for the energy errors by Sobolev embedding, Hardy's inequality and
the Hardy--Littlewood--Sobolev inequality.
We translate $\widetilde u_0,\widetilde u_i$ by $-R^{-3}e$ and $R e$,
respectively, leaving the other profiles at infinity. The supports are
disjoint. Averaging over $e\in\sph$ and using Newton's theorem, we obtain
\begin{gather*}
 \begin{aligned}
 &\int_{\sph}\iint_{\R^3\times\R^3}\frac{\widetilde u_0(x)^2\widetilde u_i(y)^2}
 {|x-y-(R+R^{-3})e|}\,dx\,dy\,d\gamma(e)\\
 &\qquad=\iint_{\R^3\times\R^3}
 \frac{\widetilde u_0(x)^2\widetilde u_i(y)^2}{\max\{|x-y|,R+R^{-3}\}}\,dx\,dy
 =\frac{\|u_0\|_2^2\|u_i\|_2^2}{R+R^{-3}},
 \end{aligned}\\*
 \displayand
 \sum_{\ell=1}^mZ_{\ell}\int_{\sph}\int_{\R^3}\frac{\widetilde u_i(y)^2}{|y-a_{\ell}+R e|}\,dy\,d\gamma(e)
 =\frac{Z\|u_i\|_2^2}{R}
 \qquad\left(R>2\max_{1\le\ell\le m}|a_{\ell}|\right).
\end{gather*}
For the bound profile we estimate the average loss of attraction by
\[
 \begin{aligned}
 &\sum_{\ell=1}^m Z_{\ell}\int_{\sph}\!\int_{\R^3}\widetilde u_0(x)^2
   \left(\frac1{|x-a_{\ell}|}-\frac1{|x-a_{\ell}-R^{-3}e|}\right)\,dx\,d\gamma(e)\\
 &\qquad=\sum_{\ell=1}^m Z_{\ell}\int_{\R^3}\widetilde u_0(x)^2\left(\frac1{|x-a_{\ell}|}
      -\frac1{\max\{|x-a_{\ell}|,R^{-3}\}}\right)\,dx\\
 &\qquad\le4\pi Z\|\widetilde u_0\|_\infty^2\int_0^{R^{-3}}(r-R^3r^2)\,dr
 =\tfrac{2\pi}3 Z\|\widetilde u_0\|_\infty^2 R^{-6}.
 \end{aligned}
\]
Even at neutrality the saving in repulsion is of order $R^{-5}$,
whereas the loss of attraction is $O(R^{-6})$. Indeed, since
$\|u_0\|_2^2\le Z$ and $\|\widetilde u_0\|_\infty\le C$, minimality gives
\[
 \begin{aligned}
 0&\le O(\exp(-cR))+O(R^{-6})
   +\|u_i\|_2^2\left(\frac{\|u_0\|_2^2}{R+R^{-3}}-\frac ZR\right)\\
 &\le O(R^{-6})-\frac{Z\|u_i\|_2^2}{R^5(1+R^{-4})}<0
 \qquad(R\ \text{large}).
 \end{aligned}
\]
This proves the conjecture in~\cite[Remark I.5(1)]{AABsplit}, since the
approximating minimizers form a minimizing sequence for the molecular
energy by~\cite[Proposition I.3(i)]{AABsplit}.
\end{proof}

\Needspace{7\baselineskip}
We take $s=1$ until the final corollary. We first derive bounds
for one nucleus and estimate the change in energy under dilation.

\begin{lemma}[Uniform energy bounds]\label{diffuniform}
Let $0<\varepsilon\le1$, $\|u\|_2^2=V$ and
$\mathcal F_\varepsilon(u)\le I_\varepsilon(V)+1$. Then
\begin{equation}\label{coercdiff}
 \varepsilon\|\nabla u\|_2^2+\frac{\|u-u^{5/3}\|_2^2}{\varepsilon}
 +D(u^2,u^2)+Z\int_{\R^3}\frac{u(x)^2}{|x|}\,dx+\int_{\R^3}u(x)^{10/3}\,dx\le C_Z(1+V).
\end{equation}
On each compact subinterval of $(0,\infty)$, $I_\varepsilon$ is
Lipschitz with a constant independent of $\varepsilon$.
\end{lemma}
\begin{proof}
For $\beta>0$, dilation multiplies the mass by $\beta^3$ and gives
\[
 \begin{aligned}
 \beta^{-2}\mathcal F_\varepsilon(u(\cdot/\beta))
 &=\frac{\varepsilon}{2\beta}\|\nabla u\|_2^2
  +\frac{\beta}{2\varepsilon}\|u-u^{5/3}\|_2^2
  +\frac{\beta^3}{2}D(u^2,u^2)-Z\int_{\R^3}\frac{u(x)^2}{|x|}\,dx\\
 &=\mathcal F_{\varepsilon/\beta}(u)+\frac{\beta^3-1}{2}D(u^2,u^2).
 \end{aligned}
\]
For $v(x)=(1-(|x|-1)_+/\varepsilon)_+$ the transition layer has
volume $O(\varepsilon)$ and $|\nabla v|\le1/\varepsilon$. Thus
\[
 \sup_{0<\beta\le1}\left[
 \tfrac{\varepsilon\beta}2\|\nabla v\|_2^2
 +\tfrac{\beta^3}{2\varepsilon}\|v-v^{5/3}\|_2^2
 +\tfrac{\beta^5}2 D(v^2,v^2)\right]\le C .
\]
Since $\|v\|_2^2\ge |B_1|$, at most $1+V/|B_1|$ copies suffice.
We shrink the last copy to the remaining mass and let all mutual
distances tend to infinity. Hence $I_\varepsilon(V)\le C(1+V)$. By Young's inequality,
\begin{gather*}
 \int_{\R^3}u(x)^{10/3}\,dx\le 2\|u-u^{5/3}\|_2^2+2V,\\*
 \displayand
 \begin{aligned}
  Z\int_{\R^3}\frac{u(x)^2}{|x|}\,dx
 &= Z\int_{B_1}\frac{u(x)^2}{|x|}\,dx
    +Z\int_{\R^3\sm B_1}\frac{u(x)^2}{|x|}\,dx\\
 &\le \tfrac18\int_{B_1}u(x)^{10/3}\,dx
     +C_Z\int_{B_1}|x|^{-5/2}\,dx+ZV\\
 &\le\frac{\|u-u^{5/3}\|_2^2}{4\varepsilon}+C_Z(1+V).
 \end{aligned}
\end{gather*}
Substituting in \eqref{diffusenergy}, we obtain \eqref{coercdiff}.
For $V,V'$ in a compact subinterval of $(0,\infty)$, the dilation formula gives
\[
 \begin{aligned}
 I_\varepsilon(V')-\mathcal F_\varepsilon(u)
 &\le \mathcal F_\varepsilon\bigl(u((V/V')^{1/3}\,\cdot)\bigr)-\mathcal F_\varepsilon(u)\\
 &\le C\bigl|(V'/V)^{1/3}-1\bigr|\le C|V'-V|.
 \end{aligned}
\]
Letting $\mathcal F_\varepsilon(u)\downarrow I_\varepsilon(V)$ and
interchanging $V,V'$, we obtain $|I_\varepsilon(V')-I_\varepsilon(V)|\le C|V'-V|$
uniformly in $\varepsilon$.
\end{proof}

\Needspace{7\baselineskip}
Aguirre Salazar, Alama and Bronsard~\cite[p.~021502-4]{AABsplit}
asked whether every minimizer has a strictly negative multiplier.
We answer this question for the molecular energy in the scaling
\eqref{diffusenergy} when the interface width is small.

\begin{corollary}[Sign of the molecular multiplier]\label{negativemultiplier}
Let $u$ minimize the molecular energy of Lemma~\ref{strictretention}
at mass $V>0$. Denote by $\mu$ the multiplier for
$\mathcal F_\varepsilon(u)-\|u\|_2^2/(2\varepsilon)$ with constraint
$\|u\|_2^2=V$, as in~\cite[(1.6)]{AABsplit}.
For $0<\varepsilon<\varepsilon_0(Z)$ we have $\mu<0$.
Moreover, uniformly in $V\ge Z$ and the nuclear positions,
\[
 \mu=-\frac{1}{2\varepsilon}+O_Z(\varepsilon^{-1/2})
 \qquad(\varepsilon\downarrow0).
\]
\end{corollary}
\begin{proof}
For $V\le Z$ the assertion follows from~\cite[Proposition II.2(ii)]{AABsplit}
by the rescaling in Lemma~\ref{strictretention}, which multiplies $\mu$
by a positive constant. Let $V\ge Z$. The trial functions in the proof of
Lemma~\ref{diffuniform} give the same upper bound for the molecular
energy. Applying the attraction estimate there at each $a_\ell$ with
charge $Z$ and averaging with weights $Z_\ell/Z$, we obtain
\[
 \sum_{\ell=1}^m Z_\ell\int_{\R^3}\frac{u(x)^2}{|x-a_\ell|}\,dx
 \le\frac{\|u-u^{5/3}\|_2^2}{4\varepsilon}+C_Z(1+V).
\]
Thus \eqref{coercdiff} holds with this molecular attraction.
Differentiating along $tu$ gives
\[
 \begin{aligned}
 \left(\mu+\frac1{2\varepsilon}\right)V
 &=\frac12\left.\frac{d}{dt}\mathcal F_\varepsilon(tu)\right|_{t=1}\\
 &=\mathcal F_\varepsilon(u)+\tfrac12D(u^2,u^2)
 +\frac1{3\varepsilon}\int_{\R^3}u(x)^{5/3}
                  \bigl(u(x)^{5/3}-u(x)\bigr)\,dx .
 \end{aligned}
\]
By Cauchy--Schwarz and \eqref{coercdiff},
\[
 V\left|\mu+\frac1{2\varepsilon}\right|
 \le C_Z(1+V)+\frac{\|u^{5/3}\|_2\|u^{5/3}-u\|_2}{3\varepsilon}
 \le C_Z(1+V)\varepsilon^{-1/2}.
\]
Since $(1+V)/V\le1+1/Z$, the result follows.
\end{proof}

\Needspace{7\baselineskip}
We return to a single nucleus and identify the limiting profiles.

\begin{lemma}[Limiting profiles]\label{profilelimits}
Let $V_n\to V>0$, $\varepsilon_n\downarrow0$, $\|u_n\|_2^2=V_n$ and
$\mathcal F_{\varepsilon_n}(u_n)=I_{\varepsilon_n}(V_n)+o(1)$.
After passing to a subsequence there are centered balls $\Omega_0,\ldots,\Omega_k$
and translations $x_{0,n}=0,x_{1,n},\ldots,x_{k,n}$ with
$|x_{i,n}-x_{j,n}|\to\infty$ for $i\ne j$ such that
\begin{gather}
 I_{\varepsilon_n}(V_n)\longrightarrow I_0(V),\qquad
 u_n=\ind_{\Omega_0}+\sum_{j=1}^k\ind_{\Omega_j+x_{j,n}}+o_{L^2}(1),\qquad
 V=\sum_{j=0}^k|\Omega_j|,\notag\\*
 \displayand
 I_0(V)=\sum_{j=0}^k\left(\tfrac18|\partial\Omega_j|
       +\tfrac12 D(\Omega_j,\Omega_j)\right)-ZA_1(\Omega_0).\label{diffprofiles}
\end{gather}
The number of escaping profiles satisfies
\[
 \begin{cases}
 k=0 &\text{if }8V<N_c(8Z),\\
 k=0\ \text{or}\ k=1 &\text{if }8V=N_c(8Z),\\
 k\ge1 &\text{if }8V>N_c(8Z).
 \end{cases}
\]
If $k\ge1$, then $|\Omega_0|>Z$.
\end{lemma}
\begin{proof}
By Lemma~\ref{diffuniform},
\[
 \mathcal F_{\varepsilon_n}\bigl(u_n((V_n/V)^{1/3}\,\cdot)\bigr)
  = I_{\varepsilon_n}(V_n)+o(1)=I_{\varepsilon_n}(V)+o(1).
\]
We apply~\cite[Lemmas 4.1 and 4.5]{AAB} at mass $V$, since
$Z/|x|\in L^{5/2}(B_1)$ and tends to zero at infinity.
The limiting profiles are nonnegative and take values in $\{0,1\}$.
We obtain \eqref{diffprofiles} for sets of finite perimeter, with
$x_{0,n}=0$. Successive remainders converge to zero locally at the
preceding centers~\cite[(2.25) and the proof of Theorem 1.1(i), Step 5]{AAB},
so the centers of nonzero profiles separate.
Restoring the original scale multiplies each center by $(V_n/V)^{1/3}$, while
\[
 \|\ind_{(V_n/V)^{1/3}\Omega_j}-\ind_{\Omega_j}\|_2^2
 =|(V_n/V)^{1/3}\Omega_j\diff\Omega_j|\longrightarrow0 .
\]

The central profile is nonzero, since otherwise moving a free profile
to the origin strictly lowers the energy. Each profile minimizes at
its own volume. Indeed, a better competitor, separated from the remaining
profiles, would contradict the last equality in \eqref{diffprofiles}.
After dilation by $2$, Theorem~\ref{classification} gives a centered ball
for the bound part, and~\cite[Corollary 1.2(ii)]{LS} gives equal balls
for the free part. We absorb their centers into $x_{j,n}$. Thus
\[
 32 I_0(V)=b_{1,8Z}(8|\Omega_0|)+\sum_{j=1}^k b_0(8|\Omega_j|).
\]
By Lemma~\ref{merging}, a split cannot occur for $8V<N_c(8Z)$, and
only one ball can depart at equality. For $8V>N_c(8Z)$,
Theorem~\ref{classification} excludes $k=0$.
For $1\le j\le k$, \eqref{exchange} gives $|\Omega_0|>|\Omega_j|$. By stationarity,
\[
 \frac{8|\Omega_0|+2-8Z}{R_{8|\Omega_0|}}
 =\frac{8|\Omega_j|+2}{R_{8|\Omega_j|}}\quad\text{and hence}\quad
 8(|\Omega_0|-Z)
 =(8|\Omega_j|+2)\left(\frac{|\Omega_0|}{|\Omega_j|}\right)^{1/3}-2
 >8|\Omega_j|>0 .
\]
\end{proof}

\Needspace{7\baselineskip}
We cut along spheres to exclude splitting and along planes to bound the mass.

\begin{prop}[Compactness of minimizers]\label{diffcompact}
For each $0<\varepsilon\le1$, the set of masses $V$ for which $I_\varepsilon(V)$
is attained is relatively closed in $(0,\infty)$ and bounded above by $C_Z$.
If $\varepsilon_n\downarrow0$, $V_n\to V>0$ and $u_n$ attains
$I_{\varepsilon_n}(V_n)$, then
\[
 8V\le N_c(8Z)\quad\text{and}\quad u_n\to\ind_{B_{R_V}}\quad\text{in }L^2(\R^3).
\]
\end{prop}
\begin{proof}
\textit{The cut estimate.} For a minimizer $u$, a $1$-Lipschitz function
$\varphi$ and $t\in\R$, we set
\[
 \theta_t(x)=\frac\pi2\min\{1,(\varphi(x)-t)_+/\varepsilon\}.
\]
We keep $u\cos\theta_t$ at the nucleus and send $u\sin\theta_t$ to infinity.
We justify this separation by approximation with compactly supported
functions. At almost every point we have
\begin{gather*}
 (u\cos\theta_t)^2+(u\sin\theta_t)^2=u^2,\qquad
 |\nabla(u\cos\theta_t)|^2+|\nabla(u\sin\theta_t)|^2
 =|\nabla u|^2+u^2|\nabla\theta_t|^2,\\*
 \displayand
 0\le u^p-(u\cos\theta_t)^p-(u\sin\theta_t)^p
 \le u^p\ind_{\{t<\varphi<t+\varepsilon\}}\qquad(p>2).
\end{gather*}
In the well energy $u^2-2u^{8/3}+u^{10/3}$ only the middle term
can increase. By minimality,
\begin{equation}\label{diffcut}
 \begin{aligned}
 &D(u^2\cos^2\theta_t,u^2\sin^2\theta_t)
       -Z\int_{\R^3}\frac{u(x)^2\sin^2\theta_t(x)}{|x|}\,dx\\
 &\qquad\le\frac{\varepsilon}{2}\int_{\R^3}u(x)^2|\nabla\theta_t(x)|^2\,dx
       +\frac1\varepsilon\int_{\{t<\varphi(x)<t+\varepsilon\}}u(x)^{8/3}\,dx\\
 &\qquad\le\frac C\varepsilon\int_{\{t<\varphi(x)<t+\varepsilon\}}
        \bigl(u(x)^2+u(x)^{8/3}\bigr)\,dx .
 \end{aligned}
\end{equation}
For both cuts we use the same consequence of Tonelli's theorem.
For $a<b\le\infty$ and $h\ge0$ integrable,
\[
 \begin{aligned}
 \frac1\varepsilon\int_a^b\int_{\{t<\varphi(x)<t+\varepsilon\}}h(x)\,dx\,dt
 &=\int_{\R^3}h(x)\frac{|(a,b)\cap(\varphi(x)-\varepsilon,\varphi(x))|}{\varepsilon}\,dx\\
 &\le\int_{\{a<\varphi(x)<b+\varepsilon\}} h(x)\,dx .
 \end{aligned}
\]

\smallskip\noindent\textit{Spherical cuts.}
Let $u_n$ minimize at mass $V_n\to V>0$ and width $\varepsilon_n$.
For $\varepsilon_n\downarrow0$ we apply Lemma~\ref{profilelimits}.
At fixed $\varepsilon\in(0,1]$, the same dilation gives a minimizing
sequence at mass $V$ by Lemma~\ref{diffuniform}. After the normalization
in Lemma~\ref{strictretention}, we apply~\cite[Theorem I.1]{AABsplit}
and return to the original variables. This gives finitely many $H^1$
profiles with separating centers and an $o(1)$ remainder in $L^2$.
By Lemma~\ref{strictretention} the central mass again exceeds
$Z$ whenever splitting occurs.
Suppose that splitting occurs in either case.
We set $d_n=\min_{1\le j\le k}|x_{j,n}|$ and take $\varepsilon_n=\varepsilon$
when the width is fixed. Since $d_n\to\infty$ and the central mass exceeds
$Z$, we can choose $R,c>0$ such that
for all large $n$,
\[
 \int_{B_R}u_n(x)^2\,dx\ge Z+2c\quad\text{and}\quad
 \int_{\{3d_n/4<|y|<5d_n/4\}}u_n(y)^2\,dy\ge c .
\]
In the definition of $\theta_t$ we use $\varphi(x)=|x|$ and width
$\varepsilon_n$. For $d_n/3<t<d_n/2$ and $|y|>t$ we have
\[
 \int_{\R^3}\frac{u_n(x)^2\cos^2\theta_t(x)}{|x-y|}\,dx-\frac Z{|y|}
 \ge\frac{Z+2c}{|y|+R}-\frac Z{|y|}
 =\frac{2c-ZR/|y|}{|y|+R}\ge\frac c{|y|}.
\]
Since $\sin\theta_t(y)=0$ for $|y|\le t$ and $\sin\theta_t(y)=1$ on the annulus, we have
\[
 \begin{aligned}
 &D(u_n^2\cos^2\theta_t,u_n^2\sin^2\theta_t)
   -Z\int_{\R^3}\frac{u_n(y)^2\sin^2\theta_t(y)}{|y|}\,dy\\
 &\quad=\int_{\{|y|>t\}}u_n(y)^2\sin^2\theta_t(y)
 \left(\int_{\R^3}\frac{u_n(x)^2\cos^2\theta_t(x)}{|x-y|}\,dx-\frac{Z}{|y|}\right)\,dy\\
 &\quad\ge\int_{\{3d_n/4<|y|<5d_n/4\}}\frac{c\,u_n(y)^2}{|y|}\,dy
 \ge\frac{4c^2}{5d_n}.
 \end{aligned}
\]
We integrate \eqref{diffcut} over $d_n/3<t<d_n/2$. The preceding
layer estimate and $d_n/2+\varepsilon_n<2d_n/3$ give
\[
 \frac{2c^2}{15}=\int_{d_n/3}^{d_n/2}\frac{4c^2}{5d_n}\,dt
 \le C\int_{\{d_n/3<|x|<2d_n/3\}}
         \bigl(u_n(x)^2+u_n(x)^{8/3}\bigr)\,dx\longrightarrow0 .
\]
Indeed, the annulus is at least $d_n/3$ from every center, so its
$L^2$ mass tends to zero by the finite profile decomposition. For any
measurable $A$,
\[
 \int_A u_n(x)^{8/3}\,dx
 \le\left(\int_A u_n(x)^2\,dx\right)^{1/2}
    \left(\int_{\R^3}u_n(x)^{10/3}\,dx\right)^{1/2}
 \le C\|u_n\|_{L^2(A)}
\]
by \eqref{coercdiff}. Thus splitting is impossible. At fixed width the sole profile attains
$I_\varepsilon(V)$, proving relative closedness.
For $\varepsilon_n\downarrow0$, every subsequence has a further subsequence
with $k=0$ in \eqref{diffprofiles}. Consequently
\[
 8V\le N_c(8Z)\quad\text{and}\quad u_n\longrightarrow\ind_{B_{R_V}}\quad\text{in }L^2(\R^3).
\]

\smallskip\noindent\textit{Plane cuts.}
For the plane cut of Frank, Killip and Nam~\cite{FKN}, we take
$\varphi(x)=x\cdot e$ with $e\in\sph$ in \eqref{diffcut}.
For $(x\cdot e)_+\le t\le y\cdot e-\varepsilon$ both weights equal one. Thus
\begin{gather*}
 \begin{aligned}
  \int_0^\infty\cos^2\theta_t(x)\sin^2\theta_t(y)\,dt
 &\ge\bigl(y\cdot e-\varepsilon-(x\cdot e)_+\bigr)_+\\
 &\ge\bigl((y\cdot e)_+-(x\cdot e)_+\bigr)_+-\varepsilon,
 \end{aligned}\\*
 \displayand
 \int_0^\infty\sin^2\theta_t(y)\,dt\le(y\cdot e)_+ .
\end{gather*}
We symmetrize in $x,y$ and pair $e$ with $-e$. Since
$|a_+-b_+|+|(-a)_+-(-b)_+|=|a-b|$, we obtain
\[
 \tfrac12\int_{\sph}|(y\cdot e)_+-(x\cdot e)_+|\,d\gamma(e)
 =\tfrac14\int_{\sph}|(y-x)\cdot e|\,d\gamma(e)
 =\tfrac18|x-y|\quad\text{and}\quad
 \int_{\sph}(y\cdot e)_+\,d\gamma(e)
 =\tfrac12|y|\int_0^1 t\,dt=\tfrac14|y|.
\]
Applying these estimates to the left side of \eqref{diffcut}, we obtain by Tonelli
\begin{gather*}
 \begin{aligned}
 &\int_{\sph}\!\int_0^\infty D(u^2\cos^2\theta_t,u^2\sin^2\theta_t)\,dt\,d\gamma(e)\\
 &\quad=\iint_{\R^3\times\R^3}\frac{u(x)^2u(y)^2}{|x-y|}
   \left(\int_{\sph}\!\int_0^\infty
   \cos^2\theta_t(x)\sin^2\theta_t(y)\,dt\,d\gamma(e)\right)\,dx\,dy\\
 &\quad\ge\iint_{\R^3\times\R^3}\frac{u(x)^2u(y)^2}{|x-y|}
      \left(\tfrac18|x-y|-\varepsilon\right)\,dx\,dy
 =\tfrac18V^2-\varepsilon D(u^2,u^2),
 \end{aligned}\\*
 \displayand
 Z\int_{\sph}\!\int_0^\infty\!\int_{\R^3}
 \frac{u(y)^2\sin^2\theta_t(y)}{|y|}\,dy\,dt\,d\gamma(e)
 \le \frac Z4\int_{\R^3}u(y)^2\,dy=\frac{ZV}4 .
\end{gather*}
On the right of \eqref{diffcut} we apply the layer estimate with
$(a,b)=(0,\infty)$ and $h=u^2+u^{8/3}$. By \eqref{coercdiff},
\[
 \begin{aligned}
 \tfrac18 V^2
 &\le \varepsilon D(u^2,u^2)+\tfrac14 ZV+C\int_{\R^3}\bigl(u(x)^2+u(x)^{8/3}\bigr)\,dx\\
 &\le C_Z(1+V),\qquad\text{so } V\le C_Z .
 \end{aligned}
\]
\end{proof}

\Needspace{8\baselineskip}
We use the isoperimetric inequality to bound the mass of each escaping
profile from below.

\begin{lemma}[Escaping mass]\label{escapediff}
On bounded mass intervals, every nonzero free profile in a minimizing
decomposition for $I_\varepsilon$ has mass at least $c>0$ for all sufficiently
small $\varepsilon$. Consequently,
\[
 \limsup_{\varepsilon\downarrow0}\sup\{V>0:I_\varepsilon(V)\text{ is attained}\}
 \le N_c(8Z)/8\quad\text{and}\quad
 \liminf_{\varepsilon\downarrow0}\inf\{V>0:I_\varepsilon(V)\text{ is unattained}\}
 \ge N_c(8Z)/8 .
\]
\end{lemma}
\begin{proof}
By~\cite[Theorem I.1]{AABsplit}, nonattainment forces a split.
Lemma~\ref{strictretention} therefore gives attainment for $V\le Z$.
In any minimizing decomposition with a free profile $u$ of mass $w$,
we have $V-w>Z$. The remaining profiles have total energy
$I_\varepsilon(V-w)$, since any improvement could be combined with $u$
at infinity. On $Z\le V-w<V\le V_{\max}$ Lemma~\ref{diffuniform} gives
\[
 \begin{aligned}
 \frac{\varepsilon}2\|\nabla u\|_2^2+
 \frac{\|u-u^{5/3}\|_2^2}{2\varepsilon}+\tfrac12 D(u^2,u^2)
 &=I_\varepsilon(V)-I_\varepsilon(V-w)\\
 &\le Cw\qquad(V\ \text{bounded}).
 \end{aligned}
\]
By coarea and isoperimetry,
\[
 \begin{aligned}
 Cw&\ge\int_{\R^3}|u(x)-u(x)^{5/3}|\,|\nabla u(x)|\,dx\\
 &\ge\int_{1/4}^{1/2}t(1-t^{2/3})|\partial\{u>t\}|\,dt\\
 &\ge c|\{u>1/2\}|^{2/3}.
 \end{aligned}
\]
Outside $1/2<u<2$, $u^2\le C|u-u^{5/3}|^2$. It follows that
\[
 \begin{aligned}
 w&=\int_{\{1/2<u(x)<2\}}u(x)^2\,dx
   +\int_{\{u(x)\le1/2\}\cup\{u(x)\ge2\}}u(x)^2\,dx\\
 &\le4|\{u>1/2\}|+C\|u-u^{5/3}\|_2^2\le Cw^{3/2}+C\varepsilon w
 \end{aligned}
 \quad\Longrightarrow\quad
 1\le C\varepsilon+C\sqrt w .
\]
Thus $w\ge c>0$ uniformly on bounded mass intervals for all small $\varepsilon$.

Suppose $V_n\to V$ and $I_{\varepsilon_n}(V_n)$ is unattained with
$\varepsilon_n\downarrow0$. For each $n$ we cut off the finitely many profiles, restore their
individual masses by multiplication, and separate their supports.
At fixed $n$ the cutoff errors tend to zero by $H^1$ continuity.
The cross interactions and the attraction of the free profiles vanish
as we send their centers to infinity. We can thus place a whole free
profile outside $B_n$ and, for any prescribed $\eta_n\downarrow0$, obtain
\[
 \|u_n\|_2^2=V_n,\qquad
 \mathcal F_{\varepsilon_n}(u_n)\le I_{\varepsilon_n}(V_n)+\eta_n\quad\text{and}\quad
 \int_{\R^3\sm B_n}u_n(x)^2\,dx\ge c/2 .
\]
Thus $k\ge1$ in \eqref{diffprofiles}, whence $8V\ge N_c(8Z)$.
This proves the lower bound for unattained masses.
The upper bound for attained masses follows from the uniform bound and
compactness in Proposition~\ref{diffcompact}.
\end{proof}

\Needspace{6\baselineskip}
To complete the proof of Theorem~\ref{diffusethm}, we exclude gaps in the
set of bound masses. Dilating the split configuration and contracting
the single drop would otherwise contradict the strict convexity of $V^{5/3}$.

\begin{proof}[Proof of Theorem~\ref{diffusethm}]
If gaps occur for arbitrarily small widths, Proposition~\ref{diffcompact}
and Lemma~\ref{escapediff} give $\varepsilon_n\downarrow0$ and masses $V_n^\pm$
such that
\[
 V_n^-<V_n^+,\qquad V_n^\pm\to V=N_c(8Z)/8,\qquad
 \begin{cases}
 I_{\varepsilon_n}(V_n^-)\ \text{unattained},\\
 I_{\varepsilon_n}(V_n^+)\ \text{attained}.
 \end{cases}
\]
At $V_n^-$ we take the trial functions $u_n^-$ from the proof of
Lemma~\ref{escapediff} with error $o(V_n^+-V_n^-)$. At $V_n^+$ we take
minimizers $u_n^+$. By Lemma~\ref{profilelimits} and Proposition~\ref{diffcompact},
we obtain two balls $\Omega_0,\Omega_1$ in the first case and one ball
$B_{R_V}$ in the second.
For either sequence we write $(\varepsilon,u)=(\varepsilon_n,u_n^\pm)$.
For each fixed $t>0$,
\[
 \begin{aligned}
 (t-1)\left(\frac{\varepsilon}2\|\nabla u\|_2^2
     -\frac{\|u-u^{5/3}\|_2^2}{2t\varepsilon}\right)
 &=\mathcal F_{t\varepsilon}(u)-\mathcal F_\varepsilon(u)\\
 &\ge I_{t\varepsilon}(\|u\|_2^2)-\mathcal F_\varepsilon(u)
 \longrightarrow I_0(V)-I_0(V)=0 .
 \end{aligned}
\]
By \eqref{coercdiff} both local terms are bounded. On any subsequence
where $\varepsilon\|\nabla u\|_2^2\to a$ and
$\varepsilon^{-1}\|u-u^{5/3}\|_2^2\to b$, we obtain
\[
 (t-1)(ta-b)\ge0\quad(t>0)\qquad\Longrightarrow\qquad a=b
\]
by letting first $n\to\infty$ and then $t\to1$ from either side.
Thus along the full sequence
\[
 \varepsilon\|\nabla u\|_2^2-\varepsilon^{-1}\|u-u^{5/3}\|_2^2\longrightarrow0 .
\]
To pass to the limit in the repulsion, let $F_n$ be the union of the
translated balls in \eqref{diffprofiles}. They are eventually disjoint.
By \eqref{coercdiff} and H\"older's inequality,
\begin{gather*}
 \|u^2-\ind_{F_n}\|_1\le(\|u\|_2+\sqrt V)\|u-\ind_{F_n}\|_2=o(1),\\*
 \displayand
 \|\Phi_{u^2+\ind_{F_n}}\|_\infty
 \le \||x|^{-1}\|_{L^{5/2}(B_1)}\|u^2+\ind_{F_n}\|_{5/3}
       +\|u^2+\ind_{F_n}\|_1\le C .
\end{gather*}
Bilinearity and separation now give
\[
 \begin{aligned}
 D(u^2,u^2)
 &=D(F_n,F_n)+\int_{\R^3}(u(x)^2-\ind_{F_n}(x))
                    \Phi_{u^2+\ind_{F_n}}(x)\,dx\\
 &=\sum_{j=0}^kD(\Omega_j,\Omega_j)+o(1).
 \end{aligned}
\]

We compare the two configurations using the same difference quotient.
For either sequence take $m=\|u\|_2^2$ and let $m'$ be the other mass.
Set $\beta=(m'/m)^{1/3}$. By dilation,
\[
 \begin{aligned}
 &\frac{(m')^{-2/3}\mathcal F_\varepsilon(u(\cdot/\beta))
          -m^{-2/3}\mathcal F_\varepsilon(u)}{m'-m}\\
 &\quad=\frac1{m^{5/3}}\left[
 \frac{\mathcal F_{\varepsilon/\beta}(u)-\mathcal F_\varepsilon(u)}{\beta^3-1}
 +\tfrac12D(u^2,u^2)\right]\\
 &\quad=\frac1{m^{5/3}}\left[
 \frac{\varepsilon^{-1}\|u-u^{5/3}\|_2^2-\beta^{-1}\varepsilon\|\nabla u\|_2^2}
      {2(\beta^2+\beta+1)}
 +\tfrac12D(u^2,u^2)\right]
 =\frac{D(u^2,u^2)}{2V^{5/3}}+o(1).
 \end{aligned}
\]
We use $I_\varepsilon(m')\le\mathcal F_\varepsilon(u(\cdot/\beta))$.
For $u_n^+$ we divide by $m'-m<0$ and obtain a lower bound. For $u_n^-$
we divide by $m'-m>0$ and obtain an upper bound, since the error at $m$
is $o(m'-m)$. Hence
\[
 \frac{D(B_{R_V},B_{R_V})}{2V^{5/3}}+o(1)
 \le\frac{(V_n^+)^{-2/3}I_{\varepsilon_n}(V_n^+)-
          (V_n^-)^{-2/3}I_{\varepsilon_n}(V_n^-)}{V_n^+-V_n^-}
 \le\frac{D(\Omega_0,\Omega_0)+D(\Omega_1,\Omega_1)}{2V^{5/3}}+o(1).
\]
Letting $n\to\infty$ and using $D(B_{R_V},B_{R_V})=6V^2/(5R_V)$, we find
\[
 V^{5/3}\le|\Omega_0|^{5/3}+|\Omega_1|^{5/3}
 <(|\Omega_0|+|\Omega_1|)^{5/3}=V^{5/3}.
\]
This contradiction excludes gaps. By relative closedness the upper
endpoint is attained. Lemma~\ref{escapediff} gives its limit and
Proposition~\ref{diffcompact} gives the convergence of the minimizers.
\end{proof}

\Needspace{9\baselineskip}
For $0<s<1$, we use the same rescaling to locate the loss of spherical symmetry.

\begin{corollary}[Level sets in the sharp-interface limit]\label{diffuselevels}
Fix $0<s<1$ and $V>0$. Let $u_\varepsilon$ attain $I_\varepsilon(V)$.
For $0<a<1$, as $\varepsilon\downarrow0$, we have
\begin{gather*}
 8V<M(s,2^{s+2}Z)\quad\Longrightarrow\quad
 |\{u_\varepsilon^2>a\}\diff B_{R_V}|\longrightarrow0,\\*
 \displayand
 8V>M(s,2^{s+2}Z)\quad\Longrightarrow\quad
 \liminf_{\varepsilon\downarrow0}\inf_{y\in\R^3}
 |\{u_\varepsilon^2>a\}\diff B_{R_V}(y)|>0 .
\end{gather*}
\end{corollary}
\begin{proof}
Since $Z|x|^{-s}\in L^{5/2}(B_1)$, $r^{-s}\to0$ and $r^{1-s}\to\infty$ at infinity,
\cite[(1.2)--(1.4), (1.9)]{AAB} applies. By \cite[Corollary 1.4]{AAB}, every sequence
as $\varepsilon\downarrow0$ has a subsequence converging in $L^2(\R^3)$ to $\ind_\Omega$
for a minimizer $\Omega$ of $\mathcal F_0$. By Theorem~\ref{classification}, $\Omega$ is
the centered ball below the rescaled threshold and has a nonellipsoidal component above it.
Along any such subsequence we have
\[
 \min\{a,(1-\sqrt a)^2\}\,|\{u_\varepsilon^2>a\}\diff \Omega|
 \le\|u_\varepsilon-\ind_\Omega\|_2^2\longrightarrow0.
\]
Failure of the second assertion would give translates of $B_{R_V}$ converging
in volume to $\Omega$. Their centers stay bounded since $|\Omega|>0$, forcing
$\Omega$ to be a ball.
\end{proof}

Selection at equality remains open.

\Needspace{13\baselineskip}
\appendix
\begingroup
\linespread{1.00}\selectfont
\setlength{\abovedisplayskip}{5pt plus 2pt minus 1pt}
\setlength{\belowdisplayskip}{5pt plus 2pt minus 1pt}
\setlength{\abovedisplayshortskip}{3pt plus 1pt}
\setlength{\belowdisplayshortskip}{3pt plus 1pt}
\section{The algebraic equation for a point nucleus}\label{appalgebra}
We eliminate the radius ratio from \eqref{pointparam} to obtain an equation for $N_c(Z)$.

\begin{prop}[Equation for the binding threshold]\label{degree}
Fix $Z>0$. For each trial volume $V>0$ let $n_1,n_2,n_3$ be the three
complex roots, counted with multiplicity, of
\begin{equation}\label{polyroots}
 2n^3-(V-Z+4)n(n-1)+Z-2=0 .
\end{equation}
Then $N_c(Z)$ is the largest positive root in $V$ of the ninth-degree equation
\begin{equation}\label{detvolume}
 \prod_{i=1}^{3}\Bigl\{(n_i+1)\bigl[6n_i^2-(V+2Z+4)n_i+2V+Z+8\bigr]^3
 -(2V+10-5Z)^3(n_i^2-n_i+1)^2\Bigr\}=0 .
\end{equation}
At the threshold only the factor for the radius ratio in \eqref{pointparam} vanishes.
\end{prop}
\begin{proof}
Clearing the denominator in the charge relation in \eqref{radiuscubic}, we obtain
\[
 \begin{aligned}
 0&=Z(n^2-n+1)-(n-1)\bigl[Vn-2(n^2-n+1)\bigr]\\
  &=2n^3-(V-Z+4)n(n-1)+Z-2 .
 \end{aligned}
\]
We set $q(n)=6n^2-(V+2Z+4)n+2V+Z+8$.
For each real root $n$ of \eqref{polyroots}, we take $d$ to be the
real cube root of $1+n^3$. Substituting for $Z$, we obtain
\[
 \frac{q(n)}{n^2-n+1}
 =10-\frac{V[4n-2-3n^2(2-n)]}{(n^2-n+1)^2}\quad\text{and}\quad
 2V+10-5Z-\frac{nq(n)}{n^2-n+1}
 =\frac{V(2-n)}{(n^2-n+1)^2}.
\]
Since $(d-n)^2(d+2n)=1-3n^2(d-n)$, we obtain by subtraction
\begin{equation}\label{radiuscost}
 \frac{d\,q(n)}{n^2-n+1}-(2V+10-5Z)
 =(d-n)\left[10-\frac V{(n^2-n+1)^2}\bigl(4n-2+(2-n)(d-n)(d+2n)\bigr)\right].
\end{equation}
We can write the corresponding factor in \eqref{detvolume} as
\[
 (n^2-n+1)^2
 \left[\left(\frac{d\,q(n)}{n^2-n+1}\right)^3-(2V+10-5Z)^3\right],
\]
since $d^3=(n+1)(n^2-n+1)$. Its sign is that of \eqref{radiuscost}.
For $n>0$ put $u=V/(1+n^3)$. By \eqref{radiuscubic} the split is
stationary, and \eqref{radiuscost} equals the normalized cost
in \eqref{pointcost}. For $n>1$ a zero therefore gives \eqref{matching}.
Conversely the first split gives such a zero. Lemma~\ref{merging}
makes the pair $(V,n)$ unique, with $V=N_c(Z)$.

For $V\ge N_c(Z)$, we show that \eqref{polyroots} has two roots above
one. We keep the first splitting fraction $t=V_1(1,Z)/N_c(Z)$ fixed.
By \eqref{fractions}, the normalized cost
\[
 \frac{b_{1,Z}((1-t)V)+b_0(tV)-b_{1,Z}(V)}{4\pi R_V^2}
 =\mathcal A(t)-\frac V5\mathcal B(t)+\frac Z2\mathcal C_1(t)
\]
vanishes at $N_c(Z)$ and decreases with $V$.
We use the cost $\mathsf F$ in \eqref{eq:paircost} with $s=1$ and extend it
continuously to $w=0$. Then
\[
 \mathsf F(V,0)=0,\quad \mathsf F_w(V,0+)=+\infty,\quad
 \mathsf F(V,tV)\le0\quad\text{and}\quad
 \mathsf F_w(V,V/2)=\frac{Z}{R_{V/2}}>0 .
\]
Thus $\mathsf F(V,\cdot)$ attains its maximum on $[0,tV]$ at some
$u_1\in(0,tV)$ and its minimum on $[u_1,V/2]$ at some $u_2\in(u_1,V/2)$.
By \eqref{radiuscubic} the two critical points give distinct roots
$n=((V-u_i)/u_i)^{1/3}>1$, $i=1,2$. The cubic has a third root below one since
its value at one is $Z>0$.

We show that the root below one cannot give a zero in \eqref{detvolume}.
If $0<n<1$, then $u>V/2$. By stationarity,
\[
 b_0'(V-u)-b_0'(u)=b_0'(V-u)-b_{1,Z}'(V-u)=Z/R_{V-u}>0 .
\]
For $0<x<V/2$ the derivative of the free splitting cost is
\[
 b_0'(x)-b_0'(V-x)=(R_x^{-1}-R_{V-x}^{-1})
 \bigl[2-(x(V-x))^{1/3}\bigl(x^{1/3}+(V-x)^{1/3}\bigr)\bigr].
\]
Both $x(V-x)$ and $x^{1/3}+(V-x)^{1/3}$ increase on $(0,V/2)$.
Thus the bracket is positive for $0<x\le V-u$. Integrating, we obtain
\[
 \begin{aligned}
 b_{1,Z}(V-u)+b_0(u)-b_{1,Z}(V)
 &=b_0(V-u)+b_0(u)-b_0(V)+2\pi Z(R_V^2-R_{V-u}^2)\\
 &>\int_0^{V-u}\bigl[b_0'(x)-b_0'(V-x)\bigr]\,dx>0 .
 \end{aligned}
\]

If $n\le0$, then $n<d\le1$. We have $(d-n)(d+2n)\le0$ for $d\le0$
and $(d-n)(d+2n)=d^2+nd-2n^2\le1$ for $d>0$. Hence
$4n-2+(2-n)(d-n)(d+2n)\le3n\le0$, so \eqref{radiuscost} is positive.
This proves the largest-root assertion and uniqueness of the vanishing factor.

To compute the degree in $V$, we use the companion matrix of
\eqref{polyroots}. Its eigenvalues are $n_1,n_2,n_3$. With $I_3$ the
identity matrix, we write the product in \eqref{detvolume} as
\begin{equation}\label{cubdet}
 \det\bigl[(N+I_3)q(N)^3-(2V+10-5Z)^3(N^2-N+I_3)^2\bigr],\qquad\text{where }
 N=\begin{pmatrix}
 0&0&(2-Z)/2\\
 1&0&-(V-Z+4)/2\\
 0&1&(V-Z+4)/2
 \end{pmatrix}.
\end{equation}
For fixed $Z$, division of \eqref{polyroots} by $V$ gives the simple limiting roots
$0,1$ as $V\to\infty$. Expanding at these roots and using the sum of all three, we find
\[
 n_1=\frac{2-Z}{V}+O(V^{-2}),\qquad
 n_2=1+\frac ZV+O(V^{-2})\quad\text{and}\quad
 n_3=\frac{V-Z+4}{2}-n_1-n_2\sim\frac V2 .
\]
For $n=n_1$, $d=1+O(n^3)$, so
\[
 4n-2+(2-n)(d-n)(d+2n)=5n+O(n^2).
\]
For $n=n_3$, $d-n=(d^2+dn+n^2)^{-1}\sim1/(3n^2)$. Thus
\[
 \frac{d\,q(n)}{n^2-n+1}-(2V+10-5Z)
 =\begin{cases}
  10-5Vn_1+o(1)=5Z+o(1),&n=n_1,\\
  (10+o(1))/(3n_3^2),&n=n_3 .
 \end{cases}
\]
In both cases the two terms on the left are asymptotic to $2V$.
Factoring the difference of cubes, we obtain the leading terms in \eqref{detvolume},
\begin{gather*}
 n_1:\quad 1\cdot 5Z\cdot 12V^2=60ZV^2,\qquad
 n_2:\quad 2V^3-(2V)^3=-6V^3
                \qquad\bigl(q(n_2)\sim V\bigr),\\*
 \displayand
 n_3:\quad n_3^4\cdot\frac{10}{3n_3^2}\cdot12V^2\sim10V^4 .
\end{gather*}
Multiplying the three factors, we obtain the leading term $-3600ZV^9$.
\end{proof}

\Needspace{30\baselineskip}
We take $Z=4$ to show that the degree in \eqref{detvolume} is sharp.

\begin{prop}[The case $Z=4$]\label{degreefour}
The degree of $N_c(4)$ over $\mathbb Q$ is nine and the Galois group
of its minimal polynomial is the symmetric group $\mathfrak S_9$. In particular,
$N_c(4)$ cannot be expressed by radicals over $\mathbb Q$.
\end{prop}
\begin{proof}
We evaluate \eqref{cubdet} at $Z=4$ and obtain $-64\mathcal P(V)$, where
\[
 \begin{aligned}
 \mathcal P(X)={}&225X^9-5850X^8+56130X^7-247950X^6+550035X^5\\
        &-1003900X^4+1797714X^3+3105540X^2-7873200X-19683000 .
 \end{aligned}
\]
We reduce modulo $7$ and $19$ and normalize the leading coefficients to one. This gives
\begin{gather*}
 \mathcal P_7=X^9+2X^8-3X^7-3X^6+3X^5-2X^4+2X^3-3X^2+X-1,\\*
 \displayand
 \mathcal P_{19}=(X^2-2X+2)\mathcal Q,
 \quad\text{where }\mathcal Q=X^7-5X^6-7X^5-4X^4-8X^3-9X^2+X-2.
\end{gather*}
Starting with $X$, we take successive $p$th powers and reduce after each step. We obtain
\begin{gather*}
 X^{7^3}-X\equiv3X^8+3X^7+2X^6-3X^5-X^3-3X^2+3X\pmod{\mathcal P_7},\\*
 \displayand
 X^{19}-X\equiv5X^6+3X^5-4X^4-6X^3-2X-2\pmod{\mathcal Q}.
\end{gather*}
The last nonzero Euclidean remainders are $-1$ and $9$, respectively. Continuing, we obtain
\[
 \begin{aligned}
 X^{7^9}&\equiv X\pmod{\mathcal P_7}&\quad\text{and}\quad \gcd(\mathcal P_7,X^{7^3}-X)&=1,\\
 X^{19^7}&\equiv X\pmod{\mathcal Q}&\quad\text{and}\quad \gcd(\mathcal Q,X^{19}-X)&=1 .
 \end{aligned}
\]
Over $\mathbb F_p$, $X^{p^k}-X$ is the product of all monic irreducibles of degrees dividing $k$.
Thus $\mathcal P_7$ and $\mathcal Q$ are irreducible.
So is $(X-1)^2+1$ modulo $19$, since $-1$ is a nonsquare.

Thus $\mathcal P$ is irreducible over $\mathbb Q$ and its group is
transitive. The monic polynomial $225^8\mathcal P(X/225)$ has the same
splitting field. Its reduction modulo $19$ still has distinct irreducible
factors of degrees $2,7$ since $19\nmid225$. By Dedekind's
theorem~\cite[Theorem 1]{Conrad} the group contains,
up to relabeling, $\tau=(1\,2)(3\,4\,5\,6\,7\,8\,9)$. Hence
\[
 \tau^7=(1\,2)\quad\text{and}\quad
 \tau^8=(3\,4\,5\,6\,7\,8\,9).
\]
We join $i,j$ when $(i\,j)$ is conjugate to $(1\,2)$ in the group.
By transitivity the components have equal size, hence size $3$ or $9$.
A $7$-cycle would fix each of three triples setwise and thus pointwise,
which is impossible. The graph is connected, so its edge transpositions
generate $\mathfrak S_9$.
\end{proof}

\endgroup
\clearpage
\noindent\textbf{Acknowledgements.} We used AI to assist the long but finite computations and revise the exposition.

\begingroup\linespread{1.00}
\endgroup

\bigskip
\begingroup
\small\setlength{\parindent}{0pt}
\textsc{Kaixin Deng}\\
School of Mathematics and Statistics, Jiangxi Normal University, Nanchang 330022, China\\
\textit{Email address}\quad
\href{mailto:Dengkaixin1999@163.com}{\texttt{Dengkaixin1999@163.com}}\par
\medskip
\textsc{Mingtao Hu}\\
School of Mathematics and Statistics, Jiangxi Normal University, Nanchang 330022, China\\
\textit{Email address}\quad
\href{mailto:mingtaohu_math@163.com}{\texttt{mingtaohu\_math@163.com}}\par
\medskip
\textsc{Senping Luo}\\
School of Mathematics and Statistics, Jiangxi Normal University, Nanchang 330022, China\\
\textit{Email address}\quad
\href{mailto:luosp1989@163.com}{\texttt{luosp1989@163.com}}\par
\endgroup
\end{document}